\documentclass[11pt,reqno,a4paper]{amsart}
\usepackage[T1]{fontenc}
\usepackage{lmodern,amsmath,amssymb,microtype}
\usepackage[left=28mm,right=28mm,top=27mm,bottom=29mm,headheight=14pt,headsep=8mm]{geometry}
\usepackage[hidelinks,bookmarksnumbered=true,
 pdfauthor={Yu Fu, Min-Chun Hong, Wendong Wang},
 pdftitle={Harmonic self-maps of round spheres in every degree}]{hyperref}
\numberwithin{equation}{section}
\newtheorem{theorem}{Theorem}[section]
\newtheorem{lemma}[theorem]{Lemma}
\newtheorem{proposition}[theorem]{Proposition}
\newtheorem{corollary}[theorem]{Corollary}
\allowdisplaybreaks[2]
\newcommand{\R}{\mathbb R}
\newcommand{\C}{\mathbb C}
\newcommand{\Z}{\mathbb Z}
\newcommand{\Sph}{\mathbb S}
\newcommand{\dd}{\,d}
\newcommand{\dmu}{\dd\mu}
\newcommand{\eps}{\varepsilon}
\newcommand{\av}[1]{\left\langle #1\right\rangle}
\DeclareMathOperator{\divg}{div}
\newcommand{\norm}[1]{\left\|#1\right\|}
\newcommand{\ind}{\operatorname{ind}}
\newcommand{\ieq}{\operatorname{ind}_{\mathrm{eq}}}

\DeclareMathOperator{\sgn}{sgn}
\newcommand{\FF}{\mathcal F}
\newcommand{\A}{\mathcal A}
\newcommand{\B}{\mathcal B}
\newcommand{\V}{\mathcal V}
\newcommand{\D}{\mathcal D}
\newcommand{\p}{\partial}
\newcommand{\vol}{\operatorname{vol}}
\newcommand{\Rp}{\mathbb{RP}}

\newcommand{\Et}{E_\eps}
\newcommand{\om}{\omega}
\newcommand{\mc}{\mathcal}
\title[Harmonic self-maps of round spheres]{Harmonic self-maps of round spheres in every degree}

\author[Yu Fu]{Yu Fu}
\address[Yu Fu]{Center of Applied Mathematics, Dongbei University of Finance and Economics, Dalian 116025, P. R. China}
\email{yufu@dufe.edu.cn}
\author[Min-Chun Hong]{Min-Chun Hong}
\address[Min-Chun Hong]{Department of Mathematics, The University of Queensland, Brisbane, QLD 4072, Australia}
\email{hong@maths.uq.edu.au}
\author[Wendong Wang]{Wendong Wang}
\address[Wendong Wang]{School of Mathematical Sciences, Dalian University of Technology, Dalian 116024, P. R. China}
\email{wendong@dlut.edu.cn}

\subjclass[2020]{Primary 58E20, 53C43. Secondary 35J50, 49J35, 49J45}
\keywords{Harmonic maps, Brouwer degree, equivariant min--max, Morse index, concentration of Jacobians}
\date{}
\begin{document}

\begin{abstract}
We give an affirmative
answer to the question of Eells and Sampson in 1964
for self-maps of round spheres and prove that every homotopy class of self-maps of a round sphere
contains a smooth harmonic representative. This extends R.~T. Smith's theorem from dimensions at most seven
to all dimensions.
For every $n\ge3$ and every nonzero integer $d\ne0$, we construct infinitely many harmonic
self-maps of $\Sph^n$ of degree $d$ with strictly increasing energies. Their mean squared gradients tend to  $2|d|(n-1)$, and the maps
converge strongly in  $H^1$  to a harmonic map singular along a great $\Sph^{n-3}$.
We determine the exponential rate of decay of the energy gap and
estimate the equivariant index up to a bounded error.
For a higher-power perturbation of the Dirichlet energy, we also
obtain loss of degree at fixed Morse index and a spectral criterion
for concentration along a subsphere.
\end{abstract}
\maketitle

\section{Introduction}

 In 1964, Eells and Sampson  \cite{ES} asked whether every homotopy class of
maps between closed Riemannian manifolds contains a harmonic
representative,  and they  introduced
the harmonic map heat flow and gave an affirmative answer when the
target has nonpositive sectional curvature.
For positively curved targets, the answer depends on the homotopy
class, even for maps between surfaces. Eells and Wood \cite{EW}
proved that no map of degree one from a two-dimensional torus to a
two-sphere is harmonic for any choice of metrics on the two surfaces.
For further results on harmonic representatives, we refer to
Eells and Lemaire \cite{EL,EL2}.

For self-maps of a sphere, the Brouwer degree determines the homotopy
class. Throughout the paper both spheres carry the unit round metric
and the boundary orientation. With $\Delta=\divg\nabla$, a smooth map
$u\colon\Sph^n\to\Sph^n\subset\R^{n+1}$ is harmonic if
$\Delta u+|du|^2u=0$. In his pioneering work on harmonic mappings
of spheres, Smith \cite{Smith72,Smith} constructed harmonic
representatives of every degree for $1\le n\le7$.
 Peng and Tang \cite{PT97, PT98} made significant progress by constructing harmonic self-maps of degree two in infinitely many higher odd dimensions. Gastel \cite{Gastel} extended to dimensions $10$, $11$
and $17$ by joining three eigenmaps.   The question of Eells and Sampson for self-maps of $\Sph^n$   is the most important case of  S. T. Yau's problem  in \cite[Problem~112]{Yau}.

Our first theorem establishes the existence of harmonic representatives
of every degree in all dimensions and thus gives a complete affirmative
answer to the question of Eells and Sampson for self-maps of round
spheres.

\begin{theorem}\label{alldeg}
For every integer $n\ge1$ and every $d\in\Z$, there is a smooth
harmonic map $u\colon\Sph^n\to\Sph^n$ of degree $d$.
\end{theorem}

The difficulty in prescribing the degree changes with the dimension.
Write $d\mu=d\vol/\vol(\Sph^n)$ and
$\D(u)=\int_{\Sph^n}|du|^2\dmu$. By the degree formula and the
arithmetic--geometric mean inequality, we have
\begin{align*}
n^{n/2}|\deg u|\le\int_{\Sph^n}|du|^n\dmu.
\end{align*}
For $n=2$, rational maps and their complex conjugates attain equality
and hence minimize the Dirichlet energy in their degree classes.
For $n>2$, Eells and Sampson \cite{ES} observed that the energy of
a conformal dilation of $\Sph^n$ tends to zero as the dilation
factor tends to infinity. Precomposition with these dilations
preserves the degree of any smooth self-map and makes the energy
arbitrarily small. Thus the infimum of $\D$ in each
nonzero degree is zero and cannot be attained. Moreover, every
nonconstant harmonic self-map is unstable by the results of
Xin \cite{Xin80} and Leung \cite{Leung}.

A second difficulty arises in the classical join construction.
For $n\ge3$ and $k\ge2$, the join of the circle map of winding
number $k$ and the identity on $\Sph^{n-2}$ has the form
\begin{align*}
 (\sin\beta\,e^{i\theta},\cos\beta\,\omega)
 \longmapsto
 (\sin f(\beta)\,e^{ik\theta},\cos f(\beta)\,\omega),
 \quad \omega\in\Sph^{n-2}.
\end{align*}
The conditions $f(0)=0$ and $f(\pi/2)=\pi/2$ prescribe the degree
$k$, and the harmonic map equation reduces to a scalar ordinary
differential equation. A smooth harmonic join with $0<f<\pi/2$
in the interior exists precisely when $n\le7$ (see \cite{PR}).
For $n\ge8$, the quadratic form at the singular profile $f=0$
is nonnegative. For the general theory of harmonic joins, we
refer to Ding \cite{Ding}, Ratto \cite{Ratto89} and Eells--Ratto \cite{ER}.

Theorem~\ref{alldeg} leads to the question of multiplicity in a
fixed degree. Corlette and Wald \cite{CW} used Morse theory to
construct infinite families of harmonic maps between spheres.
Siffert \cite{Si16} obtained infinite families of harmonic self-maps
in dimensions $n\ge5$ with degrees in $\{\pm1,\pm3\}$.
We shall construct infinitely many harmonic self-maps in each
nonzero degree for every $n\ge3$ and describe their limiting
behavior.

In the classical join, a single function multiplies all coordinates
of the identity factor. We separate one real coordinate and allow
the two amplitudes to vary independently.
For $n\ge3$, we put $q=n-2$ and write
\begin{equation}\label{split}
 \R^{n+1}=(\C\oplus\R)\oplus\R^q,\qquad
 x=(z,t),\quad r=|x|,\quad s=|y|,\quad (x,y)\in\Sph^n .
\end{equation}
Let $Y_k\colon\Sph^2\to\Sph^2$ be the rational map $w\mapsto w^k$,
$k\ge1$, in stereographic coordinates, and set
\begin{align*}
 C(x,y)=(Y_k(x/r),0),\quad \Sigma=\{x=0\}\simeq\Sph^{n-3}.
\end{align*}
The map $C$ is weakly harmonic with $\D(C)=2k(n-1)$ and singular
orbit $\Sigma$ of codimension three. For an integer $d\ne0$, put
$k=|d|$. Let $R_d$ be the identity for $d>0$ and complex
conjugation in the first target plane for $d<0$, acting trivially
on the remaining coordinates. Write $C_d=R_d C$.

We use the action of $O(2)\times O(1)\times O(q)$ described in
Section~\ref{sec:blocks}, with weight $d$ in the first target
plane. Thus, for $z=\rho e^{i\theta}$ and $y=s\xi$ with $\xi\in\Sph^{q-1}$, the equivariant
maps have the form
\begin{align*}
u=(a e^{id\theta},b,c\xi).
\end{align*}
Here $c$ is the last amplitude on $\{s>0\}$. For $k>1$, the energy density of $Y_k$ varies with latitude.
We allow $a,b,c$ to depend both on $r$ and on the polar angle of
$x$. We denote by $\ieq(u)$ the Morse index of $\tfrac12\D$ on smooth
equivariant tangent fields along $u$. We use $H^1=W^{1,2}$ with norms taken in the ambient Euclidean space.

\begin{theorem}\label{main}
Let $n\ge3$ and $d\in\Z\setminus\{0\}$. There are smooth equivariant
harmonic maps $u_\ell\colon\Sph^n\to\Sph^n$ of degree $d$ such that
\begin{align*}
 \D(u_\ell)<\D(u_{\ell+1})<2|d|(n-1),\qquad
 \lim_{\ell\to\infty}\D(u_\ell)=2|d|(n-1),\qquad
 \lim_{\ell\to\infty}\ieq(u_\ell)=\infty .
\end{align*}
Moreover, $u_\ell\to C_d$ strongly in $H^1(\Sph^n)$ and smoothly
on compact subsets of $\Sph^n\setminus\Sigma$. For each $\ell$, the
last amplitude of $u_\ell$ takes both signs on $\{s>0\}$.
\end{theorem}

To prove Theorem~\ref{main}, we first take $d=k>0$ and write
$u=(W,V)$ with $W=(a e^{ik\theta},b)$ and $V=c\xi$.
Among sphere-valued equivariant maps with $V=0$, the cone $C$
minimizes $\D$ and is the unique minimizer with $a\ge0$ and
$tb\ge0$ (Lemma~\ref{ref}). We seek critical values below
$m=\D(C)$ by varying $V$.

Following the perturbation approach of Uhlenbeck \cite{Uhlenbeck},
we use a Ginzburg--Landau approximation as in Karpukhin and Stern
\cite{KS}. A linear term selects the signs of $a$ and $b$.
Let $\A$ and $\V$ be the spaces of equivariant $H^1$ fields
in the first two blocks and the last block, respectively, as in
Section~\ref{sec:blocks}. Minimizing the functional $\FF_\eps$ in
\eqref{gl} over $W$ gives the even functional
$J_\eps(V)=\min_{W\in\A}\FF_\eps(W+V)$ on $\V$ and preserves
the equivariant Morse index (Lemma~\ref{reduction}).
Let $l_{\eps,j}$ be the $j$th odd min--max value of $J_\eps$ and put
$m_j=\lim_{\eps\downarrow0}l_{\eps,j}$.

Since $\Sigma$ has codimension three and the mean of $|dY_k|^2$
on $\Sph^2$ is $2k$, radial variations of $V$ near $\Sigma$ lead,
after rescaling, to the quadratic form
\begin{align*}
 \int_0^\infty\big(\eta^2|\phi'(\eta)|^2-2k\phi(\eta)^2\big)\dd\eta .
\end{align*}
Since $2k$ exceeds the sharp Hardy constant $1/4$, we obtain
negative directions on $j$ disjoint annuli and hence $m_j<m$. Conversely, the
Borsuk--Ulam theorem gives a member of each odd family with $V$
orthogonal to the first $j-1$ elements of a fixed Hilbert basis.
Compactness in $L^2$ and minimality of $C$ on $\{V=0\}$ then give
$m_j\to m$ (Lemma~\ref{annuli}).

The critical points $u_{\eps,j}$ selected at level $l_{\eps,j}$
converge strongly in $H^1$ to $C$ as $j\to\infty$ and
$\eps\downarrow0$ simultaneously (Lemma~\ref{joint}). This keeps
both $a$ and $b$ nontrivial when we fix a sufficiently large $j$
and let $\eps\downarrow0$. Local hemisphere estimates off $\Sigma$
and the energy estimate \eqref{tube} near $\Sigma$ then give
strong $H^1$ convergence along a subsequence to a weakly harmonic
map $w_j$ of energy $m_j$. Length-preserving variations allow us
to pass the index bound $j-1$ to equivariant tangent fields
compactly supported off $\Sigma$
(Proposition~\ref{fixedprop}).

By Proposition~\ref{grad} and Lemma~\ref{class}, any nonconstant
transverse tangent map of $w_j$ must be the cone over $Y_k$.
The variations on disjoint annuli shrinking towards $\Sigma$
would then give infinitely many independent negative directions
for this fixed map. The index bound excludes this possibility,
and Proposition~\ref{removal} gives a smooth extension. Choosing the sign of the last block
so that $c_j=1$ on $\Sigma$ gives a map $v_j$ homotopic to the
normalization of $(z^k,t,y)$, hence of degree $k$.

Now keep finitely many annuli fixed and let $j\to\infty$.
A diagonal argument gives $v_j\to C$ strongly in $H^1$,
and local hemisphere estimates give smooth convergence off
$\Sigma$. The negative directions on these annuli persist for
large $j$, so $\ieq(v_j)\to\infty$. If $c_j\ge0$ along a
subsequence, the maximum principle and \eqref{pic} applied to
$c_j$ would make the scalar quadratic form nonnegative on each
fixed annulus, contradicting its negative limit on the chosen
tests. Hence $c_j$ changes sign for all large $j$. We select a subsequence with
strictly increasing energies and compose with $R_d$.

The strict energy inequalities distinguish these maps up to
isometries of the two spheres. Since $C_d$ has rank at most two
off $\Sigma$, the Jacobian vanishes there in the limit. Despite
strong $H^1$ convergence, the entire degree concentrates on $\Sigma$.

Let $\omega_n$ be the oriented volume form on $\Sph^n$ with
integral one, and let $\mu_\Sigma$ denote normalized volume on
$\Sigma$. For $n=3$, this measure assigns mass $1/2$ to each of
the two points. We write $u^*\omega_n$ for the pullback of $\omega_n$ by $u$.

\begin{corollary}\label{jac}
For the sequence in Theorem~\ref{main} and every Lipschitz function
$\varphi$ on $\Sph^n$,
\begin{equation}\label{jaclimit}
       \lim_{\ell\to\infty}\int_{\Sph^n}\varphi\,u_\ell^*\omega_n
                     =d\int_\Sigma\varphi\dd\mu_\Sigma .
\end{equation}
\end{corollary}

We now return to the full sequence of levels $m_j$, counting
repeated values with their original indices. The next theorem
relates the energy gap and the equivariant Morse index to a
single eigenvalue on $\Sph^2$.

For $m\ge1$ and a smooth real-valued potential $U$ on $\Sph^m$, we call
$\lambda$ an eigenvalue of $\Delta_{\Sph^m}+U$ if
$(\Delta_{\Sph^m}+U)\varphi=\lambda\varphi$ for some nonzero
smooth real-valued function $\varphi$. The largest eigenvalue is
\begin{align*}
 \lambda_{\max}(\Delta_{\Sph^m}+U)
 =\sup_{0\ne\varphi\in H^1(\Sph^m)}
 \frac{\displaystyle\int_{\Sph^m}
       \big(U\varphi^2-|\nabla\varphi|^2\big)\dmu}
      {\displaystyle\int_{\Sph^m}\varphi^2\dmu}.
\end{align*}
Here $d\mu$ is normalized volume on $\Sph^m$ and $\Delta=\divg\nabla$.
When $m=2$ and $U=|dY_k|^2$, we denote this eigenvalue by $\lambda_k$.
For $k=|d|$, put $v_{j,d}=R_d v_j$ whenever $v_j$ is obtained
at level $m_j$. The integer threshold $J_*(k)$ is given in
\eqref{threshold}.

\begin{theorem}\label{uniformmain}
Let $n\ge3$, $d\in\Z\setminus\{0\}$ and $k=|d|$. Put
\begin{align*}
 \lambda_k=\lambda_{\max}(\Delta_{\Sph^2}+|dY_k|^2),\qquad
 L_*(k)=\frac{\pi}{\sqrt{\lambda_k-1/4}} .
\end{align*}
There is an integer $J_*(k)$ independent of $n$ such that, for every
$j\ge J_*(k)$, there is a smooth equivariant harmonic map $v_{j,d}$
of degree $d$ with $\D(v_{j,d})=m_j$ and $\ieq(v_{j,d})\le j-1$.
For fixed $n$ and $k$, we have
\begin{align*}
 \log\frac{1}{2k-m_j/(n-1)}=jL_*(k)+O_{n,k}(1),
 \qquad \ieq(v_{j,d})=j+O_{n,k}(1).
\end{align*}
Moreover, $L_*(1)=2\pi/\sqrt7$ and $kL_*(k)\to\pi$ as $k\to\infty$.
\end{theorem}

The angular quadratic form has index one in the axisymmetric
class (see Lemma~\ref{anglemode}). On the negative mode we pass to
logarithmic radial coordinates and conjugate by the square root
of the radial weight. The limiting operator
$-d^2/dx_0^2+1/4-\lambda_k$ has first Dirichlet eigenvalue zero
on an interval of length $L_*(k)$. In Section~\ref{sec:quant} we
use slightly shorter intervals to bound the energy gap from above
and slightly longer ones to construct negative directions along
the smooth maps. In both estimates the corrections to the
interval lengths have bounded sum.

\medskip

The equivariant Morse indices in Theorem~\ref{main} tend to
infinity. We next show that for a higher-power perturbation of
the Dirichlet energy the Jacobians can concentrate even when the
full Morse index is fixed. Following Uhlenbeck \cite{Uhlenbeck},
for $n\ge3$ and $\eps>0$ we set
\begin{align*}
 p=2n,\qquad \delta=\eps^{1/(p-2)}=\eps^{1/(2n-2)}.
\end{align*}
For $1<a<\infty$ and $u\in W^{1,a}(\Sph^n,\Sph^n)$, write
$D_a(u)=\int_{\Sph^n}|du|^a\dmu$, so that $D_2=\D$.
We consider the functional
\begin{align*}
 \Et(u)=D_2(u)+\eps D_p(u),\qquad u\in W^{1,p}(\Sph^n,\Sph^n).
\end{align*}
For the approximation of relaxed energies, see also Giaquinta,
Hong and Yin \cite{GHY}.

Since $p>n$, $W^{1,p}$ is an algebra and embeds compactly into
$C^0$. Near any map $v$ the chart $X\mapsto (v+X)/|v+X|$ is
defined on the space of $W^{1,p}$ fields with $X\cdot v=0$.
The inverse chart is $w\mapsto w/(v\cdot w)-v$ on a neighborhood of $v$.
The functional is $C^2$ in these charts, since $p=2n$ is even.
The full Morse index $\ind_{\Et}(u)$ of a critical point $u$ is the largest dimension of
a subspace of this tangent space on which the Hessian is negative
definite. No symmetry is imposed on the variations.
Uniformly close maps are homotopic, so the degree is locally
constant. Since $p/2=n$, testing in the direction $X-(X\cdot u)u$ for an
ambient field $X$ gives the Euler equation
\begin{equation}\label{u:EL}
 -\divg( (1+n\eps |du|^{p-2})\,du)=(1+n\eps |du|^{p-2}) |du|^2 u.
\end{equation}

Suppose that $u_\eps$ solves \eqref{u:EL} and $\eps D_p(u_\eps)\to0$.
By H\"older's inequality, we obtain
\begin{align*}
 \eps\int|du_\eps|^{p-1}\dmu
 \le \eps^{1/p}\big(\eps D_p(u_\eps)\big)^{(p-1)/p}\to0 .
\end{align*}
Thus both perturbation terms vanish in distributions. If
$u_\eps\to u$ strongly in $H^1$, then $|du_\eps|^2\to|du|^2$ in
$L^1$. Since $|u_\eps|=1$, we deduce that $u$ is weakly harmonic.

For $n\ge3$, the identity on $\Sph^n$ has Morse index $n+1$ by
Mazet \cite{Mazet} and Smith \cite{SmithVar}. We obtain critical
points of this index whose degrees differ from that of the limiting
isometry by any prescribed nonzero integer.
The symbol $\asymp$ means two-sided bounds uniform in the small
parameter, with the degree and dimension fixed.
We denote the limiting isometry by $R$ and its degree by $\sigma$. We write $\delta_x$ for the Dirac measure of mass one at $x$ and
$\stackrel{*}{\rightharpoonup}$ for weak-$*$ convergence of finite
signed measures. We denote the distinct concentration points by
$x_1,\ldots,x_L$ and the corresponding masses by $\nu_1,\ldots,\nu_L$.

\begin{theorem}\label{p:saddle}
Let $n\ge3$ and $p=2n$. Fix $d\in\Z$ and $\sigma\in\{1,-1\}$ with $d\ne\sigma$.
For every sufficiently small $\eps>0$, there is a critical point
$u_\eps$ of $\Et$ of degree $d$ with
\begin{align*}
 \ind_{\Et}(u_\eps)=n+1,\qquad
 \Et(u_\eps)-n\asymp\eps D_p(u_\eps)\asymp\delta^{n-2}.
\end{align*}
After orientation-preserving target rotations,  the maps $u_\eps$ converge
strongly in $W^{1,\ell}$ for every $1\le \ell<n$ to a fixed isometry $R$
of degree $\sigma$. Along a subsequence,
\begin{align*}
 u_\eps^*\om_n\ \stackrel{*}{\rightharpoonup}\
 \sigma\om_n+\sum_{j=1}^{L}\nu_j\delta_{x_j},
 \qquad \nu_j\in\Z,\quad \sum_j \nu_j=d-\sigma.
\end{align*}
\end{theorem}

In the proof of Theorem~\ref{p:saddle}, we maximize
$\Et(T_a\circ v)$ over a small $(n+1)$-parameter family of
conformal transformations $T_a$ of the target. We then minimize
this maximum over maps of degree $d$ satisfying
$\int v\dmu=0$ and $\sigma\det\big(\int v(x)x^{\mathsf T}\dmu\big)\ge0$.
At the resulting critical point the Hessian splits into a negative
definite form in the $n+1$ conformal directions and a nonnegative
form on the centered slice. This gives the full index $n+1$.
A covering argument localizes the Jacobian defect at finitely
many points, and the local degrees give the integer weights.

To obtain concentration along a subsphere of positive dimension,
we return to the join construction. Let $I$ be a finite nonempty
index set and write $\R^{m_I}=\bigoplus_{i\in I}\R^{m_i}$, where
$m_i\ge2$ and $m_I=\sum_{i\in I}m_i>2$. For each $i\in I$, prescribe
an eigenmap $\Psi_i\colon\Sph^{m_i-1}\to\Sph^{m_i-1}$ whose components
are spherical harmonics of order $\ell_i\ge1$. Put $r_i=|x_i|$,
$\eta_i=x_i/r_i$ for $r_i>0$ and $\mathbf r=(r_i)_{i\in I}$.
A join has the form
\begin{align*}
 Y(x)=\big(f_i(\mathbf r)\Psi_i(\eta_i)\big)_{i\in I},
 \qquad x\in\Sph^{m_I-1},\qquad \sum_{i\in I}f_i^2=1 .
\end{align*}
We call a factor active if $f_i\not\equiv0$ and write
$J=\{i\in I:f_i\not\equiv0\}$ and $m_J=\sum_{j\in J}m_j$.
By the order principle (Theorem~\ref{order}), if a Dirichlet
minimizer in this $H^1$ join class has $J\subsetneq I$, then
\begin{align*}
                 \max_{j\in J}\ell_j<\min_{i\in I\setminus J}\ell_i .
\end{align*}
Suppose that $Y$ is a Dirichlet minimizer with nonnegative
amplitudes $F=(F_i)_{i\in J}$ and all factors active, so that $J=I$. Adjoin an eigenmap
$\Psi\colon\Sph^{h-1}\to\Sph^{h-1}$ of order
$k\ge\max\{2,\max_{i\in J}\ell_i\}$, where $h\ge2$ and
$h+m_J=n+1$. Assume that all the eigenmaps have nonzero degree.
Write $x=(z\xi,r\omega)\in\Sph^n\subset\R^h\oplus\R^{m_J}$
with $\xi\in\Sph^{h-1}$, $\omega\in\Sph^{m_J-1}$ and
$r,z\ge0$. Put $\iota(\xi)=(\xi,0)$, $\Gamma=\iota(\Sph^{h-1})$,
$d_J=\prod_{i\in J}\deg\Psi_i$ and $d=d_J\deg\Psi$. Set
\begin{align*}
 \Lambda=\lambda_{\max}(\Delta_{\Sph^{m_J-1}}+|dY|^2),\qquad
 L_k=s(m_J-2-s),\qquad s=\min\{k,(m_J-2)/2\}.
\end{align*}
For the enlarged join, we take $n=h+m_J-1$, $p=2n$ and
$\delta=\eps^{1/(p-2)}$. Let $m$ denote the minimum of $D_2$ in the enlarged $H^1$ join
class. For $\eps>0$, let $u_\eps$ be a minimizer of $\Et$ with
nonnegative amplitudes in the corresponding $W^{1,p}$ class.
For $r>0$, we write $C_Y(z\xi,r\omega)=(0,Y(\omega))$ for the cone over $Y$. We use
$\omega_{h-1}$ for the normalized oriented volume form on $\Sph^{h-1}$
and $\iota_*$ for the pushforward of measures by $\iota$.
We use $\ell$ for the Sobolev exponent in the limit $\eps\downarrow0$.

\begin{theorem}\label{p:join}
Each $u_\eps$ has degree $d$ and is a critical point of $E_\eps$
on the full mapping space. If $\Lambda>L_k$, the maps converge
strongly in $W^{1,p}$ to a smooth harmonic map of degree $d$.

If $\Lambda\le L_k$, the maps converge strongly in $W^{1,\ell}$
for $1\le \ell<m_J$ to $C_Y$, a weakly harmonic map
singular along $\Gamma$. In this case
\begin{align}
 D_2(u_\eps)-m&\asymp\eps D_p(u_\eps)
                    \asymp\delta^{m_J-2},\label{p:core}\\
 D_{m_J}(u_\eps)&\asymp|\log\delta|,\qquad
 D_\ell(u_\eps)\asymp\delta^{m_J-\ell}\quad(m_J<\ell\le p).\label{p:rates}
\end{align}
If in addition $m_i>h$ for every $i\in J$, then, as signed measures,
\begin{equation}\label{p:line}
 u_\eps^*\omega_n\ \stackrel{*}{\rightharpoonup}\
             d_J\,\iota_*(\Psi^*\omega_{h-1}).
\end{equation}
\end{theorem}

By the order principle, a Dirichlet minimizer that omits any
factor must omit $\Psi$. The angular reduction and uniqueness of
the nonnegative minimizer on $\Sph^{m_J-1}$ then leave only the
cone over $Y$. Testing the second variation at this cone in the
new factor gives the necessary condition $\Lambda\le L_k$.
Conversely, completing the square in the radial variable shows
that this condition suffices for minimality, even at equality.
The estimates in \eqref{p:rates} identify the codimension of
$\Gamma$ as the critical integrability exponent of $du_\eps$.

The paper is organized as follows. Sections~\ref{sec:blocks}--\ref{sec:normal}
contain the equivariant min--max construction, the compactness
argument and the transverse estimates. In Section~\ref{sec:tangent}
we complete the proof of Theorem~\ref{main}, deduce
Theorem~\ref{alldeg} and prove Corollary~\ref{jac}.
Sections~\ref{sec:quant} and~\ref{sec:pert} contain the proofs of
Theorems~\ref{uniformmain} and~\ref{p:saddle}, respectively.
In Section~\ref{sec:joins} we establish the order principle and
prove Theorem~\ref{p:join}. Section~\ref{sec:examples} gives explicit
spectral estimates for joins involving quintic eigenmaps.

\section{Equivariant maps and variational reduction}\label{sec:blocks}

Fix $n\ge3$ and $k\ge1$, put $q=n-2$ and use \eqref{split}.
We write $Y=Y_k$. Integrals without a domain are over $\Sph^n$
unless a radial variable or a Euclidean chart is specified.
On each sphere $d\mu$ denotes normalized volume.

Put $\rho=|z|$, $\theta=\arg z$, $\xi=y/s$. The compact group
$O(2)\times O(1)\times O(q)$ acts on the domain in the usual way.
In the first target plane the rotation through $\beta$ acts by
rotation through $k\beta$, with complex conjugation acting by
conjugation. In the other two target spaces use the standard
actions. For $g$ in this group, let $\tau(g)$ be the target
action. We act on fields by $u\mapsto\tau(g)u(g^{-1}\cdot)$.
This action is isometric for both the $L^2$ and the Dirichlet
inner products. We denote the group average by $\Pi$.
The fixed subspace of
$H^1(\Sph^n,\R^{n+1})$ consists of fields of the form
\begin{equation}\label{ansatz}
 u=(a e^{ik\theta},b,c\,\xi)=(W,V).
\end{equation}
Here $a,b,c$ are real functions of $\rho,t,s$ with $a,c$ even in
$t$ and $b$ odd in $t$. The reflections in the two orthogonal
groups force the indicated real radial components. For $q=1$, the
last entry is $c\,\sgn y$ and is odd in $y$. All definitions at
this stage are almost everywhere. To see the description for
Sobolev maps, first average smooth approximations. For a smooth
invariant field, take $z=\rho>0$ and $y=se_1$. At this point
complex conjugation fixes the first entry and $O(q-1)$ fixes
precisely the line $\R e_1$ for the last entry when $q\ge2$.
Move the point by the group action and use the two reflections
in $t$ and, for $q=1$, in $y$. The representation passes to the
$L^2$ limit by projection onto $e^{ik\theta}$ and $\xi$.
Conversely every reconstructed $H^1$ field of this form is fixed.

Write $\A$ for the closed Hilbert space of the first two blocks
$W$, and $\V$ for that of the last block $V$. We extend $W$ and $V$ by zero in the complementary target factors,
so that $u=W+V$.
The two spaces are orthogonal for both inner products.
The mean of an equivariant field is fixed by the target action.
Since $k\ge1$, the only vector fixed by all three factors is zero.
We equip each space with the norm $\D^{1/2}$. This is equivalent to the $H^1$
norm by Poincar\'e's inequality. Away from the axes we have
\begin{equation}\label{density}
 |du|^2=|da|^2+\frac{k^2a^2}{\rho^2}+|db|^2
       +|dc|^2+\frac{q-1}{s^2}c^2 .
\end{equation}
Indeed $d(e^{ik\theta})$ is orthogonal to $e^{ik\theta}$,
$|d\theta|^2=\rho^{-2}$ and $\xi\cdot d\xi=0$ with
$|d\xi|^2=(q-1)s^{-2}$. For $q=1$, the last potential is zero
and the signed entry has zero trace on $y=0$. The Sobolev
conditions on the amplitudes are those of the reconstructed
vector fields. The following cutoff argument permits testing
the scalar equations away from the respective axes.

\begin{lemma}\label{axes}
For every $u\in\A\oplus\V$, cutoffs of the first component away
from $\rho=0$, the second away from $t=0$ and the last away from
$s=0$ converge in $H^1$ to the corresponding components. The
changes $a\mapsto |a|$ and $b\mapsto\sgn(t)|b|$ preserve membership
and the energy of the reconstructed vector. Moreover, with $r=|x|=\sqrt{\rho^2+t^2}$ and $\rho=|z|$, we have
\begin{equation}\label{transhardy}
  \int\frac{|v|^2}{r^2}\dmu\le C_n\int(|dv|^2+|v|^2)\dmu
                 \qquad(v\in H^1(\Sph^n)).
\end{equation}
\end{lemma}
\begin{proof}
Let $0\le\chi_h\le1$ be smooth, with $\chi_h=0$ on $[0,h]$,
$\chi_h=1$ on $[2h,\infty)$ and $|\chi_h'|\le2/h$.
For $(U,\lambda)=(ae^{ik\theta},\rho)$ or $(c\xi,s)$ with $q\ge2$
in the second case, \eqref{density} gives
\begin{align*}
 \|(1-\chi_h(\lambda))U\|_{H^1}^2
 \le C\int_{\lambda<2h}
 \left(|U|^2+|dU|^2+\frac{|U|^2}{\lambda^2}\right)\dmu\to0 .
\end{align*}
For $\tau=t$ or, if $q=1$, $\tau=y$, use the chart
$(\tau,\sqrt{1-\tau^2}\,\eta)$ on $|\tau|<1/2$. The signed
component $v$ has zero trace by oddness. For almost every $\eta$, one has
\begin{align*}
 \int_0^{1/2}\frac{|v(\tau,\eta)|^2}{\tau^2}\dd\tau
        \le4\int_0^{1/2}|\p_\tau v(\tau,\eta)|^2\dd\tau
\end{align*}
by integration by parts and approximation. The same bound on
$(-1/2,0)$ gives the cutoff estimate for $\lambda=|\tau|$.
The sign changes preserve \eqref{density} by the Sobolev chain rule.

For $f\in C_c^\infty(\R^3)$, $\divg(x/|x|^2)=|x|^{-2}$ gives
\begin{align*}
 0\le\int_{\R^3}\left|\nabla f+\frac{xf}{2|x|^2}\right|^2\dd x
 =\int_{\R^3}|\nabla f|^2\dd x-\frac14\int_{\R^3}\frac{f^2}{|x|^2}\dd x.
\end{align*}
In the chart $(x,\sqrt{1-|x|^2}\,\xi)$, choose
$\eta\in C_c^\infty(B_{1/2})$ equal to one on $B_{1/4}$. Applying
this bound to $\eta v$ for each $\xi$ and integrating gives
\begin{align*}
 \int\frac{|v|^2}{r^2}\dmu
 \le C_n\int_{r<1/2}|d(\eta v)|^2\dmu+16\int|v|^2\dmu
 \le C_n'\|v\|_{H^1}^2 .
\end{align*}
\qedhere
\end{proof}

Write $x/r=(\sin\alpha\,e^{i\theta},\cos\alpha)$ and set
\begin{align*}
 f(\alpha)=2\arctan\!\left(\tan^k(\alpha/2)\right),\qquad
 A(\alpha)=\sin f(\alpha),\qquad B(\alpha)=\cos f(\alpha).
\end{align*}
Then $Y=Y_k=(A e^{ik\theta},B)$. We also regard $A$ and $B$ as
functions on $\Sph^n\setminus\Sigma$ via the projection $(x,y)\mapsto x/r$.
In the chart $w=\tan(\alpha/2)e^{i\theta}$ the map $Y_k$ is $w\mapsto w^k$.
Near the opposite pole use the reciprocal coordinates on both
spheres. The map is smooth and
$f(\pi-\alpha)=\pi-f(\alpha)$, so $A>0$ off the poles and
$B$ has the sign of $\cos\alpha$. Differentiation gives
\begin{align*}
 f'&=\frac{k\sin f}{\sin\alpha},\qquad\qquad\quad
 f''+\cot\alpha\,f'-\frac{k^2\sin f\cos f}{\sin^2\alpha}=0,\\
 |dY|^2&=(f')^2+\frac{k^2\sin^2 f}{\sin^2\alpha},\quad
 \deg Y=\frac{k}{2}\int_0^\pi f'\sin f\dd\alpha=k.
\end{align*}
The degree formula follows by integration of the target area form.
In the Laplacian $\p_{\alpha\alpha}+\cot\alpha\,\p_\alpha+
\sin^{-2}\alpha\,\p_{\theta\theta}$, the component of $\Delta Y$
along $\p_fY$ vanishes by the second identity, and the component
along $i e^{ik\theta}$ vanishes by direct differentiation.
The radial component is $-|dY|^2 Y$. This proves harmonicity
and gives
\begin{equation}\label{angular}
 e_Y=|dY|^2=2(f')^2,\qquad
 \int_{\Sph^2}e_Y\dmu
   = k\int_0^\pi f'\sin f\dd\alpha=2k .
\end{equation}
For the reference map $C$, we claim that
\begin{equation}\label{cone}
 C(x,y)=(Y(x/r),0),\quad e_C=|dC|^2=r^{-2}e_Y(x/r),
 \quad m=\D(C)=2k(n-1).
\end{equation}
In the coordinates $(r,\omega,\xi)$ with
$\omega=x/r$, the metric and the marginal density of $r$ are
\begin{equation}\label{sphere:metric}
 \frac{\dd r^2}{1-r^2}+r^2 g_{\Sph^2}+(1-r^2)g_{\Sph^{q-1}},
 \quad b_q r^2 (1-r^2)^{(q-2)/2}\dd r ,
 \quad b_q=\frac{2}{\operatorname{Beta}(3/2,q/2)} .
\end{equation}
We use probability measures in the two angular variables. For
$q=1$, the angular measure on $\Sph^0$ assigns mass $1/2$ to each
point. To obtain \eqref{sphere:metric}, differentiate
$(r\omega,\sqrt{1-r^2}\,\xi)$, using orthogonality of the
radial and angular derivatives, and normalize the volume.
In particular,
\begin{align*}
 \int r^{-2}\dmu
 =\frac{\int_0^1(1-r^2)^{(q-2)/2}\dd r}
        {\int_0^1 r^2(1-r^2)^{(q-2)/2}\dd r}=q+1 .
\end{align*}
Indeed the difference of the numerator and $q+1$ times the
denominator is the integral of the derivative of
$r(1-r^2)^{q/2}$. By \eqref{angular}, we obtain the energy formula in \eqref{cone}. Only the $\omega$ derivatives act on $C$,
so $-\Delta C=e_C C$ classically away from $\Sigma$, including
at $s=0$ by smoothness there. For later use, the radial cutoffs
from Lemma~\ref{axes} satisfy
\begin{equation}\label{capacity}
 \mu\{r<2h\}\le C_q h^3,\qquad
 \int |d\chi_h(r)|^2\dmu\le C_q h,\qquad
 \int_{r<2h} e_C\dmu\le C_{q,k}h .
\end{equation}
By these bounds, we have $\chi_h C\to C$ in $H^1$. Since
$\chi_h C\in\A$, we deduce that $C\in\A$. Testing the equation with $\chi_h$ times a
smooth field and using the Cauchy--Schwarz inequality on the differentiated
cutoff then gives the weak equation on the whole sphere.

\begin{lemma}\label{ref}
For $W=(a e^{ik\theta},b)\in\A$, one has
\begin{equation}\label{refB}
 \B_C(W):=\int (|dW|^2-e_C|W|^2)\dmu\ge0 .
\end{equation}
Equality implies $a=\alpha_0 A$ and $b=\beta_0 B$ for real
constants $\alpha_0,\beta_0$. Consequently $m$ is the minimum
of $\D$ on unit-length maps in $\A$. Among these maps satisfying
$a\ge0$ and $tb\ge0$, the only minimizer is $C$.
\end{lemma}
\begin{proof}
Away from $\rho=0$ and on $t>0$, respectively, the positive
functions $A$ and $B$ satisfy
\begin{align*}
 (-\Delta+k^2/\rho^2-e_C)A=0,\qquad (-\Delta-e_C)B=0.
\end{align*}
For a positive $C^1$ weak solution $h$ of $(-\Delta+P)h=g$,
the identity
\begin{equation}\label{pic}
 \int (|dv|^2+Pv^2)\dmu
 =\int h^2|d(v/h)|^2\dmu+\int(g/h)v^2\dmu
\end{equation}
holds for compactly supported scalar tests in the positive region.
For a smooth test $v$, the compactly supported function
$v^2/h$ is an admissible weak test, and
$|dv|^2-dh\cdot d(v^2/h)=h^2|d(v/h)|^2$ gives the formula.
In applications the potential and $g/h$ are bounded locally
in the positive region, so density permits compactly supported
$H^1$ tests there. For $a$, the cutoff error is
at most $C_1\int_{\rho<2h_0}a^2/\rho^2\dmu=o(1)$ at cutoff radius
$h_0$. For $b$, use the corresponding estimate in $|t|<2h_0$
by the one-dimensional Hardy inequality for zero trace. For $t<0$, apply \eqref{pic} with $-B$.
Since $e_C\le K(k)/r^2$, convergence in $H^1$ of the cutoffs
implies convergence in $L^2(e_C\,d\mu)$ by \eqref{transhardy}.
On each compact set away from the corresponding axis the
cutoffs eventually equal one. Hence Fatou's lemma gives
\begin{align*}
 \B_C(W)\ge
 \int_{\rho>0} A^2|d(a/A)|^2\dmu
 +\int_{t\ne0} B^2|d(b/B)|^2\dmu .
\end{align*}
Equality in \eqref{refB} forces $a/A$ to be constant on the
connected set $\{\rho>0\}$ and $b/B$ to be constant on each
hemisphere. Oddness of both $b$ and $B$ identifies the last
two constants. The unit constraint and signs then
give $\alpha_0=\beta_0=1$, since $A^2+B^2=1$ and $A^2$ is
nonconstant.
\end{proof}

Lemma~\ref{ref} identifies the least energy on the fixed set of
the reflection $(W,V)\mapsto(W,-V)$ among unit fields. To vary
$V$ in a linear space we relax the unit constraint. We choose
the potential to agree with the usual quartic potential near the
unit sphere and to have bounded Hessian on the entire target
space. This makes the functional twice continuously differentiable
on $H^1$ in every dimension.

Let $P\in C^\infty([0,\infty))$ be convex, equal to
$(1-\sigma)^2/2$ for $0\le \sigma\le2$, with $0\le P''\le1$ and
$P''=0$ for $\sigma\ge3$. Such a function is obtained by integrating
a smooth cutoff twice with the prescribed values at $2$.
The map $v\mapsto P(|v|^2)$ on Euclidean space has bounded
second derivative, since
\begin{align*}
 D^2[P(|v|^2)]=2P'(|v|^2)I+4P''(|v|^2)v\otimes v .
\end{align*}
The elementary lower bound
\begin{equation}\label{lengthcontrol}
              P(\sigma)\ge\tfrac12(\sqrt \sigma-1)^2,\qquad \sigma\ge0 ,
\end{equation}
follows from the quadratic formula up to $2$ and from
$P(\sigma)\ge \sigma-3/2$ beyond $2$. Put $Z=(z^k,t,0)$ and, for $0<\eps<1$, define
\begin{equation}\label{gl}
 \FF_\eps(u)=\D(u)+\eps^{-2}\int P(|u|^2)\dmu
                     -2\eps\int Z\cdot u\dmu,\qquad u=W+V .
\end{equation}
With $\vartheta$ denoting the Ginzburg--Landau multiplier,
the weak Euler equation for a critical point on $\A\oplus\V$ is given by
\begin{equation}\label{gleq}
 -\Delta u=\vartheta u+\eps Z,\qquad
 \vartheta=-\eps^{-2}P'(|u|^2).
\end{equation}
Equation \eqref{gleq} holds for all ambient test fields since the
differential at a fixed vector is invariant under the group action. The
same reasoning applies to the first two equations alone at a
minimum over $W$ for fixed $V$. More explicitly, $\Pi$ preserves
the first two target blocks, $Z$ is fixed by $\Pi$ and
\begin{align*}
 \tfrac12\FF_\eps'(u)[X]=
 \int(du\cdot dX-\vartheta u\cdot X-\eps Z\cdot X)\dmu
              =\tfrac12\FF_\eps'(u)[\Pi X].
\end{align*}
This proves the claim for arbitrary ambient $H^1$ tests supported
in those target components.

For fixed $\eps$, \eqref{gl} is $C^2$ on the Hilbert space.
To see continuity of the second derivative, put
$L(v)=P(|v|^2)$. If $u_i\to u$ in $H^1$, then
$L''(u_i)\to L''(u)$ in $L^{n/2}$ by boundedness and convergence
in measure. By H\"older's inequality and the Sobolev embedding
$H^1\hookrightarrow L^{2n/(n-2)}$, we obtain, for $X,D\in H^1$,
\begin{align*}
 \left|\int (L''(u_i)-L''(u))[X,D]\dmu\right|
 \le C\|L''(u_i)-L''(u)\|_{n/2}\|X\|_{H^1}\|D\|_{H^1}.
\end{align*}
Hence the bilinear forms converge in operator norm.
The fundamental theorem of calculus on $u+tX$, applied first to
$L$ and then to $L'$, gives the Fr\'echet derivatives. The same
bound holds uniformly for $0\le t\le1$ as $\|X\|_{H^1}\to0$. In particular, for $X\in\A\oplus\V$,
\begin{equation}\label{hessian}
 \tfrac12\FF_\eps''(u)[X,X]=\int
 \left(|dX|^2-\vartheta |X|^2+
 2\eps^{-2}P''(|u|^2)(u\cdot X)^2\right)\dmu .
\end{equation}
The potential integral is continuous under strong
$L^2$ convergence, by at most linear growth of $L'$. Also we have from Poincar\'e's inequality that
\begin{equation}\label{coerc}
 \FF_\eps(u)\ge \tfrac12\D(u)+\eps^{-2}\int P(|u|^2)\dmu-C_1\eps^2.
\end{equation}
 Here and below constants may depend
on $n,k$. In estimates for a \emph{fixed} $\eps$ they may depend
on $\eps$ as well. If $\FF_\eps(u_\eps)$ is bounded above as $\eps\downarrow0$,
then by \eqref{lengthcontrol} and \eqref{coerc} we obtain
\begin{equation}\label{basic}
 \norm{u_\eps}_{H^1}\le C_1,\qquad
 \norm{\,|u_\eps|-1\,}_2\le C_1\eps.
\end{equation}
Every weak $H^1$ subsequential limit therefore has length one by
compactness in $L^2$.

For fixed $V$, the source $Z$ in \eqref{gl} determines the signs of
the minimizing $W$. By \eqref{pic}, we obtain the positivity
estimates in \eqref{coerciveform}, which allow us to minimize over
$W$ while preserving the Morse index. For a continuous quadratic form $Q$ on a real space $E$,
write
\begin{align*}
 \ind_E Q=\sup\{\dim L:L\subset E\ \text{linear},\
                   Q(X)<0\text{ for all }0\ne X\in L\}.
\end{align*}

\begin{lemma}\label{reduction}
For each $V\in\V$, there is a unique minimizer $W_\eps(V)$ of
$\FF_\eps(W+V)$ over $\A$. The amplitudes of $W_\eps(V)$ satisfy
\begin{align*}
 a>0\ \text{on }\{\rho>0\},\qquad b>0\ \text{on }\{t>0\}.
\end{align*}
The map $W_\eps$ is $C^1$ and $W_\eps(-V)=W_\eps(V)$. The functional
\begin{align*}
 J_\eps(V)=\FF_\eps(W_\eps(V)+V)
\end{align*}
is even and $C^2$. With respect to the Dirichlet inner product on
$\V$, the gradient of $J_\eps$ is $2V$ plus a map taking bounded sets to relatively
compact sets. If $V$ is critical for $J_\eps$, then $u=W_\eps(V)+V$
solves \eqref{gleq}, and
\begin{equation}\label{schur}
 \ind_{\A\oplus\V}\FF_\eps''(u)=\ind_{\V}J_\eps''(V).
\end{equation}
\end{lemma}

\begin{proof}
By \eqref{coerc} and compactness in $L^2$, a minimizer $W$ exists.
For $\widetilde W=(|a|e^{ik\theta},\sgn(t)|b|)$, Lemma~\ref{axes} gives
\begin{align*}
 0&\le\FF_\eps(\widetilde W+V)-\FF_\eps(W+V)\\
 &=-2\eps\int\big(\rho^k(|a|-a)+|tb|-tb\big)\dmu\le0.
\end{align*}
Hence $a\ge0$ and $tb\ge0$. For fixed $V$, stationarity in $W$ and
the averaging identity after \eqref{gleq} give, with
$\vartheta=-\eps^{-2}P'(|W|^2+|V|^2)$,
\begin{equation}\label{abeq}
 (-\Delta+k^2/\rho^2-\vartheta)a=\eps\rho^k,\qquad
 (-\Delta-\vartheta)b=\eps t .
\end{equation}
The first equation holds on $\rho>0$, where
$|d\theta|^2=\rho^{-2}$, $\Delta\theta=0$ and $da\cdot d\theta=0$.
If $W\in L^{p_0}$ for $1<p_0<\infty$, then
$-\Delta W=\vartheta W+\eps Z\in L^{p_0}$, since
$\|\vartheta\|_\infty\le\eps^{-2}\|P'\|_\infty$. By elliptic regularity
and the Sobolev embedding,
\begin{align*}
 W\in W^{2,p_0}\hookrightarrow
 \begin{cases}
 L^{np_0/(n-2p_0)},&2p_0<n,\\
 L^a\ (a<\infty),&2p_0=n,\\
 L^\infty,&2p_0>n.
 \end{cases}
\end{align*}
Iterating from $p_0=2$ and taking $p_0>n/(1-\gamma)$ gives
$W\in C^{1,\gamma}$ for $0<\gamma<1$. The strong maximum principle
in \eqref{abeq}, with a sufficiently large constant added to the
zero-order term, gives the strict signs.

For a field $D=(d_1e^{ik\theta},d_2)\in\A$, put
\begin{align*}
 \B_\vartheta(D)=\int (|dD|^2-\vartheta|D|^2)\dmu.
\end{align*}
By \eqref{pic}, \eqref{abeq}, reflection and the same cutoffs as
in Lemma~\ref{ref}, we obtain
\begin{equation}\label{coerciveform}
 \B_\vartheta(D)\ge\eps\int
    \left(\frac{\rho^k}{a}d_1^2+\frac{t}{b}d_2^2\right)\dmu>0
                  \quad\text{if }D\ne0 .
\end{equation}
To justify the divisions, first take the cutoffs in Lemma~\ref{axes}.
On their supports $a$ and $|b|$ are bounded below in the respective
equations. For $t<0$, both the solution and the right side of the
second equation change sign. Fatou's lemma gives the two integrals
in \eqref{coerciveform} with finite sum, and their weights are
positive almost everywhere. Put
$\sigma=|W+V|^2$ and $\sigma'=|W+D+V|^2$. Since the blocks are orthogonal,
\begin{align*}
 P(\sigma')-P(\sigma)\ge P'(\sigma)(\sigma'-\sigma)
                =P'(\sigma)(2W\cdot D+|D|^2).
\end{align*}
The first variation in $W$ therefore gives
\begin{align*}
 \FF_\eps(W+D+V)-\FF_\eps(W+V)\ge \B_\vartheta(D).
\end{align*}
In fact the linear terms are
$2\int(dW\cdot dD-\vartheta W\cdot D-\eps Z\cdot D)\dmu=0$.
This proves uniqueness. If $\D(D_i)=1$ and $\B_\vartheta(D_i)\to0$,
take $D_i\rightharpoonup D$ in $H^1$ and $D_i\to D$ in $L^2$. Then
\begin{align*}
 \int\vartheta|D|^2\dmu=\lim_i(1-\B_\vartheta(D_i))=1,\qquad
 D\ne0,\qquad\B_\vartheta(D)=\D(D)-1\le0 ,
\end{align*}
contrary to \eqref{coerciveform}. Thus by \eqref{hessian}, for some
$c_{\eps,V}>0$,
\begin{align*}
 \tfrac12\partial_{WW}^2\FF_\eps(W+V)[D,D]
  =\B_\vartheta(D)+2\eps^{-2}\int P''(\sigma)(W\cdot D)^2\dmu
  \ge c_{\eps,V}\D(D).
\end{align*}

For $V_i\to V$ in $\V$, put $W_i=W_\eps(V_i)$. Comparison with
$W=0$ and \eqref{coerc} give, after extraction, $W_i\rightharpoonup W$
in $H^1$ and $W_i\to W$ in $L^2$. Then
\begin{align*}
 \FF_\eps(W_\eps(V)+V)&\le\FF_\eps(W+V)\le\liminf_i\FF_\eps(W_i+V_i)\\
 &\le\limsup_i\FF_\eps(W_\eps(V)+V_i)=\FF_\eps(W_\eps(V)+V).
\end{align*}
Hence $W=W_\eps(V)$ and $\D(W_i)\to\D(W)$, so $W_i\to W$ in $\A$.
By Lax--Milgram, $\partial^2_{WW}\FF_\eps\colon\A\to\A^*$ is
invertible here. The implicit function theorem applied to
$\partial_W\FF_\eps=0$ gives $W_\eps\in C^1(\V,\A)$.
Since $\FF_\eps(W-V)=\FF_\eps(W+V)$, uniqueness gives $W_\eps(-V)=W_\eps(V)$.

For $D\in\V$, the first derivative of $J_\eps$ is
\begin{align*}
 J_\eps'(V)D=2\int(dV\cdot dD-\vartheta V\cdot D)\dmu .
\end{align*}
The right hand side is $C^1$ as a map to $\V^*$, being the
restriction of $\partial_V\FF_\eps$ to the $C^1$ graph.
For the inclusion $i\colon\V\to L^2$, the Riesz representative of $J_\eps'(V)$ is
$2V-2i^*(\vartheta V)$. The bound
$\|\vartheta V\|_2\le\eps^{-2}\|P'\|_\infty\|V\|_2$
and compactness of $i^*$ prove the compactness assertion.

At a critical point of $J_\eps$ both first variations vanish.
Write $L_{ij}$ for the Hessian blocks of $\FF_\eps$, the first
index referring to the range. Differentiating
$\partial_W\FF_\eps(W_\eps(V)+V)=0$ and then $J_\eps'$ gives
\begin{align*}
 W_\eps'=-L_{WW}^{-1}L_{WV},\qquad
 J_\eps''=L_{VV}-L_{VW}L_{WW}^{-1}L_{WV}.
\end{align*}
Here the bounded operators are read via the Riesz isomorphisms,
and coercivity gives a bounded inverse for $L_{WW}$. For
$D\in\A$ and $E\in\V$, set $\widetilde D=D+L_{WW}^{-1}L_{WV}E$.
The linear change $(D,E)\mapsto(\widetilde D,E)$ is a bounded
isomorphism with inverse obtained by changing the plus sign to
a minus sign. Since $L_{VW}=L_{WV}^*$, we obtain
\begin{align*}
 \FF_\eps''(u)[D+E,D+E]=
 \langle L_{WW}\widetilde D,\widetilde D\rangle_\A
                        +J_\eps''(V)[E,E].
\end{align*}
The projection of a negative subspace to $\V$ is injective,
since a vector with $E=0$ has nonnegative quadratic form.
The image is negative for $J_\eps''$. Conversely a negative
subspace in $\V$ lifts by taking $\widetilde D=0$. This yields \eqref{schur}.
\end{proof}

\begin{lemma}\label{range}
For every $0<\eps<1$, any critical point of
\eqref{gl} in the equivariant space is smooth and satisfies
\begin{equation}\label{rangeeq}
 |u|^2\le1+\eps^3,\qquad
 \vartheta=\eps^{-2}(1-|u|^2)\ge-\eps .
\end{equation}
\end{lemma}
\begin{proof}
As in Lemma~\ref{reduction}, $\vartheta\in L^\infty$ and \eqref{gleq}
give $u\in W^{2,p_0}$ for every finite $p_0>1$, hence $u\in C^\infty$
by bootstrapping. At a maximum $M=\max|u|^2>1$,
\begin{align*}
 0\le-\tfrac12\Delta|u|^2
 =-\eps^{-2}P'(M)M+\eps Z\cdot u-|du|^2
 \le-\eps^{-2}P'(M)M+\eps\sqrt M .
\end{align*}
Thus $P'(M)\le\eps^3/\sqrt M<1=P'(2)$, so $M<2$ and
$M-1=P'(M)\le\eps^3$. This proves \eqref{rangeeq}.
\end{proof}

\section{The equivariant min--max construction}\label{sec:levels}

The reflection in the last factor becomes $V\mapsto-V$ after
the reduction in Lemma~\ref{reduction}. We take odd families of
last components. The level number will be held fixed in passing
to a harmonic map, so the index bound must be independent of
$\eps$ at a given level. We record the precise min--max statement
including the possibility of degenerate critical points.

\begin{lemma}\label{minmax}
Let $H$ be a separable infinite-dimensional real Hilbert space
and $\mathcal I:H\to\R$ be even, coercive and $C^2$, bounded below, with
$\nabla \mathcal I(v)=2v+K(v)$, where $K$ maps bounded sets to relatively
compact sets. For $j\ge1$, put
\begin{equation}\label{oddlevel}
 l_j=\inf_{\gamma\in C_{\rm odd}(\Sph^{j-1},H)}
                  \ \max_{\zeta\in\Sph^{j-1}}\mathcal I(\gamma(\zeta)).
\end{equation}
If $l_j<\mathcal I(0)$, there is a critical point of value $l_j$ and
Morse index at most $j-1$.
\end{lemma}
\begin{proof}
For an even functional $f$, let $l_j(f)$ denote the level in
\eqref{oddlevel}. Put $l=l_j(\mathcal I)$ and choose $\tau>0$ such that
$l+4\tau<\mathcal I(0)$.

Suppose first that $H=\R^d$. For $s>0$, put $D_s=\{\mathcal I\le l+s\}$. Then
$D_{3\tau}$ is compact by coercivity and $0\notin D_{3\tau}$.
On $(\R^d\setminus\{0\})/\{\pm1\}$, approximate the function induced by
$\mathcal I$ in $C^2$ near $D_{3\tau}/\{\pm1\}$ by smooth Morse
functions \cite{Milnor,Nic}. Lifting and using an even cutoff equal to
one near $D_{2\tau}$ and supported in $\{\mathcal I<l+3\tau\}$, we obtain
even $g_\nu$ which are Morse near $D_{2\tau}$ and satisfy
\begin{align*}
 g_\nu=\mathcal I\quad\text{off }D_{3\tau},\qquad
 \|g_\nu-\mathcal I\|_{C^2(\R^d)}\longrightarrow0 .
\end{align*}
For $g=g_\nu$ and $\nu$ sufficiently large, put $c=l_j(g)$. Then
\begin{align*}
 |c-l|\le\|g-\mathcal I\|_\infty<\tau,\qquad
 \{g\le l+\tau\}\subset D_{2\tau}.
\end{align*}
Since $g$ has only finitely many critical points in $D_{2\tau}$, choose
regular values $l-\tau<a<c<b<l+\tau$ such that $c$ is the only
possible critical value in $[a,b]$. For $a\le s\le b$, put
$X_s=\{g\le s\}/\{\pm1\}$.

Suppose that every critical point at level $c$ has index at least $j$.
Since the covering preserves the index, the Morse attachment theorem
\cite{Milnor,Nic} gives, up to homotopy relative to $X_a$,
\begin{align*}
 X_b\simeq X_a\cup\bigcup_\alpha e^{q_\alpha},\qquad q_\alpha\ge j.
\end{align*}
Here $X_a\ne\varnothing$, since otherwise $a<\min g\le c$ and a
minimum at $c$ would have index zero. By \eqref{oddlevel}, choose an odd
$\gamma\colon\Sph^{j-1}\to\{g<b\}$. Since $\dim\Rp^{j-1}=j-1$,
cellular approximation \cite{Hat} yields a homotopy
\begin{align*}
 \bar H_t\colon\Rp^{j-1}\to X_b\quad(0\le t\le1),\qquad
 \bar H_0=\bar\gamma,\qquad \bar H_1(\Rp^{j-1})\subset X_a,
\end{align*}
where $\bar\gamma$ is induced by $\gamma$. Lift
$\bar H_t([\zeta])$ to $H_t(\zeta)\in\{g\le b\}$ with $H_0=\gamma$.
Uniqueness of the lift gives $H_t(-\zeta)=-H_t(\zeta)$, whence
\begin{align*}
 c\le\max_{\zeta\in\Sph^{j-1}}g(H_1(\zeta))\le a<c .
\end{align*}
Consequently, there exist $v_\nu\in D_{2\tau}$ such that
\begin{align*}
 g_\nu'(v_\nu)=0,\qquad g_\nu(v_\nu)=l_j(g_\nu),\qquad
 \ind_{\R^d}g_\nu''(v_\nu)\le j-1 .
\end{align*}
Passing to a subsequence, we have $v_\nu\to v$. By $C^2$ convergence,
\begin{align*}
 \mathcal I'(v)=0,\qquad \mathcal I(v)=l,\qquad
 \ind_{\R^d}\mathcal I''(v)\le
 \liminf_{\nu\to\infty}\ind_{\R^d}g_\nu''(v_\nu)\le j-1 .
\end{align*}

For general $H$, let $\Pi_d$ be the orthogonal projection onto the span
$H_d$ of the first $d$ vectors of an orthonormal basis. For every
$\gamma\in C_{\rm odd}(\Sph^{j-1},H)$, $\Pi_d\gamma\to\gamma$ uniformly.
Hence, with $l_{j,d}=l_j(\mathcal I|_{H_d})$,
\begin{align*}
 l\le l_{j,d+1}\le l_{j,d}\le
 \max_{\zeta\in\Sph^{j-1}}\mathcal I(\Pi_d\gamma(\zeta))
 \longrightarrow\max_{\zeta\in\Sph^{j-1}}\mathcal I(\gamma(\zeta)).
\end{align*}
Taking the infimum over $\gamma$ gives $l_{j,d}\downarrow l<\mathcal I(0)$.
For all large $d$, the finite-dimensional case yields $v_d\in H_d$ with
\begin{align*}
 2v_d+\Pi_dK(v_d)=0,\qquad \mathcal I(v_d)=l_{j,d},\qquad
 \ind_{H_d}\mathcal I''(v_d)\le j-1 .
\end{align*}
Since $(v_d)$ is bounded by coercivity, compactness of $K$ yields a subsequence with
\begin{align*}
 K(v_d)\to w,\qquad v_d=-\tfrac12\Pi_dK(v_d)\to-\tfrac12w=:v,
 \qquad 2v+K(v)=0,\qquad \mathcal I(v)=l .
\end{align*}
If $x_1,\ldots,x_j$ span a negative $j$-plane for $\mathcal I''(v)$, then
\begin{align*}
 \big(\mathcal I''(v_d)[\Pi_dx_a,\Pi_dx_b]\big)_{a,b=1}^j
 \longrightarrow \big(\mathcal I''(v)[x_a,x_b]\big)_{a,b=1}^j<0 ,
\end{align*}
contrary to $\ind_{H_d}\mathcal I''(v_d)\le j-1$ for large $d$.
\end{proof}

As a closed subspace of $H^1$, $\V$ is separable. Fields with
disjoint radial supports show that $\dim\V=\infty$.
For $\mathcal I=J_\eps$ and $H=\V$, denote the value in \eqref{oddlevel}
by $l_{\eps,j}$. The zero family and comparison with $C$ give
$l_{\eps,j}\le J_\eps(0)\le m$. In computing $J_\eps(V)$ we may
restrict the minimization to $a\ge0$ and $tb\ge0$, since taking
the signs in Lemma~\ref{axes} can only decrease \eqref{gl}.
On this fixed set $Z\cdot W\ge0$, so $\FF_\eps(W+V)$ is
nondecreasing as $\eps$ decreases. It follows that the limits
\begin{align*}
 m_j=\lim_{\eps\downarrow0}l_{\eps,j}
\end{align*}
exist. Restricting an odd family to an equator gives
$m_j\le m_{j+1}$.

For every continuous linear map $\mathcal P\colon\V\to\R^{j-1}$, we claim that
\begin{equation}\label{sectionbound}
 m_j\ge\inf\{\D(W+V):W\in\A,\ V\in\V,\ |W+V|=1,\ \mathcal P V=0\}.
\end{equation}
Keep $j$ and $\mathcal P$ fixed. For each $\eps$, choose an odd family
$\gamma_\eps$ in \eqref{oddlevel} with maximum at most
$l_{\eps,j}+\eps$. By the Borsuk--Ulam theorem \cite{Hat}, we obtain a zero of
the odd map $\mathcal P\gamma_\eps\colon\Sph^{j-1}\to\R^{j-1}$.
Let $V_\eps$ be the corresponding member of the family and put
$u_\eps=W_\eps(V_\eps)+V_\eps$. Then
\begin{align*}
 \mathcal P V_\eps=0,\qquad
 \FF_\eps(u_\eps)=J_\eps(V_\eps)\le l_{\eps,j}+\eps .
\end{align*}
The resulting fields are bounded in $H^1$
by \eqref{basic}, so a subsequence converges weakly in $H^1$
and strongly in $L^2$ to a field of length one. Since $\mathcal P$ is
continuous and linear, $\mathcal P V=0$ for the limiting last block. Thus
\begin{align*}
 \D(W+V)\le\liminf_{\eps\downarrow0}\D(u_\eps)
 \le\liminf_{\eps\downarrow0}\big(\FF_\eps(u_\eps)+2\eps\|u_\eps\|_2\big)
 \le m_j
\end{align*}
along the chosen subsequence. In particular, for each $\mathcal P$, we have a
unit field $W+V$ with $\mathcal P V=0$ and $\D(W+V)\le m_j$.

For $V=v\xi$ in $\V$ and $0\le h<1$, put
\begin{equation}\label{radtest}
 Q_h(v)=\int_{r>h}\left(|dv|^2+
            \left(\frac{q-1}{s^2}-e_C\right)v^2\right)\dmu .
\end{equation}
The integrals are finite by \eqref{density} and \eqref{transhardy},
the latter applied componentwise to $V$.
For every unit field $W+V$, Lemma~\ref{ref} implies
\begin{equation}\label{trunclower}
 \D(W+V)\ge m+Q_h(v)-\int_{r\le h}e_C\dmu .
\end{equation}
Indeed $\D(W)\ge\int e_C(1-v^2)\dmu$ and
$\D(V)\ge\int_{r>h}|dV|^2\dmu$. Use $v^2\le1$ on $r\le h$. In the other
direction, for $v$ supported in $0<r<1$ with $\|v\|_\infty<1$,
the field $u_v=\sqrt{1-v^2}\,C+(0,0,v\xi)$ gives
\begin{equation}\label{uv}
 J_\eps(v\xi)\le\D(u_v)
      =m+Q_0(v)+\int\frac{v^2|dv|^2}{1-v^2}\dmu .
\end{equation}
Here $Z\cdot u_v\ge0$ and $C\cdot dC=\xi\cdot d\xi=0$.
Thus the same quadratic form controls both comparisons.

\begin{lemma}\label{annuli}
Put $r_*=1/(3\sqrt q)$. For $j\ge1$, one has
\begin{equation}\label{gap}
 l_{\eps,j}\le m-\eta_{q,j},\qquad
       \eta_{q,j}=\tfrac14 b_q r_*e^{-4j}.
\end{equation}
Moreover, if $j_i\to\infty$ and $\eps_i\downarrow0$, then
$l_{\eps_i,j_i}\to m$. In particular,
\begin{align*}
 \lim_{j\to\infty}m_j=m=\lim_{\eps\downarrow0}J_\eps(0).
\end{align*}
\end{lemma}
\begin{proof}
For radial $v$, \eqref{sphere:metric}, \eqref{angular} and
\eqref{radtest} give
\begin{align*}
 \frac{\D(u_v)-m}{b_q}
 =\int_0^1\left\{\frac{r^2(1-r^2)^{q/2}}{1-v^2}|v'|^2
 -\left(2k-\frac{(q-1)r^2}{1-r^2}\right)(1-r^2)^{(q-2)/2}v^2\right\}\dd r .
\end{align*}
On $r\le r_*$, the coefficient of $-v^2$ is at least
$(2-1/8)(8/9)=5/3$, since $qr^2\le1/9$ and
$(1-r^2)^{(q-2)/2}\ge(1-r^2)^q\ge1-qr^2$.

For $0<R\le r_* e^{-4}$, set $v_R=r^{-1/2}\sin(\frac{\pi}{4}\log(r/R))$
on $R<r<e^4R$
and extend $v_R$ by zero. Substitution of $t=\log(r/R)$ gives
\begin{align*}
 \int v_R^2\dd r=2,\qquad
 \frac{\int r^2|v_R'|^2\dd r}{\int v_R^2\dd r}
                  =\frac14+\frac{\pi^2}{16}<\frac78 .
\end{align*}
Put $R_i=r_*e^{-4i}$ and, for $\zeta\in\Sph^{j-1}$, take
$v=\tfrac12\sqrt{R_j}\sum_{i=1}^j\zeta_i v_{R_i}$.
By disjointness and \eqref{uv},
\begin{align*}
 \|v\|_\infty&\le\tfrac12,\qquad
 \int v^2\dd r=\tfrac12R_j,\qquad
 \int r^2|v'|^2\dd r\le\tfrac78\int v^2\dd r,\\
 l_{\eps,j}-m&\le\max_\zeta\big(J_\eps(v\xi)-m\big)
 \le b_q\left(\tfrac43\cdot\tfrac78-\tfrac53\right)\tfrac{R_j}{2}
 =-\eta_{q,j}.
\end{align*}

We shall also use a smooth function $\phi\in C_c^\infty(1,e^4)$
satisfying
\begin{equation}\label{negative}
 \int \eta^2|\phi'(\eta)|^2\dd\eta<\int\phi^2\dd\eta,\qquad
 Q_0(\phi(\cdot/R))<0\quad(0<e^4R\le r_*).
\end{equation}
For the first inequality, approximate
$\eta^{-1/2}\sin(\frac\pi4\log\eta)$ in $H^1_0(1,e^4)$.
For the second inequality, scaling and the bound $5/3$ above give
\begin{align*}
 \frac{Q_0(\phi(\cdot/R))}{b_q R}
 \le\int_1^{e^4}\left(\eta^2|\phi'(\eta)|^2-\tfrac53\phi(\eta)^2\right)\dd\eta<0 .
\end{align*}

For a Dirichlet orthonormal basis $(E_h)$ of $\V$, take
$\mathcal P V=(\langle V,E_h\rangle_\V)_{h<j}$ in \eqref{sectionbound}.
The construction there gives
\begin{align*}
 |W_j+V_j|=1,\qquad \D(W_j+V_j)\le m_j,\qquad
 V_j\perp\operatorname{span}\{E_1,\ldots,E_{j-1}\}.
\end{align*}
Thus $V_j\rightharpoonup0$ in $\V$. Along a subsequence,
$W_j+V_j\rightharpoonup W\in\A$ in $H^1$ and $W_j+V_j\to W$ in $L^2$.
Since $|W|=1$, Lemma~\ref{ref} gives
\begin{align*}
 m\le\D(W)\le\lim_{j\to\infty}m_j\le m .
\end{align*}
For fixed $h$ and $j_i\ge h$, restriction to an equator gives
\begin{align*}
 l_{\eps_i,h}\le l_{\eps_i,j_i}\le J_{\eps_i}(0)\le m,\qquad
 m_h\le\liminf_i l_{\eps_i,j_i}\le\limsup_i J_{\eps_i}(0)\le m .
\end{align*}
Letting $h\to\infty$ complete the proof of Lemma \ref{annuli}.
\end{proof}

For each $j$, choose $\eps_j^*>0$ so that
$l_{\eps,j}\le m_j<J_\eps(0)$ for $0<\eps<\eps_j^*$.
By \eqref{coerc} and Lemmas~\ref{reduction} and~\ref{minmax},
we obtain a critical point $V_{\eps,j}$ of $J_\eps$ at
this level with index at most $j-1$. In what follows we use
\begin{align*}
 u_{\eps,j}=W_\eps(V_{\eps,j})+V_{\eps,j}.
\end{align*}
By \eqref{schur}, we obtain a critical point of $\FF_\eps$ satisfying
\begin{equation}\label{choose}
 \FF_\eps(u_{\eps,j})=l_{\eps,j},\qquad
 \ind_{\A\oplus\V}\FF_\eps''(u_{\eps,j})\le j-1 .
\end{equation}

\section{Compactness at a fixed min--max level}\label{sec:fixed}

The orthogonality imposed in Lemma~\ref{annuli} holds at a
particular member of an odd family. We need information on the
critical points $u_{\eps,j}$ chosen in \eqref{choose}. For these
points, we know that the first two components minimize the
functional with the last component fixed. We shall use this
property twice, first to prove that both of the first two
components persist at large $j$, and then to exclude loss of
energy near $\Sigma$ as $\eps$ tends to zero with $j$ fixed.

Write $u=u_{\eps,j}$, $\vartheta=\eps^{-2}(1-|u|^2)$ and denote
the polarization of the form in \eqref{coerciveform} by
\begin{align*}
 \B_\vartheta(D,E)=\int (dD\cdot dE-\vartheta D\cdot E)\dmu .
\end{align*}
As before, $\B_\vartheta(D)=\B_\vartheta(D,D)$. For every smooth
invariant real function $\psi$, the field $\psi C$ belongs to
$\A$. Since $C\cdot dC=0$ and $|C|=1$ almost everywhere,
\begin{equation}\label{weighted}
 \begin{aligned}
 \B_\vartheta(C,\psi C)&=\int(e_C-\vartheta)\psi\dmu ,\\
 0\le\B_\vartheta(\psi C)&=\int\big(|d\psi|^2+
                                   (e_C-\vartheta)\psi^2\big)\dmu .
 \end{aligned}
\end{equation}
The bilinear identity will be used with a test depending on
$u_{\eps,j}$, and the inequality with a cutoff near $\Sigma$.

Testing \eqref{gleq} with $u$ and using Lemma~\ref{range} gives
\begin{align*}
 \D(u)=\int\vartheta\dmu-\eps^2\int\vartheta^2\dmu
                            +\eps\int Z\cdot u\dmu .
\end{align*}
The potential term in \eqref{gl} is $\eps^2\int\vartheta^2\dmu/2$.
As $\B_\vartheta(C)=m-\int\vartheta\dmu$, we conclude that
\begin{equation}\label{deficit}
 m-l_{\eps,j}
  =\B_\vartheta(C)+\frac{\eps^2}{2}\int\vartheta^2\dmu
                    +\eps\int Z\cdot u\dmu .
\end{equation}
Each term on the right is nonnegative by \eqref{weighted} and
$Z\cdot u=\rho^k a+tb\ge0$.

\begin{lemma}\label{joint}
Fix $n\ge3$ and $k\ge1$. If $j_i\to\infty$ and
$\eps_i\downarrow0$ with $0<\eps_i<\eps_{j_i}^*$, then every
choice of the critical points in \eqref{choose} satisfies
\begin{align*}
                u_{\eps_i,j_i}\longrightarrow C
                  \quad\text{strongly in }H^1(\Sph^n).
\end{align*}
\end{lemma}
\begin{proof}
Put $u_i=u_{\eps_i,j_i}$, $\vartheta_i=\eps_i^{-2}(1-|u_i|^2)$
and $\B_i=\B_{\vartheta_i}$. By \eqref{basic}, we may pass to a
subsequence such that $u_i\rightharpoonup u$ in $H^1$ and
$u_i\to u$ in $L^2$ and almost everywhere. In particular $|u|=1$
and $u$ retains the symmetries and the weak signs. Lemma~\ref{annuli}
and \eqref{deficit} imply
\begin{align*}
               0\le\B_i(C)\le m-l_{\eps_i,j_i}\longrightarrow0 .
\end{align*}

Let $D\colon\Sph^n\to\R^{n+1}$ be smooth and set
$\psi_i=u_i\cdot\Pi D$, where $\Pi$ is the averaging operator
of Section~\ref{sec:blocks}. Then $\psi_i$ is invariant. For
any invariant scalar $g\in L^1$, changing variables in the group
average and using equivariance of $u_i$ gives
\begin{align*}
           \int g\,u_i\cdot D\dmu=\int g\,\psi_i\dmu .
\end{align*}
The field $\Pi D$ is fixed as $i$ varies. By \eqref{basic} and
\eqref{rangeeq}, we have
\begin{align*}
 \|\psi_i\|_\infty\le\sqrt2\|\Pi D\|_\infty,\qquad
 \|d\psi_i\|_2\le\|\Pi D\|_\infty\|du_i\|_2
                                        +\sqrt2\|d(\Pi D)\|_2 .
\end{align*}
Taking $g=e_C-\vartheta_i$ in the preceding identity, we obtain
from \eqref{weighted}
\begin{align*}
 \left|\int(e_C-\vartheta_i)u_i\cdot D\dmu\right|^2
 &=|\B_i(C,\psi_i C)|^2\\
 &\le \B_i(C)\,\B_i(\psi_i C)\\
 &\le \B_i(C)\int\big(|d\psi_i|^2+
                        (e_C+\eps_i)\psi_i^2\big)\dmu=o(1),
\end{align*}
where we used the Cauchy--Schwarz inequality for the nonnegative
form $\B_i$ on $\A$. The last integral is bounded since $e_C\in L^1$.
This controls the product $\vartheta_i u_i$ against any fixed
smooth test field, even though the multipliers may be unbounded
as $i\to\infty$. Since $|u_i|\le\sqrt2$, by \eqref{gleq} and the
dominated convergence theorem applied to $e_C u_i\cdot D$, we obtain
\begin{equation}\label{linear}
 \int du\cdot dD\dmu
 =\lim_i\int(\vartheta_i u_i+\eps_i Z)\cdot D\dmu
 =\int e_C u\cdot D\dmu .
\end{equation}
Since $e_C\le K(k)/r^2$, by \eqref{transhardy} we obtain
\begin{align*}
 \left|\int e_C u\cdot D\dmu\right|
 \le \|e_C^{1/2}u\|_2\|e_C^{1/2}D\|_2
 \le C_{n,k}\|u\|_{H^1}\|D\|_{H^1}.
\end{align*}
Thus \eqref{linear} holds for all $H^1$ fields $D$. Testing
with the projection $W$ of $u$ on the first two target factors
gives $\D(W)=\int e_C|W|^2\dmu$. The equality case of
Lemma~\ref{ref} yields
\begin{align*}
 W=(\alpha_0 A e^{ik\theta},\beta_0 B,0),\qquad
                             \alpha_0,\beta_0\ge0 .
\end{align*}

By \eqref{linear} and elliptic regularity, $u=(W,V)$ is smooth on
$r>0$. For $y=0$, equivariance gives $V(x,0)=gV(x,0)$ for all
$g\in O(q)$, hence $V(x,0)=0$. Therefore
\begin{align*}
 \alpha_0^2 A^2+\beta_0^2 B^2=1\quad(y=0),\qquad
 (A,B)|_{\alpha=\pi/2}=(1,0),\qquad (A,B)|_{\alpha=0}=(0,1).
\end{align*}
It follows that $\alpha_0=\beta_0=1$, $|V|^2=1-|W|^2=0$ a.e. and $u=C$.

Finally, it follows that
\begin{align*}
 m=\D(C)\le\liminf_i\D(u_i)\le\limsup_i\D(u_i)
 \le\limsup_i\big(l_{\eps_i,j_i}+2\eps_i\|u_i\|_2\big)=m .
\end{align*}
Equality of the Dirichlet norms gives strong convergence. Every
subsequence admits a further subsequence with this same limit.
\end{proof}

Set $\nu=\tfrac12\min\{\|A\|_2,\|B\|_2\}>0$, with $A,B$
viewed as functions on $\Sph^n$. There are $j_0$ and $\eps_0>0$,
depending on $n,k$, such that for the amplitudes in \eqref{choose},
\begin{equation}\label{active}
 \min\{\|a_{\eps,j}\|_2,\|b_{\eps,j}\|_2\}\ge\nu
 \qquad (j\ge j_0,\ 0<\eps<\min\{\eps_0,\eps_j^*\}).
\end{equation}
Otherwise, starting with $\eps_0'=1$, we could recursively
choose $j_i\ge i$ and
$0<\eps_i'<\min\{1/i,\eps_{i-1}'/2,\eps_{j_i}^*\}$ for which
one of the two norms is less than $\nu$. Lemma~\ref{joint}
makes the two norms converge to $\|A\|_2$ and $\|B\|_2$,
respectively, a contradiction.

We now fix $j\ge j_0$ and let $\eps_i\downarrow0$. From this
point on the index bound $j-1$ is independent of $i$. Write
$u_i=u_{\eps_i,j}$, $\vartheta_i=\eps_i^{-2}(1-|u_i|^2)$ and
$\B_i=\B_{\vartheta_i}$, discarding finitely many terms if
necessary. By \eqref{basic}, we have, along a subsequence,
\begin{equation}\label{weakpre}
 u_i\rightharpoonup u\ \text{in }H^1,\quad
 u_i\to u\ \text{in }L^2\text{ and a.e.},\quad
 |u|=1,\quad \D(u)\le m_j .
\end{equation}
The energy bound follows from
$\D(u_i)\le l_{\eps_i,j}+2\eps_i\|u_i\|_2$. Write
$u_i=(a_i e^{ik\theta},b_i,c_i\xi)$ and $u=(a e^{ik\theta},b,c\xi)$.
Projection onto the fixed angular directions is a contraction
in $L^2$. Thus \eqref{active} yields $\|a\|_2,\|b\|_2\ge\nu$.
The last component cannot vanish identically either, since
Lemma~\ref{ref} would then give $\D(u)\ge m>m_j$.

\begin{proposition}\label{fixedprop}
Fix $j\ge j_0$. For the subsequence in \eqref{weakpre}, we have
\begin{align*}
 u_i\longrightarrow u\quad\text{strongly in }H^1,\qquad
 \D(u)=m_j<m .
\end{align*}
The limit $u$ is weakly harmonic on $\Sph^n$ and smooth on
$\Sph^n\setminus\Sigma$. On this open set $a>0$ wherever $\rho>0$
and $tb>0$ wherever $t\ne0$. The index of $u$ on smooth equivariant
tangent fields with compact support in $\Sph^n\setminus\Sigma$
is at most $j-1$.
\end{proposition}
\begin{proof}
We first obtain a local hemisphere containing the directions
of $u_i$ near any given point off $\Sigma$. By construction, we have
$u_i=W_{\eps_i}(V_{\eps_i,j})+V_{\eps_i,j}$. Since $\vartheta_i+1\ge1-\eps_i$, by Lemma~\ref{reduction} and
\eqref{abeq} we have
\begin{align*}
 (-\Delta+k^2/\rho^2+1)a_i
       &=(\vartheta_i+1)a_i+\eps_i\rho^k\ge0 &&(\rho>0),\\
 (-\Delta+1)b_i
       &=(\vartheta_i+1)b_i+\eps_i t\ge0 &&(t>0).
\end{align*}
For $(d_i,\Omega)=(a_i,\{\rho>0\})$ or $(b_i,\{t>0\})$, let
$d=\lim_i d_i$ in $L^2(\Omega)$. By \eqref{active} and oddness of $b_i$,
$\|d\|_{L^2(\Omega)}\ge\nu/\sqrt2$. Choose a ball $U$ with
$2U\Subset\Omega$ and $\int_U d\dmu>0$. The weak Harnack inequality
\cite[Chapter 8]{GT} with exponent one gives, for large $i$,
\begin{align*}
 \inf_U d_i\ge\frac{c_U}{\mu(U)}\int_U d_i\dmu
 \ge\frac{c_U}{2\mu(U)}\int_U d\dmu>0 .
\end{align*}
For any neighboring ball $U'$ with $2U'\Subset\Omega$,
\begin{align*}
 \inf_{U'}d_i\ge c_{U'}\frac{\mu(U\cap U')}{\mu(U')}\inf_U d_i .
\end{align*}
Finite chains in the connected set $\Omega$ give
$\liminf_i\inf_Kd_i>0$ for $K\Subset\Omega$. At $P\notin\Sigma$,
choose $v$ so that locally
\begin{align*}
 \begin{cases}
 v=(e^{ik\theta(P)},0,0),\quad u_i\cdot v=a_i\cos(k(\theta-\theta(P)))\ge a_i/2,
     &\rho(P)>0,\\
 v=(0,\sgn t(P),0),\quad u_i\cdot v=|b_i|,&\rho(P)=0 .
 \end{cases}
\end{align*}
Then for some $\kappa>0$ and all large $i$, we have
\begin{equation}\label{chart}
 h_i=u_i\cdot v\ge\kappa,\qquad
 L_i=u_i/h_i,\qquad
 \divg(h_i^2 dL_i)=-\eps_i(h_i Z-u_i(Z\cdot v)).
\end{equation}
Indeed, $\divg(h_i\,du_i-u_i\,dh_i)=h_i\Delta u_i-u_i\Delta h_i$.
Since $\kappa^2\le h_i^2\le2$, the scalar De Giorgi--Nash estimates
\cite[Chapter 8]{GT} applied componentwise give, on smaller balls,
\begin{align*}
 \|L_i\|_{C^\gamma}\le C(\|L_i\|_\infty+\eps_i)\le C',\qquad
 |dL_i|\le(\kappa^{-1}+\sqrt2\,\kappa^{-2})|du_i|
\end{align*}
for some $\gamma>0$. By \eqref{weakpre},
\begin{align*}
 h_i\to h=u\cdot v\ge\kappa\ \text{a.e.},\quad
 L_i\to L=u/h\ \text{locally uniformly and weakly in }H^1_{\rm loc}.
\end{align*}
For a smooth compactly supported field $\zeta$,
\begin{align*}
 h_i^2d\zeta\to h^2d\zeta\ \text{in }L^2,\qquad
 \int h^2dL\cdot d\zeta\dmu=\lim_i\int h_i^2dL_i\cdot d\zeta\dmu=0 .
\end{align*}
Since $L\cdot v=1$ and $h=|L|^{-1}$, iterated interior Schauder
estimates for $\divg(|L|^{-2}dL)=0$ give $L,u\in C^\infty$. Thus
\begin{align*}
 h\Delta u=u\Delta h,\qquad \Delta h=h\,u\cdot\Delta u=-h|du|^2,
\end{align*}
and hence
\begin{equation}\label{harm}
                   -\Delta u=|du|^2u
                  \quad\text{on }\Sph^n\setminus\Sigma .
\end{equation}
The smooth representatives agree on overlaps, and the lower
bounds for the amplitudes pass to these representatives by
continuity. This argument applies also at $y=0$.

The equation holds weakly across $\Sigma$. For a smooth
ambient field $X$, use the cutoff of \eqref{capacity} to test
\eqref{harm} with $\chi_\tau(r)X$. We obtain
\begin{align*}
 \int\chi_\tau\big(du\cdot dX-|du|^2 u\cdot X\big)\dmu
              =-\int du\cdot(X\otimes d\chi_\tau)\dmu .
\end{align*}
The right side has absolute value at most
$\|du\|_2\|X\|_\infty\|d\chi_\tau\|_2=o(1)$. On the left we may
pass to the limit by dominated convergence, since
$du\in L^2$ and $|u|=1$ almost everywhere.

\smallskip
We next prove strong convergence of the gradients. Write
$e_i=|du_i|^2$, $e=|du|^2$ and $\sigma_i=|u_i|^2$.
From $\Delta\sigma_i/2=e_i-\vartheta_i\sigma_i-\eps_i Z\cdot u_i$
and $\sigma_i=1-\eps_i^2\vartheta_i$ we obtain, for every fixed smooth
function $\chi$ on $\Sph^n$,
\begin{equation}\label{defbalance}
 \int\chi(e_i+\eps_i^2\vartheta_i^2-\vartheta_i)\dmu
 =\tfrac12\int (\sigma_i-1)\Delta\chi\dmu
       +\eps_i\int\chi\, Z\cdot u_i\dmu=o(1).
\end{equation}
Here $\|\sigma_i-1\|_1\le
(\|u_i\|_2+1)\|\,|u_i|-1\,\|_2=O(\eps_i)$.

On a ball in \eqref{chart} take $0\le\chi\in C_c^\infty$ and set
$w_i=\log(h_i/h)$. The logarithm is Lipschitz on
$[\kappa,\sqrt2]$. Thus $w_i\to0$ in $L^2_{\rm loc}$ and
$|d\log h_i|\le\kappa^{-1}|du_i|$ gives
$dw_i\rightharpoonup0$ in $L^2_{\rm loc}$.
Test $-\Delta h_i=\vartheta_i h_i+\eps_i Z\cdot v$ by $\chi/h_i$.
Since $dh_i\cdot d(\chi/h_i)=
 d\log h_i\cdot d\chi-\chi|d\log h_i|^2$, we have
\begin{align*}
 \int\chi\vartheta_i\dmu
  =\int d\log h_i\cdot d\chi\dmu
       -\int\chi|d\log h_i|^2\dmu
       -\eps_i\int\frac{\chi}{h_i}Z\cdot v\dmu .
\end{align*}
Use $\chi/h$ in $-\Delta h=eh$ and subtract. Substituting
$d\log h_i=d\log h+dw_i$ gives
\begin{align*}
 \int\chi(\vartheta_i-e)\dmu+\int\chi|dw_i|^2\dmu
  &=\int dw_i\cdot(d\chi-2\chi\,d\log h)\dmu\\
  &\quad-\eps_i\int\frac{\chi}{h_i} Z\cdot v\dmu=o(1).
\end{align*}
Addition of \eqref{defbalance} eliminates $\vartheta_i$. Since
\begin{align*}
 \int\chi(e_i-e)\dmu
   =\int\chi|du_i-du|^2\dmu+
                       2\int\chi\,du\cdot(du_i-du)\dmu
\end{align*}
and the last integral tends to zero, we conclude that
\begin{equation}\label{localdef}
 \int\chi\big(|du_i-du|^2+\eps_i^2\vartheta_i^2+|dw_i|^2\big)\dmu
                    \longrightarrow0 .
\end{equation}
All three terms are nonnegative. On any compact subset of
$\Sph^n\setminus\Sigma$ a finite collection of such cutoffs
with sum at least one proves the required convergence of the
first two terms.

We next estimate the energy near $\Sigma$, where one
has no common lower bound for $h_i$. For $0<\tau<1/8$, let
$\eta_\tau$ be a smooth radial cutoff, equal to one for
$r\le\tau$ and zero for $r\ge2\tau$, with $0\le\eta_\tau\le1$
and $|d\eta_\tau|\le C_1/\tau$. By \eqref{weighted}, we obtain
\begin{align*}
 \int \eta_\tau^2\vartheta_i\dmu
 \le \int |d\eta_\tau|^2\dmu+
                       \int_{r<2\tau} e_C\dmu
 \le C_2\tau .
\end{align*}
Indeed the first term is bounded by $C_1^2\tau^{-2}\mu\{r<2\tau\}$
and the second by \eqref{capacity}. With $\chi=\eta_\tau^2$,
the first term on the right in \eqref{defbalance} is bounded
in absolute value by
$\frac12\|\Delta(\eta_\tau^2)\|_\infty\|\sigma_i-1\|_1$.
We keep $\tau$ fixed while taking $i\to\infty$, so that
\begin{equation}\label{tube}
 \limsup_i\int_{r<\tau}(e_i+\eps_i^2\vartheta_i^2)\dmu
 \le\limsup_i\int\eta_\tau^2\vartheta_i\dmu\le C_2\tau .
\end{equation}
We used nonnegativity of $e_i+\eps_i^2\vartheta_i^2$ in restricting
the integral to $r<\tau$. Combining \eqref{localdef} on
$r\ge\tau$ with \eqref{tube} and $|du_i-du|^2\le2e_i+2e$ gives
\begin{align*}
 \limsup_i\int\big(|du_i-du|^2+\eps_i^2\vartheta_i^2\big)\dmu
 \le 2C_2\tau+2\int_{r<\tau}e\dmu .
\end{align*}
Letting $\tau\downarrow0$ proves strong convergence and
$\eps_i^2\int\vartheta_i^2\dmu\to0$. Since
$\FF_{\eps_i}(u_i)=\D(u_i)+\frac12\eps_i^2\int\vartheta_i^2\dmu
-2\eps_i\int Z\cdot u_i\dmu$, \eqref{choose} and Lemma~\ref{annuli}
now yield
\begin{equation}\label{strong}
             u_i\to u\ \text{strongly in }H^1,\qquad
                       \D(u)=m_j<m .
\end{equation}

\smallskip
To pass the index bound to $u$, fix a smooth equivariant field $X$
tangent to $u$ with compact support off $\Sigma$. The quadratic
form for the second variation of $\frac12\D$ is
\begin{align*}
                 Q_u(X)=\int(|dX|^2-e|X|^2)\dmu .
\end{align*}
Indeed $(u+tX)/|u+tX|=u+tX-\frac12 t^2|X|^2u+O(t^3)$ on the
support and $u\cdot du=0$. Define
\begin{align*}
       S_X=Xu^{\mathsf T}-uX^{\mathsf T},\qquad
       S_Xu=X,\qquad S_X^{\mathsf T}=-S_X .
\end{align*}
The matrix field is smooth after extension by zero near $\Sigma$,
and $S_X(gP)=\tau(g)S_X(P)\tau(g)^{\mathsf T}$. It follows that
$u_i(t)=\exp(tS_X)u_i $
is an equivariant variation with initial velocity $X_i=S_Xu_i$
and acceleration $S_X^2u_i$ at zero. The pointwise norm is
preserved even at zeros of $u_i$, so the potential term in
\eqref{gl} is constant along this curve.

By the chain rule, we obtain
\begin{align*}
 \left.\frac{d^2}{dt^2}\FF_{\eps_i}(u_i(t))\right|_{t=0}
 &=\FF_{\eps_i}''(u_i)[X_i,X_i]+\FF_{\eps_i}'(u_i)[S_X^2u_i]\\
 &=\FF_{\eps_i}''(u_i)[X_i,X_i],
\end{align*}
where we used criticality in the full equivariant space. Multiplication by $S_X$ and
$S_X^2$ is continuous in $H^1$, and \eqref{strong} gives
\begin{equation}\label{idxlimit}
 \begin{aligned}
 \tfrac12\FF_{\eps_i}''(u_i)[X_i,X_i]
 &=\int\big(|dX_i|^2+du_i\cdot d(S_X^2u_i)
                        -\eps_i Z\cdot S_X^2u_i\big)\dmu\\
 &\longrightarrow
       \int\big(|dX|^2+du\cdot d(S_X^2u)\big)\dmu=Q_u(X).
 \end{aligned}
\end{equation}
The last equality follows by testing \eqref{harm} with $S_X^2u$
and using $u\cdot S_X^2u=-|S_Xu|^2=-|X|^2$.

For any fixed fields $X^1,\ldots,X^j$ of this kind, set
$X_i^a=S_{X^a}u_i$. The construction is linear in $X$. Applying
\eqref{idxlimit} to $X^a\pm X^b$ gives entrywise convergence
\begin{align*}
  \left(\tfrac12\FF_{\eps_i}''(u_i)[X_i^a,X_i^b]\right)_{a,b=1}^j
                 \longrightarrow
  \left(Q_u(X^a,X^b)\right)_{a,b=1}^j ,
\end{align*}
where $Q_u(\cdot,\cdot)$ denotes the polarization. A negative
definite limit would give $\ind_{\A\oplus\V}\FF_{\eps_i}''(u_i)\ge j$
for large $i$, contrary to \eqref{choose}. Thus on this space of fields
\begin{equation}\label{index}
                      \ind Q_u\le j-1 .
\end{equation}
This completes the proof of Proposition \ref{fixedprop}.\qedhere
\end{proof}

\section{Estimates in the transverse variables}\label{sec:normal}

For the limit $u$ in Proposition~\ref{fixedprop}, the signs of
$a$ and $b$ allow arbitrary local scalar tests, whereas the
index estimate \eqref{index} concerns equivariant fields.
Near $\Sigma$, we use the coordinates
\begin{align*}
  (x,\xi)\longmapsto (x,\sqrt{1-|x|^2}\,\xi),\qquad
         x\in B_{1/2}(0)\subset\R^3,\quad \xi\in\Sph^{q-1}.
\end{align*}
Write $F=(a e^{ik\theta},b,c)$, so that
\begin{align*}
 F\colon B_{1/2}(0)\setminus\{0\}\longrightarrow\Sph^3,
 \qquad u(x,\xi)=(F_1(x),F_2(x),F_3(x),F_4(x)\xi).
\end{align*}
Restriction to $\xi=\xi_0$ and projection of the last block
onto $\xi_0$ give $F$ as a smooth map for $x\ne0$, including
on the $t$-axis. For $q=1$, take $\xi_0=1$ and use reflection
in $y$ on the other sheet.

Put
\begin{align*}
 \mathsf G_x=I-xx^{\mathsf T},\qquad
 w(x)=(1-|x|^2)^{(q-2)/2},\qquad U_q(r)=\frac{q-1}{1-r^2}.
\end{align*}
The two diagonal blocks of the metric are
$I+xx^{\mathsf T}/(1-r^2)$ and $(1-r^2)g_{\Sph^{q-1}}$.
The first has inverse $\mathsf G_x$ and determinant $(1-r^2)^{-1}$.
Consequently the normalized volume and the squared differential
of a scalar function $\varphi$ are given by
\begin{equation}\label{liftmetric}
 \begin{aligned}
 d\mu &= \frac{b_q}{4\pi}w(x)\dd x\dd\mu(\xi),\\
 |d\varphi|^2&=\mathsf G_x\nabla_x\varphi\cdot\nabla_x\varphi
                      +(1-r^2)^{-1}|d_\xi\varphi|^2 .
 \end{aligned}
\end{equation}
Here $b_q$ is as in \eqref{sphere:metric} and $\dd x$ is
Lebesgue measure. When $q=1$ the angular derivative is zero
and each sheet carries half the mass.

Let $\mathcal L=-w^{-1}\divg_x(w \mathsf G_x\nabla_x)$ and let $E_4$
be the last coordinate vector in $\R^4$. Since
$-\Delta_{\Sph^{q-1}}\xi=(q-1)\xi$ for $q\ge2$, the harmonic
map equation and \eqref{liftmetric} yield
\begin{equation}\label{normal}
 \begin{aligned}
 &\mathcal L F+U_q(r)cE_4=e F,\\
 &e=|du|^2=\sum_{\alpha,\beta=1}^3(\mathsf G_x)_{\alpha\beta}
             \p_\alpha F\cdot\p_\beta F+U_q(r)c^2 .
 \end{aligned}
\end{equation}
In fact the $x$ derivatives of the last block give
$(\mathcal L c)\xi$, and the angular part gives $U_q(r)c\xi$.
For $q=1$, we have $U_1\equiv0$. Conversely \eqref{normal} reconstructs
the full harmonic map equation wherever $F$ is smooth.

\begin{proposition}\label{grad}
Let $F$ be a smooth solution of \eqref{normal} on $0<|x|<1/2$
with values in $\Sph^3$ and the symmetries in \eqref{ansatz}.
Suppose $a>0$ for $\rho>0$ and $tb>0$ for $t\ne0$. Then
\begin{equation}\label{scale}
           \sup_{0<|x|<1/4}|x|\,|\nabla_x F(x)|\le K(n,k).
\end{equation}
For any sequence $R_i\downarrow0$, the maps $F(R_i\,\cdot)$ have
a subsequence converging smoothly on compact subsets of
$\R^3\setminus\{0\}$ to a harmonic map into $\Sph^3$.
\end{proposition}
\begin{proof}
Fix $x_*$ with
$0<R=|x_*|<1/4$. Write
\begin{align*}
 B_j=B(x_*,2^{-j}R)\subset\R^3,\quad
 \widetilde B_j=\{(x,\sqrt{1-|x|^2}\,\xi):x\in B_j,\
                                  \xi\in\Sph^{q-1}\}.
\end{align*}
Write $K=K(n,k)$ for a constant which may vary. On $B_2$,
$3R/4<|x|<5R/4$. Choose
\begin{align*}
 (h,P_0)=
 \begin{cases}
 (a,k^2/\rho^2),&\rho(x_*)\ge R/\sqrt2\quad(\rho\ge R/4),\\
 (|b|,0),&\rho(x_*)< R/\sqrt2\quad(|t|\ge R/4).
 \end{cases}
\end{align*}
The scalar equations of the first two blocks give on $\widetilde B_2$
\begin{align*}
              h>0,\quad (-\Delta+P_0-e)h=0,\quad
                         0\le P_0\le16k^2/R^2 .
\end{align*}
Indeed $|d\theta|^2=\rho^{-2}$ in the first case and $t$ has fixed
sign in the second. For $\varphi\in C_c^\infty(\widetilde B_2)$,
\eqref{pic} gives
\begin{align*}
 \int \big(|d\varphi|^2+(P_0-e)\varphi^2\big)\dmu
       =\int h^2|d(\varphi/h)|^2\dmu\ge0 .
\end{align*}
In particular,
\begin{equation}\label{patch}
              \int e\varphi^2\dmu
                 \le\int(|d\varphi|^2+P_0\varphi^2)\dmu .
\end{equation}
Here the test $\varphi^2/h$ in the scalar equation need not
respect any symmetry. Since $e$ and
$P_0$ are bounded on the closure for each fixed ball,
\eqref{patch} extends to $H^1_0(\widetilde B_2)$.

\smallskip
We apply the Bochner formula on the unit $n$-sphere to the
reconstructed harmonic map. Let $Ddu$ denote the Hessian of the
ambient components of $u$, and $\nabla du$ the intrinsic covariant
derivative. The componentwise formula gives
\begin{align*}
 \tfrac12\Delta e=|Ddu|^2+(n-1)e+\langle du,d\Delta u\rangle
                =|Ddu|^2+(n-1)e-e^2 ,
\end{align*}
since $\Delta u=-eu$ and $u\cdot du=0$. Differentiating the
latter identity shows that the normal part of $Ddu$ is
$-(u^*g_{\Sph^n})u$. Thus
\begin{align*}
 |Ddu|^2=|\nabla du|^2+|u^*g_{\Sph^n}|^2,\qquad
 |u^*g_{\Sph^n}|^2\ge\frac1n(\operatorname{tr}u^*g_{\Sph^n})^2
                         =\frac1n e^2 .
\end{align*}
For $f=|du|$, letting $\tau\downarrow0$ in
\begin{align*}
 |d\sqrt{e+\tau^2}|=\frac{|\langle\nabla du,du\rangle|}{\sqrt{e+\tau^2}}
 \le|\nabla du|
\end{align*}
gives $|df|\le|\nabla du|$ a.e. Hence
\begin{align*}
             \tfrac12\Delta e\ge |df|^2-(1-1/n)e^2 .
\end{align*}

For $\eta\in C_c^\infty(\widetilde B_2)$, integrate against
$\eta^2$ and use $de=2f\,df$. After integration by parts,
\begin{align*}
 \int\big(\eta^2|df|^2+2\eta f\langle d\eta,df\rangle\big)\dmu
                \le (1-1/n)\int\eta^2 e^2\dmu .
\end{align*}
On the other hand $\eta f\in H^1_0(\widetilde B_2)$, so taking
$\varphi=\eta f$ in \eqref{patch} gives
\begin{align*}
 \int\eta^2e^2\dmu
 &\le \int\big(\eta^2|df|^2+2\eta f\langle d\eta,df\rangle\big)\dmu
          +\int e(|d\eta|^2+P_0\eta^2)\dmu\\
 &\le (1-1/n)\int\eta^2e^2\dmu+\int e(|d\eta|^2+P_0\eta^2)\dmu .
\end{align*}
The coefficients of the mixed terms agree. Subtraction leaves
\begin{equation}\label{bochbound}
           \int\eta^2 e^2\dmu
              \le n\int e\big(|d\eta|^2+P_0\eta^2\big)\dmu .
\end{equation}

We now integrate out the $\xi$ variable. On $B_2$ one has
$\tfrac34 I\le \mathsf G_x\le I$ and $K^{-1}\le w(x)\le K$.
For any nonnegative function $g=g(x)$ and $j\ge2$, by
\eqref{liftmetric} we obtain
\begin{align*}
 K^{-1}\int_{B_j}g\dd x
 \le\int_{\widetilde B_j}g\dmu
 \le K\int_{B_j}g\dd x .
\end{align*}
In particular $\mu(\widetilde B_j)\le KR^3$. Choose
$0\le\eta_j\le1$ in $C_c^\infty(B_j)$, equal to one on
$B_{j+1}$, with $|\nabla_x\eta_j|\le K/R$, for $j=2,3$.
Their lifts satisfy $|d\eta_j|\le K/R$. Apply \eqref{patch}
with $\eta_2$, and then \eqref{bochbound} with $\eta_3$.
Since $e$ is independent of $\xi$, it follows that
\begin{equation}\label{transenergy}
 \begin{aligned}
 \int_{B_3}e\dd x
    &\le K R^{-2}\mu(\widetilde B_2)\le K R ,\\
 \int_{B_4}e^2\dd x
    &\le K R^{-2}\int_{B_3}e\dd x\le K/R .
 \end{aligned}
\end{equation}

\smallskip
Let $x=x_*+RX$, $G(X)=F(x)$ and $e_R(X)=R^2e(x)$.
Writing $D_s=B(0,s)\subset\R^3$, we obtain from
\eqref{transenergy}
\begin{equation}\label{scaledenergy}
             \int_{D_{1/16}} e_R^2\dd X
                    = R\int_{B_4} e^2\dd x\le K .
\end{equation}
The factor $R$ here comes from the three normal variables.
The rescaled system is
\begin{equation}\label{rescaled}
 \begin{aligned}
 &-w(x)^{-1}\divg_X\big(w(x)\mathsf G_x\nabla_X G\big)
          =e_R G-R^2U_q(|x|)G_4 E_4 ,\\
 &e_R=\sum_{\alpha,\beta=1}^3(\mathsf G_x)_{\alpha\beta}
       \p_{X_\alpha}G\cdot\p_{X_\beta}G+R^2U_q(|x|)G_4^2 .
 \end{aligned}
\end{equation}
The eigenvalues of $\mathsf G_x$ lie in $[3/4,1]$ on $D_{1/16}$.
All derivatives of the coefficients with respect to $X$ are
bounded independently of $R$. More explicitly,
$\divg_x \mathsf G_x=-4x$ and $\mathsf G_x\nabla_x\log w=-(q-2)x$, so
the left side of the first equation is written as
\begin{align*}
             -\sum_{\alpha,\beta=1}^3(\mathsf G_x)_{\alpha\beta}
                       \p_{X_\alpha X_\beta}G
                       +nR\,x\cdot\nabla_X G .
\end{align*}
The second equation gives
\begin{equation}\label{scaledgrad}
 \tfrac34|\nabla_X G|^2\le e_R\le|\nabla_X G|^2+KR^2 .
\end{equation}

For $0<s'<s\le1/16$ and $1<p_0<\infty$, the interior estimates
for linear elliptic equations \cite[Chapter 9]{GT}, applied
componentwise to \eqref{rescaled}, give
\begin{align*}
 \|G\|_{W^{2,p_0}(D_{s'})}
 \le K_{s,s',p_0}\big(1+\|e_R\|_{L^{p_0}(D_s)}\big),
\end{align*}
using $|G|=1$. In dimension three,
$W^{1,2}\hookrightarrow L^6$ and
$W^{1,3}\hookrightarrow W^{1,24/11}\hookrightarrow L^8$.
By \eqref{scaledenergy}, \eqref{scaledgrad} and Morrey's inequality,
\begin{align*}
 \|G\|_{W^{2,2}(D_{1/32})}+\|\nabla_X G\|_{L^6(D_{1/32})}
 &\le C(1+\|e_R\|_{L^2(D_{1/16})})\le K,\\
 \|G\|_{W^{2,3}(D_{1/64})}+\|\nabla_X G\|_{L^8(D_{1/64})}
 &\le C(1+\|e_R\|_{L^3(D_{1/32})})\le K,\\
 \|G\|_{C^{1,1/4}(D_{1/128})}
 &\le C(1+\|e_R\|_{L^4(D_{1/64})})\le K .
\end{align*}
At $X=0$, $R|\nabla_xF(x_*)|=|\nabla_XG(0)|\le K$, showing \eqref{scale}.

The right side of the first equation in \eqref{rescaled}
is now uniformly H\"older continuous on a smaller ball by the
second equation. Interior
Schauder estimates and differentiation yield, for each $\ell\ge1$,
\begin{align*}
             |x_*|^\ell|\nabla_x^\ell F(x_*)|\le K_\ell(n,k).
\end{align*}
Consequently, $F_i^*(X)=F(R_iX)$ satisfies
$|\nabla_X^\ell F_i^*|\le K_\ell a^{-\ell}$ on $a\le|X|\le b$
whenever $0<a<b$ and $R_i b<1/4$. By a diagonal argument, we obtain a subsequence converging to
$F_\infty$ on all compact annuli.
For these dilations, the equations have the form \eqref{rescaled}
with $x=R_iX$ and $R=R_i$. The coefficients $\mathsf G_{R_iX}$ and
$w(R_iX)$ converge smoothly to $I$ and $1$, respectively, while
$R_i^2U_q(R_i|X|)\to0$ smoothly. Passing to the limit gives
\begin{align*}
             -\Delta F_\infty=|\nabla F_\infty|^2 F_\infty
                         \quad\text{in }\R^3\setminus\{0\}.
\end{align*}
\end{proof}

The scalar estimate used in Proposition~\ref{grad} also gives
the following Liouville theorem in the three normal variables.

\begin{corollary}\label{liou}
Let $G\colon\R^3\to\Sph^3$ be a smooth harmonic map. If
\begin{align*}
  \int_{\R^3}|dG|^2\varphi^2\dd x
                \le\int_{\R^3}|d\varphi|^2\dd x
        \qquad\text{for all }\varphi\in C_c^\infty(\R^3),
\end{align*}
then $G$ is constant.
\end{corollary}
\begin{proof}
Put $e_0=|dG|^2$. The Euclidean Bochner identity and the trace
inequality $|G^*g_{\Sph^3}|^2\ge e_0^2/3$ give
\begin{align*}
 \tfrac12\Delta e_0\ge |d\sqrt{e_0}|^2-\tfrac23e_0^2 .
\end{align*}
Testing the hypothesis with $\eta\sqrt{e_0}$ by $H^1$ approximation
and integrating the preceding inequality against $\eta^2$ gives
\begin{align*}
 \int\eta^2e_0^2\dd x\le\int|d(\eta\sqrt{e_0})|^2\dd x
 \le\tfrac23\int\eta^2e_0^2\dd x+\int e_0|d\eta|^2\dd x.
\end{align*}
With cutoffs for $B_R\subset B_{2R}\subset B_{4R}$, we obtain
\begin{align*}
 \int_{B_R} e_0^2\dd x\le K R^{-2}\int_{B_{2R}} e_0\dd x
                   \le K'/R .
\end{align*}
Letting $R\to\infty$ finishes the proof.
\end{proof}

\section{Tangent maps, removability and concentration}\label{sec:tangent}

Let $u$ be weakly harmonic on $\Sph^n$ and smooth off $\Sigma$,
with the symmetries and signs of Proposition~\ref{fixedprop}.
We use the notation of Section~\ref{sec:normal}. A transverse
tangent map is a smooth limit of the rescalings
$F(R_i\,\cdot)$ on compact annuli as $R_i\downarrow0$.
Proposition~\ref{grad} gives such a limit along a subsequence of
any sequence of radii. We first show that each limit is homogeneous
of degree zero.

Let $\sigma=\log r$, $a_0=1-r^2$ and use a dot for $\partial_\sigma$.
Write $\langle\cdot\rangle$ for the angular probability mean on
$\Sph^2$. Define
\begin{align*}
 T=\av{|\dot F|^2},\quad E=\av{|d_\omega F|^2},\quad
 M_c=\av{c^2},\qquad H=E-a_0 T+r^2U_q(r)M_c .
\end{align*}
Multiplication of \eqref{normal} by $r^2$ gives
\begin{equation}\label{cyl}
 -a_0\ddot F-(a_0-q r^2)\dot F-\Delta_{\Sph^2}F
              +r^2U_q(r)c E_4=r^2 e F .
\end{equation}
Indeed the radial second-order operator is
$-(r^2w)^{-1}\partial_r(r^2w a_0\partial_r)$ before this
multiplication. Since $\partial_r=r^{-1}\partial_\sigma$ and
$(rw a_0)'=w(a_0-q r^2)$, the first derivative coefficient
has the stated sign. Pair \eqref{cyl} with $2\dot F$ and
integrate in $\omega$. The constraint gives $\dot F\cdot F=0$,
and integration by parts on the two-sphere yields
\begin{align*}
        -a_0\dot T-2(a_0-q r^2)T+\dot E+r^2U_q(r)\dot M_c=0 .
\end{align*}
Set $r_0=\min\{1/8,1/(3\sqrt q)\}$. Since $\dot a_0=-2r^2$ and
$\partial_\sigma(r^2U_q(r))=2(q-1)r^2/(1-r^2)^2$,
differentiation yields
\begin{align*}
 \dot H=2(1-q r^2)T+\frac{2(q-1)r^2}{(1-r^2)^2}\,M_c
           \ \ge\ \frac{16}{9}\,T \qquad (0<r\le r_0).
\end{align*}
Indeed $qr_0^2\le1/9$. On this whole interval \eqref{scale},
bounds $|\dot F|$ and $|d_\omega F|$ by a constant, so $H$
is bounded. It follows that $H$ has a finite limit $H_-$ as
$\sigma\to-\infty$ and
\begin{align*}
 \int_{-\infty}^{\log r_0}T\dd\sigma
          \le\tfrac9{16}\big(H(\log r_0)-H_-\big)<\infty .
\end{align*}
For $0<a_*<b_*<\infty$, take a subsequence as in Proposition~\ref{grad}.
With $F_i^*(\eta,\omega)=F(R_i\eta,\omega)$,
\begin{align*}
 \int_{a_*}^{b_*}\av{|\eta\partial_\eta F_\infty|^2}\frac{d\eta}{\eta}
 =\lim_i\int_{\log(a_*R_i)}^{\log(b_*R_i)}T\dd\sigma=0 .
\end{align*}
Thus $F_\infty(\eta,\omega)=\Phi(\omega)$ for a smooth
$\Phi\colon\Sph^2\to\Sph^3$, and
\begin{align*}
 0=\eta^2(\Delta F_\infty+|\nabla F_\infty|^2 F_\infty)
   =\Delta_{\Sph^2}\Phi+|d_\omega\Phi|^2\Phi .
\end{align*}

\begin{lemma}\label{class}
Every angular limit $\Phi$ obtained above is either one of the
two constants $\pm E_4$ or the equatorial map $(Y,0)$. In the latter case
$\int_{\Sph^2}|d\Phi|^2\dmu=2k$.
\end{lemma}
\begin{proof}
Write $\Phi=(\psi e^{ik\theta},v,h)$, $P=(\psi,v,h)$ and
$e_\Phi=|d\Phi|^2$. By equivariance and the limiting signs,
\begin{align*}
 \psi\ge0,\quad v\cos\alpha\ge0,\quad \psi(0)=\psi(\pi)=0,\qquad
 P(\pi-\alpha)=(\psi(\alpha),-v(\alpha),h(\alpha)).
\end{align*}
The $v,h$ equations and smoothness along a meridian give
\begin{align*}
 (\sin\alpha\,w')'+e_\Phi\sin\alpha\,w=0\quad(w=v,h),\qquad
 \sin\alpha(vh'-hv')=\mathrm{const}=0.
\end{align*}
Thus if $v\not\equiv0$, uniqueness of the Cauchy problem gives
$h=cv$ for a constant $c$, and parity forces $h=0$.

With $\mathbf e_1=(1,0,0)$, the angular system yields
\begin{align*}
 P''+\cot\alpha\,P'+e_\Phi P&=k^2\psi\,\mathbf e_1/\sin^2\alpha,\\
 (\sin^2\alpha\,|P'|^2-k^2\psi^2)'&=-2e_\Phi\sin^2\alpha\,P\cdot P'=0.
\end{align*}
Evaluation at a pole gives
\begin{equation}\label{first}
 \sin^2\alpha\,|P'|^2-k^2\psi^2=0 .
\end{equation}
If $v\equiv0$, then $P'(\pi/2)=0$, so \eqref{first} implies
$\psi(\pi/2)=0$. Uniqueness for the first scalar equation gives
$\psi\equiv0$, hence $\Phi=\pm E_4$.

Otherwise $h=0$ and $\psi(\pi/2)=1$. An interior zero of $\psi$
would give $\psi=\psi'=0$ there, contradicting uniqueness.
Write $(\psi,v)=(\sin f_*,\cos f_*)$ with $0<f_*<\pi$. Then
\begin{align*}
 |f_*'|=\frac{k\sin f_*}{\sin\alpha}>0,\quad
 f_*(\pi/2)=\pi/2,\quad f_*\le\pi/2\quad(0<\alpha\le\pi/2).
\end{align*}
By \eqref{angular}, we have $f_*'>0$ and
\begin{align*}
 \log\tan(f_*/2)=k\log\tan(\alpha/2),\quad
 \Phi=(Y,0),\quad \int_{\Sph^2}|d\Phi|^2\dmu=2k.
\end{align*}
\end{proof}

\begin{proposition}\label{removal}
Let $u$ be a weakly harmonic map of the form \eqref{ansatz}
which is smooth off $\Sigma$, with $a>0$ for $\rho>0$ and
$tb>0$ for $t\ne0$. If the index of $u$ on smooth equivariant tangent
fields compactly supported in $\Sph^n\setminus\Sigma$ is finite,
then $u$ extends smoothly across $\Sigma$. After possibly
reversing the last target block the extension equals $(0,0,\xi)$
on $\Sigma$ and has degree $k$.
\end{proposition}
\begin{proof}
Suppose that for a sequence $R_i\downarrow0$ the maps
$F(R_i\,\cdot)$ converge smoothly on compact annuli to a
nonconstant $\Phi$ as in Lemma~\ref{class}. Fix the nonzero
$\phi\in C_c^\infty(1,e^4)$ in \eqref{negative}. For $e^4R_i<1/4$,
take
\begin{align*}
 \Xi=(0,0,\xi),\qquad
 X_i=\phi(r/R_i)\big(\Xi-(\Xi\cdot u)u\big)
           =\phi(r/R_i)(\Xi-cu).
\end{align*}
Extend $X_i$ by zero. These are smooth equivariant tangent fields
supported off $\Sigma$, also for $q=1$ with $\xi=\sgn y$.
Write $e=|du|^2$, $X_i^*(\eta,\omega,\xi)=X_i(R_i\eta,\omega,\xi)$
and $a_i^*=1-R_i^2\eta^2$. Since $\Phi=(Y,0)$, on $1\le\eta\le e^4$,
\begin{align*}
 X_i^*\to\phi(\eta)\Xi\ \text{smoothly},\qquad
 R_i^2e(R_i\eta,\omega)\to\eta^{-2}e_\Phi(\omega),\qquad
 e_\Phi=|d\Phi|^2 .
\end{align*}
By \eqref{sphere:metric}, at $r=R_i\eta$,
\begin{align*}
 R_i^2|dX_i|^2&=a_i^*|\partial_\eta X_i^*|^2+
 \eta^{-2}|d_\omega X_i^*|^2+\frac{R_i^2}{a_i^*}|d_\xi X_i^*|^2
 \longrightarrow|\phi'(\eta)|^2,\\
 d\mu&=b_q R_i^3\eta^2(a_i^*)^{(q-2)/2}\dd\eta\dd\mu(\omega)\dd\mu(\xi).
\end{align*}
The convergence is uniform, whence
\begin{equation}\label{negindex}
 \lim_i\frac{Q_u(X_i)}{b_q R_i}
 =\int_0^\infty\left(\eta^2|\phi'(\eta)|^2
       -\av{e_\Phi}\phi(\eta)^2\right)\dd \eta<0.
\end{equation}
From Lemma~\ref{class}, we get $\av{e_\Phi}=2k$, so the sign follows
from \eqref{negative}. By \eqref{negindex}, choose $i_\ell$ with
$Q_u(X_{i_\ell})<0$ and $e^4 R_{i_{\ell+1}}<R_{i_\ell}$.
For every $N\ge1$, disjointness of the supports gives
\begin{align*}
 Q_u\left(\sum_{\ell=1}^N t_\ell X_{i_\ell}\right)
  =\sum_{\ell=1}^N t_\ell^2 Q_u(X_{i_\ell})<0
            \qquad\text{for }(t_1,\ldots,t_N)\ne0 .
\end{align*}
This contradicts finiteness of the index. In particular, for
the limit in Proposition~\ref{fixedprop}, taking $N=j$ gives
$j$ negative directions along the same map, a contradiction
with \eqref{index}.

All transverse tangent maps are therefore constant, with values in
$\{E_4,-E_4\}$. Smooth precompactness from Proposition~\ref{grad}
implies
\begin{align*}
 \sup_{|x|=r}\operatorname{dist}
       (F(x),\{E_4,-E_4\})\longrightarrow0\qquad(r\downarrow0).
\end{align*}
Indeed, otherwise there would be radii $R_i\downarrow0$ and
directions $\omega_i$ where the distance stays bounded below.
Passing to a subsequence with $\omega_i\to\omega$ and uniform
convergence on the unit sphere would contradict constancy of
the tangent. For all small $|x|>0$, the image lies in the disjoint
union of the balls of radius $1/2$ about $\pm E_4$. The punctured
three-ball is connected, so only one ball is met. Thus $F$ has
a single limit at the origin. If necessary compose $u$ with
$\operatorname{diag}(I_3,-I_q)$ to make $c\to1$. This
orthogonal map commutes with the target action and preserves
the energy and equivariant index. For $q=1$, the two charts give
opposite last coordinates by oddness. In all cases, writing
$u(x,\xi)$ in the tubular chart,
\begin{align*}
 |u(x,\xi)-(0,0,\xi)|^2=|F(x)-E_4|^2\longrightarrow0
\end{align*}
uniformly in $\xi$. This gives the continuous extension
$u(0,\xi)=(0,0,\xi)$ on $\Sigma$.
This choice is made before assigning the degree. The determinant
of the last-block reflection is $(-1)^q$.

At a point $(0,\xi_0)\in\Sigma$ take $v=(0,0,\xi_0)$. Then $h=u\cdot v\ge1/2$ locally. The weak
equation across $\Sigma$ gives
\begin{equation}\label{hemreg}
                 \divg(h^2 d(u/h))=0 .
\end{equation}
Indeed, for smooth compactly supported $X$, test the equations for
$u,h$ with $hX,u\cdot X$, respectively. These continuous $H^1$
tests admit smooth approximations uniformly and in $H^1$. Subtraction gives
\begin{align*}
 0&=\int\big(du\cdot d(hX)-dh\cdot d(u\cdot X)\big)\dmu\\
 &=\int(h\,du-u\,dh)\cdot dX\dmu=\int h^2d(u/h)\cdot dX\dmu .
\end{align*}
Since $1/4\le h^2\le1$, the De Giorgi--Nash and interior Schauder
estimates applied to \eqref{hemreg} give successively
\begin{align*}
 L=u/h\in C^\gamma_{\rm loc},\qquad h=|L|^{-1}\in C^\gamma_{\rm loc},
 \qquad L\in C^{1,\gamma}_{\rm loc},\qquad u\in C^\infty
\end{align*}
by iteration.

To compute the degree, consider the smooth comparison map
\begin{align*}
             \widehat G_k(z,t,y)=\frac{(z^k,t,y)}
                           {(\rho^{2k}+t^2+s^2)^{1/2}} .
\end{align*}
For $r>0$, $a\rho^k+bt>0$ implies $u\ne-\widehat G_k$, while
$u=\widehat G_k$ on $\Sigma$. Thus
\begin{align*}
 H_\tau=\frac{(1-\tau)u+\tau\widehat G_k}{|(1-\tau)u+\tau\widehat G_k|}
 \qquad(0\le\tau\le1)
\end{align*}
is a homotopy. Put $G_k(z,t,y)=(z^k,t,y)$ and choose
$0<|w|<\min_{\Sph^n}|G_k|$. For the unit ball $B\subset\R^{n+1}$, we find
\begin{align*}
 G_k^{-1}(w,0,0)&=\{(z,0,0):z^k=w\}\subset B,\quad
 \det dG_k(z,0,0)=k^2|z|^{2k-2}>0,\\
 \deg u&=\deg\widehat G_k=\deg(G_k,B,0)=\deg(G_k,B,(w,0,0))=k .
 \qedhere
\end{align*}
\end{proof}

The degree computation used $c=1$ on $\Sigma$ and imposed no
sign condition on $c$ away from $\Sigma$.
We show that a fixed sign is impossible in the following range.

\begin{proposition}\label{sign}
Let $n\ge8$, $k\ge2$ and let $u=(a e^{ik\theta},b,c\xi)$ be a
smooth harmonic self-map of $\Sph^n$ of the form \eqref{ansatz}.
Suppose that none of the three components vanishes identically
and that $a\ge0$ and $tb\ge0$. Then $c$ takes both signs on
$\{s>0\}$.
\end{proposition}
\begin{proof}
Suppose otherwise. After reversing the last target factor we may
assume that $c\ge0$. Write $e=|du|^2$. The component equations give
\begin{align*}
 -\Delta b=eb,\qquad
 \left(-\Delta+\frac{q-1}{s^2}\right)c=ec\quad(s>0).
\end{align*}
The strong maximum principle gives $b>0$ on $t>0$ and $c>0$ on
$s>0$. Indeed $b$ is odd in $t$, and $\{s>0\}$ is connected since
$q\ge6$. For $c$, one applies the principle on interior balls,
where the potential is bounded. On $t<0$, we use $-b$.

Put $h=(t^2+s^2)^{1/2}$. For this comparison, we use polar
coordinates adapted to the classical join,
\begin{align*}
 (z,t,y)=(\sin\beta\,e^{i\theta},\cos\beta\,\omega),\qquad
 h=\cos\beta,\quad \omega\in\Sph^{n-2},\quad 0<\beta<\pi/2 .
\end{align*}
The metric and the normalized volume measure are given, respectively
\begin{align*}
 \dd\beta^2+\sin^2\beta\dd\theta^2+\cos^2\beta\,g_{\Sph^{n-2}},
 \quad (n-1)\varpi(\beta)\dd\beta\,\frac{d\theta}{2\pi}\dd\mu(\omega),
\end{align*}
where $\varpi(\beta)=\sin\beta\cos^{n-2}\beta$. The comparison field
\begin{align*}
 D_0=\left(0,\frac{t}{h},\frac{y}{h}\right)=(0,\omega)
\end{align*}
has squared differential $(n-2)/h^2$ and belongs to $\A\oplus\V$.
In fact the marginal density of $h$ is $(n-1)h^{n-2}$, and
cutting off $D_0$ on $h<2\eta$ costs $O(\eta^{n-3})$ in
Dirichlet energy, including the term with differentiated cutoff.

Apply \eqref{pic} to the positive solutions $|b|$ on the two
hemispheres and $c$ on $s>0$, using respectively the scalar tests
$t/h$ and $s/h$. These tests are justified by Lemma~\ref{axes}
applied to $D_0$. In the second inequality, convergence of the
reconstructed last block in $H^1$ controls both the scalar
gradient and the angular term by \eqref{density}. Since $e$ is
bounded, we obtain
\begin{align*}
 \int e\,\frac{t^2}{h^2}\dmu
     &\le\int |d(t/h)|^2\dmu ,\\
 \int e\,\frac{s^2}{h^2}\dmu
     &\le\int\left(|d(s/h)|^2+\frac{q-1}{s^2}\frac{s^2}{h^2}\right)\dmu .
\end{align*}
Adding gives
\begin{equation}\label{uppercompare}
                 \D(u)\le\D(D_0)=\int\frac{n-2}{h^2}\dmu .
\end{equation}

Now let $\mathbf b_*=(b,c\xi)$, so $|\mathbf b_*|^2=1-a^2$.
At fixed $\beta$ every component of $\mathbf b_*$ is odd under reflection
of the corresponding coordinate of $\omega$. Hence $\mathbf b_*$ has mean zero on $\Sph^{n-2}$. The first nonzero eigenvalue of that sphere
is $n-2$, and therefore
\begin{align*}
 \int_{\Sph^{n-2}}|d_\omega \mathbf b_*|^2\dmu(\omega)
 \ge(n-2)\int_{\Sph^{n-2}}(1-a^2)\dmu(\omega).
\end{align*}
Discarding $|\partial_\beta \mathbf b_*|^2$ and $h^{-2}|d_\omega a|^2$
in the energy, we find
\begin{align*}
 \D(u)-\D(D_0)
 \ge\int\left(|\partial_\beta a|^2+
       \left(\frac{k^2}{\sin^2\beta}
             -\frac{n-2}{\cos^2\beta}\right)a^2\right)\dmu\ge0 .
\end{align*}
To prove the last inequality, fix $\omega$ and write
$V_k=k^2/\sin^2\beta-(n-2)/\cos^2\beta$. By restricting the
first component to $\theta=0$, we obtain a smooth function
$a=a(\beta,\omega)$ up to both endpoints. Equivariance forces
$a(0,\omega)=0$. Completing the square, we obtain
\begin{equation}\label{joinsquare}
\begin{aligned}
 &\int_0^{\pi/2} (|a'|^2+V_ka^2)\varpi\dd\beta\\
 &\quad=\int_0^{\pi/2}\left[
     \left(a'-\frac{2a}{\sin\beta\cos\beta}\right)^2
        +\frac{k^2-4}{\sin^2\beta}a^2
        +\frac{n-8}{\cos^2\beta}a^2\right]\varpi\dd\beta .
\end{aligned}
\end{equation}
Indeed the mixed term integrates to
\begin{align*}
 -2\int_0^{\pi/2}(a^2)'\cos^{n-3}\beta\dd\beta
       =-2(n-3)\int_0^{\pi/2}\frac{a^2\varpi}{\cos^2\beta}\dd\beta .
\end{align*}
The boundary term vanishes since $a(0,\omega)=0$ and $n\ge8$.
Since $k\ge2$ and $n\ge8$, it follows from
\eqref{uppercompare} and \eqref{joinsquare} that,
for almost every $\omega\in\Sph^{n-2}$,
\begin{align*}
	\int_0^{\pi/2}\left[
	\left(a'-\frac{2a}{\sin\beta\cos\beta}\right)^2
	+\frac{k^2-4}{\sin^2\beta}a^2
	+\frac{n-8}{\cos^2\beta}a^2
	\right]\varpi\dd\beta=0.
\end{align*}
Hence, by continuity, for every $\omega\in\Sph^{n-2}$
and $0<\beta<\pi/2$, we have
\begin{align*}
	(a\cot^2\beta)'
	=\cot^2\beta\left(a'
	-\frac{2a}{\sin\beta\cos\beta}\right)=0.
\end{align*}
Since $a$ is bounded, we obtain
\begin{align*}
	a(\beta,\omega)\cot^2\beta
	=\lim_{t\uparrow\pi/2}a(t,\omega)\cot^2t=0.
\end{align*}
Thus $a\equiv0$, a contradiction even in the
borderline case $n=8$ and $k=2$.
\end{proof}

\begin{proof}[{\pdfbookmark[2]{Proof of Theorem \ref*{main}}{prf-main}}Proof of Theorem~\ref{main}]
Fix $n\ge3$ and $k=|d|\ge1$. For each $j\ge j_0$, apply
Proposition~\ref{fixedprop} to the critical points in \eqref{choose}
at this fixed level. We obtain a sequence $\eps_{j,i}\downarrow0$
and a weakly harmonic map $w_j$ such that
\begin{equation}\label{fixedfamily}
    u_{\eps_{j,i},j}\longrightarrow w_j
       \quad\text{strongly in }H^1\quad(i\to\infty),\qquad
    \D(w_j)=m_j<m .
\end{equation}
The limit is smooth off $\Sigma$ and satisfies the two strict sign
conditions there. The index bound \eqref{index} allows us to
apply Proposition~\ref{removal}. For a suitable sign $\sigma_j\in\{1,-1\}$, put
\begin{align*}
 T_j=\operatorname{diag}(I_3,\sigma_j I_q),\qquad
 v_j=T_j w_j=(a_j e^{ik\theta},b_j,c_j\xi).
\end{align*}
Then $v_j$ extends smoothly, with $v_j(0,\xi)=(0,0,\xi)$ and $\deg v_j=k$.
The sign is chosen before computing the degree. In particular, we deduce from Lemma~\ref{annuli} that
$\D(v_j)=m_j\to m$.

The transformation $T_j$ commutes with the target action and
preserves the quadratic form on transporting fields. We claim
that
\begin{equation}\label{fullbound}
                              \ieq(v_j)\le j-1 .
\end{equation}
The bound in \eqref{index} initially concerns fields supported
off $\Sigma$. Given any smooth equivariant tangent field $X$
along $v_j$, put $X_h=\chi_h(r)X$ with the cutoff of
\eqref{capacity}. This is again an equivariant tangent field and
\begin{align*}
 \|X_h-X\|_{H^1}\le
 \|X\|_{H^1(\{r<2h\})}+\|X\|_\infty\|d\chi_h\|_2\longrightarrow0 .
\end{align*}
For this fixed $j$, $|dv_j|^2$ is bounded on the whole sphere.
Hence the matrices of $Q_{v_j}$ on any finite list of such
cutoff fields converge to the original matrix. A negative
$j$-plane would persist for small $h$, contrary to \eqref{index}.
This implies \eqref{fullbound}.

To identify the limit as $j\to\infty$, choose one member of
each sequence in \eqref{fixedfamily}. Starting with $\widehat\eps_{j_0-1}=1$,
choose $i(j)$ successively so that
\begin{align*}
 \widehat\eps_j=\eps_{j,i(j)}
   <\min\{\eps_j^*,1/j,\widehat\eps_{j-1}/2\},\qquad
        \|u_{\widehat\eps_j,j}-w_j\|_{H^1}<1/j .
\end{align*}
Lemma~\ref{joint} gives $u_{\widehat\eps_j,j}\to C$ strongly in $H^1$.
Since $T_j$ is orthogonal and $T_j C=C$, we have
\begin{equation}\label{seqstrong}
 \|v_j-C\|_{H^1}=\|w_j-C\|_{H^1}
       \le j^{-1}+\|u_{\widehat\eps_j,j}-C\|_{H^1}\longrightarrow0 .
\end{equation}
In particular the conclusion is independent of the subsequences
chosen at the individual levels.

We next prove smooth convergence away from $\Sigma$. Put
$e_j=|dv_j|^2$. By \eqref{seqstrong}, we have $a_j\to A$ and $b_j\to B$
in $L^2$. On $\rho>0$ and $t\ne0$, respectively, we have
\begin{align*}
  (-\Delta+k^2/\rho^2)a_j=e_j a_j\ge0,\qquad
  -\Delta|b_j|=e_j |b_j|\ge0 .
\end{align*}
For $(f_j,f)=(a_j,A)$ or $(|b_j|,|B|)$ and $2U$ compactly
contained in the corresponding region, the weak Harnack inequality gives
\begin{align*}
 \liminf_j\inf_U f_j\ge\frac{c_U}{\mu(U)}\int_U f\dmu>0 .
\end{align*}
As in \eqref{chart}, near each point off $\Sigma$ choose a fixed
unit vector $\nu$ with $h_j=v_j\cdot\nu\ge\kappa>0$ for large $j$.
For $L_j=v_j/h_j$,
\begin{align*}
 \divg(h_j^2dL_j)=0,\qquad h_j^2=|L_j|^{-2},\qquad
 1\le |L_j|\le\kappa^{-1}.
\end{align*}
Interior H\"older and iterated Schauder estimates give
$\|v_j\|_{C^m(K)}\le C_{m,K}$ for each $K\Subset\Sph^n\setminus\Sigma$
and $m\ge0$. By \eqref{seqstrong}, we have
\begin{equation}\label{seqsmooth}
                    v_j\to C\quad\text{in }
              C^\infty_{\rm loc}(\Sph^n\setminus\Sigma).
\end{equation}

Let $N$ be an arbitrary positive integer. By the proof of
Lemma~\ref{annuli}, we may fix $N$ smooth radial functions
$\eta_i(r)=\phi(r/R_i)$ with disjoint closed supports in
$0<r<1/2$ and
\begin{equation}\label{fixednegative}
 Q_0(\eta_i)=\int\left(|d\eta_i|^2+
                    \left(\frac{q-1}{s^2}-e_C\right)\eta_i^2\right)\dmu
                    <0,\qquad 1\le i\le N .
\end{equation}
Keep these annuli fixed as $j\to\infty$. On the $i$th annulus
let $\Xi=(0,0,\xi)$ and set
\begin{align*}
 X_{j,i}=\eta_i\big(\Xi-(\Xi\cdot v_j)v_j\big)
            =\eta_i(\Xi-c_jv_j).
\end{align*}
Extension by zero gives smooth equivariant tangent fields.
Since $\Xi\cdot C=0$, \eqref{seqsmooth} gives
$X_{j,i}\to\eta_i\Xi$ smoothly on the fixed supports. Using
$\Xi\cdot d\Xi=0$ and $|d\Xi|^2=(q-1)/s^2$ yields
\begin{align*}
 \lim_{j\to\infty}Q_{v_j}(X_{j,i})
     =\int\big(|d(\eta_i\Xi)|^2-e_C\eta_i^2\big)\dmu
     =Q_0(\eta_i)<0 .
\end{align*}
The $N$ inequalities hold simultaneously for all sufficiently
large $j$. The mixed terms vanish by disjointness, so
$\ieq(v_j)\ge N$ for all such $j$. As $N$ was arbitrary,
$\ieq(v_j)\to\infty$.

In fact $c_j$ takes both signs for all sufficiently large $j$,
also in the dimensions and degrees not covered by
Proposition~\ref{sign}. Otherwise $c_j\ge0$ along a subsequence
since $c_j=1$ on $\Sigma$. On $r<1/2$, the equation
\begin{align*}
           \left(-\Delta+\frac{q-1}{s^2}-e_j\right)c_j=0
\end{align*}
and the strong maximum principle give $c_j>0$. For $q=1$, the
argument applies on each sheet, since each contains a point of
$\Sigma$. Apply \eqref{pic} with $h=c_j$ and the fixed test
$\eta_1$ from \eqref{fixednegative}. We obtain
\begin{align*}
 0\le\int\left(|d\eta_1|^2+
               \left(\frac{q-1}{s^2}-e_j\right)\eta_1^2\right)\dmu
      \longrightarrow Q_0(\eta_1)<0 ,
\end{align*}
a contradiction.

Choose $j_1$ so that $c_j$ takes both signs for every $j\ge j_1$.
Since $m_j<m$ and $m_j\to m$, we may choose $j_{\ell+1}>j_\ell$ with
$m_{j_{\ell+1}}>(m_{j_\ell}+m)/2$. Set $u_\ell=R_d v_{j_\ell}$.
The isometry $R_d$ fixes the last block and conjugates the weight $k$
action to the weight $d$ action. Thus
\begin{align*}
 \deg u_\ell=(\sgn d)k=d,\qquad
 \ieq(u_\ell)=\ieq(v_{j_\ell}),\qquad \D(u_\ell)=m_{j_\ell}.
\end{align*}
The two convergences follow from \eqref{seqstrong} and
\eqref{seqsmooth} since $R_d C=C_d$.
\end{proof}

\begin{proof}[{\pdfbookmark[2]{Proof of Theorem \ref*{alldeg}}{prf-alldeg}}Proof of Theorem~\ref{alldeg}]
Apply Theorem~\ref{main} for $n\ge3$ and $d\ne0$. For $d=0$ take
a constant map. For $d\ne0$ and $n=2$, use $Y_{|d|}$, composed with
a reflection if $d<0$. For $n=1$, take
\begin{align*}
 u(e^{i\theta})=e^{id\theta},\qquad
 u''+|u'|^2u=-d^2u+d^2u=0,\qquad \deg u=d.
\end{align*}
This completes the proof of Theorem \ref{alldeg}. \qedhere
\end{proof}

\begin{proof}[{\pdfbookmark[2]{Proof of Corollary \ref*{jac}}{prf-jac}}Proof of Corollary~\ref{jac}]
Write $u_\ell^*\omega_n=\mathcal J_\ell\omega_n$, so $\mathcal J_\ell$ is the signed
Jacobian and $\int \mathcal J_\ell\dmu=d$. For $g\in O(q)$, let
$S_g(x,y)=(x,gy)$. The identity $u_\ell S_g=S_g u_\ell$ holds
for both signs of $d$. Since $S_g^*\omega_n=(\det g)\omega_n$,
\begin{align*}
 (\mathcal J_\ell\circ S_g)(\det g)\omega_n
       =S_g^*u_\ell^*\omega_n
       =u_\ell^*S_g^*\omega_n=(\det g)\mathcal J_\ell\omega_n .
\end{align*}
Thus $\mathcal J_\ell\circ S_g=\mathcal J_\ell$, including for orientation-reversing
$S_g$. With Haar probability measure $dg$ on $O(q)$, put
\begin{align*}
 \bar\varphi=\int_\Sigma\varphi\dd\mu_\Sigma,\qquad
 \psi(x,y)=\int_{O(q)}\varphi(x,gy)\dd g-\bar\varphi .
\end{align*}
The group acts transitively on $\Sigma$, also when $q=1$.
Consequently $\psi=0$ on $\Sigma$ and
$\operatorname{Lip}(\psi)\le\operatorname{Lip}(\varphi)$. Averaging
with respect to the invariant volume measure gives
\begin{equation}\label{avgjac}
 \int_{\Sph^n}\varphi\,u_\ell^*\omega_n-d\bar\varphi
          =\int\psi \mathcal J_\ell\dmu,\qquad
 |\psi|\le\operatorname{Lip}(\varphi)\arcsin r .
\end{equation}
Indeed, the largest scalar product of $(x,y)$ with a point of
$\Sigma$ is $|y|=\sqrt{1-r^2}$.

We estimate the right side near $\Sigma$. All constants below
are independent of $\ell$. For $0<r<1/4$, combining \eqref{normal} with
Proposition~\ref{grad} gives $|du_\ell|\le K/r$, since $R_d$ is
an isometry and $U_q(r)$ in \eqref{normal} is bounded there.
There are $q-1$ mutually orthogonal unit vectors tangent to the
$\xi$-sphere. The differential in each of these directions has
length $|c_{j_\ell}|/s\le 1/s$. Complete them to an orthonormal
frame by three vectors normal to the orbit of $O(q)$. Hadamard's
inequality for the volume determinant now gives
\begin{align*}
        |\mathcal J_\ell|\le s^{-(q-1)}|du_\ell|^3\le K_1 r^{-3}.
\end{align*}
For $q=1$, there are only the three normal directions.
The factor $\arcsin r\le 2r$ in \eqref{avgjac} makes this bound
integrable against the radial measure in \eqref{sphere:metric}.
In particular, for $0<h<1/4$,
\begin{equation}\label{jacsmall}
 \sup_\ell\int_{r<h}|\psi \mathcal J_\ell|\dmu
   \le K_2\operatorname{Lip}(\varphi)\int_0^h r\,r^{-3}r^2\dd r
   =K_2\operatorname{Lip}(\varphi)h .
\end{equation}
On $r\ge h$ the convergence of Theorem~\ref{main} is smooth,
and $\operatorname{rank}dC_d\le2<n$. Thus $\mathcal J_\ell\to0$
uniformly there. Taking first $\ell\to\infty$ and then
$h\downarrow0$ in \eqref{avgjac} and \eqref{jacsmall} proves
\eqref{jaclimit}.
\end{proof}

\section{The energy gap and the equivariant Morse index}\label{sec:quant}

Write $N=n-1=q+1$, $m=2kN$ and $g_j=(m-m_j)/N$. We first
estimate $g_j$ uniformly in $n$. Put
\begin{equation}\label{threshold}
 \ell_k=\frac{\pi}{\sqrt{k(k+1)+1/2}},\qquad
 J_*(k)=2+\left\lceil\frac2{\ell_k}\log(2048\,k^{7/4})\right\rceil .
\end{equation}
The number $\ell_k$ gives a common interval length in a
one-dimensional Poincar\'e inequality. We shall later vary the
lengths to recover the exponent $L_*(k)$ of Theorem~\ref{uniformmain}.

The lower estimate for $m_j$ uses only one angular eigenfunction.
Let $\Phi_k$ be the positive $L^2$-normalized principal eigenfunction
of $\Delta_{\Sph^2}+e_Y$ with eigenvalue $\lambda_k$.
The Rayleigh principle gives a nonnegative eigenfunction.
Elliptic regularity and the strong maximum principle give smoothness
and strict positivity. Apply \eqref{pic} with $h=\Phi_k$,
$P=\lambda_k-e_Y$ and $g=0$ to see that the eigenspace is
one-dimensional. Thus $\Phi_k$ is invariant under rotations in
$\theta$ and reflection in the equator. We claim that
\begin{equation}\label{angbounds}
      2k\le\lambda_k,\qquad k^2<\lambda_k\le k(k+1).
\end{equation}
The constant test gives $2k$ by \eqref{angular}. For the second
lower bound, recall $A=\sin f$ and $B=\cos f$. The first
component of the harmonic map equation for $Y_k$ gives
\begin{align*}
 (\Delta_{\Sph^2}+e_Y)A=\frac{k^2}{\sin^2\alpha}A
                   \qquad(0<\alpha<\pi).
\end{align*}
Since $A=O(\sin^k\alpha)$ and $A'=O(\sin^{k-1}\alpha)$ at both
poles, $A\in H^1$ and the boundary term $\sin\alpha\,AA'$
vanishes there. Thus
\begin{align*}
 \lambda_k\int_{\Sph^2}A^2\dmu
 \ge\int_{\Sph^2}(e_YA^2-|dA|^2)\dmu
 =k^2\int_{\Sph^2}\frac{A^2}{\sin^2\alpha}\dmu
 >k^2\int_{\Sph^2}A^2\dmu .
\end{align*}

For the upper bound, the quotient
\begin{align*}
 H_k=\frac{A}{\sin^k\alpha}
    =\frac{2}{(1+\cos\alpha)^k+(1-\cos\alpha)^k}
\end{align*}
is smooth and strictly positive on the whole sphere.
Using $A'/A=kB/\sin\alpha$ and
$\Delta_{\Sph^2}\log\sin\alpha=-1$ off the poles gives
\begin{align*}
 \frac{(\Delta_{\Sph^2}+e_Y)H_k}{H_k}
 =k(k+1)-2k^2\frac{\cos\alpha\,(B-\cos\alpha)}{\sin^2\alpha}
 \le k(k+1).
\end{align*}
Indeed $f\le\alpha$ in the northern hemisphere and $f\ge\alpha$
in the southern one. The inequality extends across the poles by
smoothness. Integrate against $H_k\Phi_k$ and use self-adjointness
to obtain \eqref{angbounds}.

\begin{lemma}\label{anglemode}
For every axisymmetric $u\in H^1(\Sph^2)$ orthogonal to $\Phi_k$, one has
\begin{align*}
 \int_{\Sph^2}(|du|^2-e_Yu^2)\dmu\ge0 .
\end{align*}
\end{lemma}
\begin{proof}
For axisymmetric functions set
$Q(w)=\int_{\Sph^2}(|dw|^2-e_Yw^2)\dmu$. Since
$-\Delta B=e_YB$ and $B=\cos f$ has a strict sign on each hemisphere,
\eqref{pic} with $h=|B|$ and $H^1_0$ approximation give
\begin{align*}
 Q(w)\ge\int_{B\ne0} B^2|d(w/B)|^2\dmu\ge0
 \qquad\text{whenever }w(\pi/2)=0 .
\end{align*}
For $u\perp\Phi_k$, set $c=u(\pi/2)/\Phi_k(\pi/2)$. The equatorial
trace is scalar, and the eigenfunction equation gives
\begin{align*}
 0\le Q(u-c\Phi_k)=Q(u)-\lambda_k c^2\le Q(u) .\qedhere
\end{align*}
\end{proof}

Put $r=\sin\beta$, $s=\cos\beta$ and introduce the variable
\begin{align*}
 x_0=\log\tan(\beta/2)\in(-\infty,0),\quad
 r=\operatorname{sech} x_0,\quad s=-\tanh x_0,\quad
 d\beta=r\dd x_0,\quad w=rs^{q-1}.
\end{align*}
For $V=v\xi\in\V$, write $a_0(x_0)=\int_{\Sph^2}v(x_0,\omega)\Phi_k(\omega)\dmu(\omega)$
and $z_0=\sqrt w\,a_0$. At each interior point $x_0$ this is a
continuous linear functional of $V$, by the one-dimensional
$H^1$ trace inequality on compact subintervals. Indeed on each such interval $I$ both $r$
and $s$ are bounded below, so
$\|a_0\|_{H^1(I)}\le C_I\|V\|_{H^1(\Sph^n)}$ by
\eqref{density}. Write $v=a_0\Phi_k+v_\perp$. The orthogonality
$\int v_\perp\Phi_k\dmu(\omega)=0$ persists under weak
differentiation in $x_0$, and the angular cross term vanishes
by the eigenfunction equation. Since $v_\perp$ is axisymmetric,
Lemma~\ref{anglemode} gives, for $h=\operatorname{sech} b$ with $b<0$,
\begin{align*}
 \frac{Q_h(v)}{b_q}
 &=\int_b^0 w\int_{\Sph^2}\left(|\partial_{x_0}v|^2+
    |d_\omega v|^2+\left((q-1)\frac{r^2}{s^2}-e_Y\right)v^2\right)
                                     \dmu(\omega)\dd x_0\\
 &\ge\int_b^0 w\left(|a_0'|^2+
          \left((q-1)\frac{r^2}{s^2}-\lambda_k\right)a_0^2\right)\dd x_0 .
\end{align*}
Equality holds for $v=a_0\Phi_k$. If $z_0(b)=0$, completing the
square gives
\begin{equation}\label{scalarform}
 \frac{Q_h(v)}{b_q}\ge\int_b^0\left(|z_0'|^2+
           (P_q-\lambda_k)z_0^2\right)\dd x_0,\quad
 4P_q=1-(2q+1)r^2+(q^2-1)\frac{r^4}{s^2}.
\end{equation}
To justify the endpoint in this formula, put
$\gamma_q=w'/w=qs-(q-1)/s$. For a scalar $a$ with $a(b)=0$ vanishing
near zero, set $z=\sqrt w\,a$. Integration by parts gives
\begin{align*}
 \int_b^0 w\left(|a'|^2+(q-1)\frac{r^2}{s^2}a^2\right)\dd x_0
 &=\int_b^0\left(|z'-\gamma_q z/2|^2+(q-1)\frac{r^2}{s^2}z^2\right)\dd x_0\\
 &=\int_b^0(|z'|^2+P_q z^2)\dd x_0 ,
\end{align*}
where $P_q=\gamma_q'/2+\gamma_q^2/4+(q-1)r^2/s^2$. Here $s'=-r^2$,
so $\gamma_q'=-qr^2-(q-1)r^2/s^2$, giving \eqref{scalarform}.

Apply the cutoffs $\chi_\eta(s)$ of Lemma~\ref{axes} to $V$.
They commute with angular projection. The resulting coefficients
$a_\eta=\chi_\eta a_0$ preserve the zero at $b$ and converge to
$a_0$ in the norm with square
\begin{align*}
 \int_b^0 w\left(|a'|^2+\left(1+(q-1)\frac{r^2}{s^2}\right)a^2\right)\dd x_0 .
\end{align*}
Indeed the derivative and potential terms are bounded by the
corresponding terms for the field, and $r\ge h$ controls the
$L^2$ term. Since $P_q$ is bounded below, the identity applied to
differences implies that $\sqrt w\,a_\eta$ is Cauchy in
$H^1_0(b,0)$ and in $L^2((P_q)_+\dd x_0)$. The limit is $z_0$,
so $z_0(0)=0$ and the identity passes to the limit. When $q=1$
the cutoff convergence uses the odd trace across $y=0$.
For $q\ge2$, no unweighted boundary value of $v$ is needed.

\begin{proposition}\label{expbound}
For every $j\ge3$,
\begin{equation}\label{gupper}
 \frac{e^{-4j}}{12\sqrt\pi}\le g_j
      \le16 k^{3/2}e^{-\ell_k(j-2)}.
\end{equation}
\end{proposition}
\begin{proof}
Completing the square in \eqref{scalarform} gives
\begin{align*}
 4P_q+2=\frac{(q+2)(qr^2-1)^2+2(q-1)}{q s^2}
             \ge (qr^2-1)^2 .
\end{align*}
In particular $P_q\ge-1/2$. Set $r_c=\min\{1,\sqrt{5k/q}\}$
and choose $b_c\le0$ with $\operatorname{sech} b_c=r_c$.
If $b_c<0$, then $qr^2-1\ge5k-1\ge4k$ on $[b_c,0)$.
Thus, using \eqref{angbounds}, we get $P_q\ge4k^2-1/2\ge\lambda_k$.

Set $L=\ell_k$, $b_i=b_c-iL$ for $0\le i\le j-2$ and
$h=\operatorname{sech}b_{j-2}$. In \eqref{sectionbound}, let us use
\begin{align*}
 \mathcal P V=(z_0(b_0),\ldots,z_0(b_{j-2}))\in\R^{j-1},
\end{align*}
with the first entry set to zero if $b_c=0$. For $\mathcal P V=0$,
the cutoff argument after \eqref{scalarform} gives $z_0(0)=0$.
On each $(b_{i+1},b_i)$, Poincar\'e's inequality gives
\begin{align*}
 \int |z_0'|^2\dd x_0\ge\frac{\pi^2}{L^2}\int z_0^2\dd x_0,
 \qquad \frac{\pi^2}{L^2}=k(k+1)+\tfrac12\ge\lambda_k-P_q .
\end{align*}
Hence $Q_h(v)\ge0$ for $h=\operatorname{sech}(b_c-(j-2)L)$.
Equations \eqref{sectionbound} and \eqref{trunclower} now yield
\begin{equation}\label{tail}
 m-m_j\le\int_{r\le h} e_C\dmu
 \le2k b_q\arcsin h\le4k b_q h,\qquad
 h\le2r_c e^{-(j-2)L}.
\end{equation}
Here $(1-r^2)^{(q-2)/2}\le(1-r^2)^{-1/2}$, also for $q=1$.
For the last bound, use $\cosh(b_c-t)\ge\cosh(b_c)e^t/2$ for $t\ge0$.

Finally \eqref{sphere:metric} gives
\begin{align*}
 \frac{\sqrt q}{\sqrt\pi}\le
 \frac{b_q}{N}=\frac2{\sqrt\pi}
        \frac{\Gamma((q+1)/2)}{\Gamma(q/2)}
 \le\sqrt{\frac{2q}{\pi}} .
\end{align*}
Indeed, Cauchy--Schwarz for the gamma integral at $t$ and $t+1/2$
gives
\begin{align*}
 \frac{t}{\sqrt{t+1/2}}\le\frac{\Gamma(t+1/2)}{\Gamma(t)}
 \le\sqrt t, \qquad t>0.
\end{align*}
Taking $t=q/2$ and using \eqref{gap} and \eqref{tail}, we get
\begin{align*}
 \frac{e^{-4j}}{12\sqrt\pi}\le\frac{b_qr_*}{4N}e^{-4j}
 \le g_j\le\frac{8kb_qr_c}{N}e^{-(j-2)L}
 \le8\sqrt{10/\pi}\, k^{3/2} e^{-(j-2)L},
\end{align*}
which implies \eqref{gupper}.
\end{proof}

For fixed $j\ge3$, take any sequence $\eps_i\downarrow0$
and critical points $u_i=u_{\eps_i,j}$ as in \eqref{choose}.
By \eqref{basic}, we obtain, after passing to a subsequence,
\begin{equation}\label{weakquant}
 u_i\rightharpoonup u\ \text{in }H^1,\quad
 u_i\to u\ \text{in }L^2\text{ and a.e.},\quad
 |u|=1,\quad \D(u)\le m_j.
\end{equation}
A domain variation gives a bound for the last component without
any nonvanishing assumption on the first two components.
Write $u_i=(a_i e^{ik\theta},b_i,c_i\xi)$, $u=(ae^{ik\theta},b,c\xi)$.
Put $\vartheta_i=\eps_i^{-2}(1-|u_i|^2)$ and
$\B_i=\B_{\vartheta_i}$. For every smooth invariant $\psi$, by \eqref{weighted}
and \eqref{deficit} we have
\begin{equation}\label{formtest}
 0\le \B_i(\psi C)=
 \int\big(|d\psi|^2+(e_C-\vartheta_i)\psi^2\big)\dmu,\qquad
 0\le\B_i(C)\le m-l_{\eps_i,j}.
\end{equation}

For this variation, write $r=\sin\beta$ and $s=\cos\beta$, $0<\beta<\pi/2$.
Write $e_i=|du_i|^2=e_{\beta,i}+e_{\omega,i}+e_{\xi,i}$, where
\begin{align*}
 e_{\beta,i}=|\partial_\beta u_i|^2,\quad
 e_{\omega,i}=r^{-2}|d_\omega u_i|^2,\quad
 e_{\xi,i}=s^{-2}|d_\xi u_i|^2=(q-1)c_i^2/s^2.
\end{align*}
For $q=1$, the last term is zero. Put
\begin{align*}
 X=\nabla(r^2/2),\quad D_X=\divg X=3-(N+2)r^2,\quad
 f_0=1-Nr^2,\quad
 T_i=\int\left(r^2 e_{\beta,i}+e_{\xi,i}\right)\dmu .
\end{align*}
In particular, $f_0$ is invariant, and $\int f_0 e_C\dmu=0$
by \eqref{angular} and $\int r^{-2}\dmu=N$. The factor $f_0$ occurs
when the angular energy $e_{\omega,i}$ is eliminated from the
domain variation along $X$.

\begin{lemma}\label{stress}
Writing $\sigma_i=|u_i|^2$, we have
\begin{align}
 &2T_i+\frac{\eps_i^2}{2}\int
           \big(1+(q-1)r^2\big)\vartheta_i^2\dmu
 =\int f_0(e_C-\vartheta_i)\dmu+\mathcal R_i,\label{stressid}\\
 &\mathcal R_i
 =N\int D_X(\sigma_i-1)\dmu
      -\eps_i\int Z\cdot\big(f_0 u_i+2du_i(X)\big)\dmu .
                                                    \label{remainder}
\end{align}
In particular, $\mathcal R_i\to0$ for fixed $q,k,j$.
\end{lemma}
\begin{proof}
For $X=rs\,\partial_\beta$, the identity
$\nabla^2(r^2/2)=\sum_{a=1}^3 dx_a\otimes dx_a-r^2g_{\Sph^n}$
gives, in the $\beta,\omega,\xi$ directions,
\begin{align*}
 \nabla X=\operatorname{diag}(1-2r^2,(1-r^2)I_2,-r^2I_{q-1}).
\end{align*}
Test \eqref{gleq} with $2du_i(X)$. In a geodesic orthonormal frame
$(E_\alpha)$,
\begin{align*}
 2\,du_i\cdot d(du_i(X))
 &=X(e_i)+2\sum_\alpha
  \langle du_i(E_\alpha),du_i(\nabla_{E_\alpha}X)\rangle .
\end{align*}
Integrate $X(e_i)$ by parts and use the three eigenvalues.
The coefficients of $e_{\beta,i},e_{\omega,i},e_{\xi,i}$ in
the integral are, respectively,
\begin{align*}
 2(1-2r^2)-D_X=-f_0-2r^2,\quad
 2(1-r^2)-D_X=-f_0,\quad -2r^2-D_X=-f_0-2.
\end{align*}
Thus the left side of the tested equation is
$-\int f_0 e_i\dmu-2T_i$. On the right we have
\begin{align*}
 2\int \vartheta_i u_i\cdot du_i(X)\dmu
 =\int\vartheta_i X(\sigma_i)\dmu
 =-\frac{\eps_i^2}{2}\int X(\vartheta_i^2)\dmu
 =\frac{\eps_i^2}{2}\int D_X\vartheta_i^2\dmu .
\end{align*}
Thus
\begin{equation}\label{balanceeq}
 0=2T_i+\int f_0 e_i\dmu+
   \frac{\eps_i^2}{2}\int D_X\vartheta_i^2\dmu
                   +2\eps_i\int Z\cdot du_i(X)\dmu .
\end{equation}
The scalar equation is
\begin{align*}
 e_i=\tfrac12\Delta\sigma_i+\vartheta_i-\eps_i^2\vartheta_i^2
                       +\eps_i Z\cdot u_i .
\end{align*}
Since $\Delta f_0=-2ND_X$ and $\int D_X\dmu=0$,
\begin{align*}
 \frac12\int f_0\Delta\sigma_i\dmu=-N\int D_X(\sigma_i-1)\dmu .
\end{align*}
Substituting this into \eqref{balanceeq}, together with
$D_X-2f_0=1+(q-1)r^2$ and $\int f_0 e_C\dmu=0$, gives \eqref{stressid}.
By \eqref{remainder}, \eqref{basic}, \eqref{rangeeq} and $|X|\le1/2$,
\begin{align*}
 &\|\sigma_i-1\|_2\le(1+\sqrt2)\|\,|u_i|-1\|_2=O(\eps_i),\\
 &|\mathcal R_i|\le N\|D_X\|_2\|\sigma_i-1\|_2
  +\eps_i(\|f_0\|_2\|u_i\|_2+\|du_i\|_2)=O_{q,k,j}(\eps_i).
 \qedhere
\end{align*}
\end{proof}

\begin{proposition}\label{vcontrol}
Every limit in \eqref{weakquant} satisfies
\begin{equation}\label{lastbound}
 \int c^2\dmu\le 2\sqrt{g_j}
       \le 8 k^{3/4}e^{-\ell_k(j-2)/2}.
\end{equation}
\end{proposition}
\begin{proof}
For $\gamma>0$, take $\psi=(1+\gamma Nr^2)^{1/2}$ in
\eqref{formtest}. Since $\psi^2=1+\gamma-\gamma f_0$,
\begin{align*}
 \gamma\int f_0(e_C-\vartheta_i)\dmu
 \le (1+\gamma)\B_i(C)+\int |d\psi|^2\dmu .
\end{align*}
Using $|dr|^2=1-r^2$ and $\int r^2\dmu=3/(N+2)$, we obtain
\begin{align*}
 \int |d\psi|^2\dmu
 =\gamma^2N^2\int\frac{r^2(1-r^2)}{1+\gamma Nr^2}\dmu
 \le 3\gamma^2N .
\end{align*}
Omitting the nonnegative term involving $\vartheta_i^2$ in
Lemma~\ref{stress}, we can now estimate the right side of
\eqref{stressid}. By \eqref{formtest} and the convergence of $l_{\eps,j}$ to $m_j$,
we obtain
\begin{align*}
 2\limsup_i T_i/N\le (1+\gamma^{-1})g_j+3\gamma .
\end{align*}
Since $g_j>0$ by \eqref{gap}, the choice $\gamma=\sqrt{g_j/3}$
gives $\limsup_i T_i/N\le\sqrt{3g_j}+g_j/2$.

To recover $c_i$ from $T_i$, write $w_0=r^2s^{q-1}$ and use
$r=\sin\beta$, $s=\cos\beta$. For $v=c_i(\beta,\omega)$,
one has
\begin{equation}\label{radialsquare}
 \int_0^{\pi/2}\!\! w_0\left(r^2 v_\beta^2+
           \frac{q-1}{s^2}v^2-Nv^2\right)\dd\beta
  =\int_0^{\pi/2}\!\! w_0\left(rv_\beta+\frac v s\right)^2\dd\beta .
\end{equation}
Indeed, $v=O_i(s)$ at $s=0$ by smooth equivariance, also for $q=1$
by oddness. Thus
\begin{align*}
 [r^3s^{q-2}v^2]_0^{\pi/2}=0,\qquad
 \frac1{s^2}-\frac1{w_0}\left(\frac{w_0r}{s}\right)'
 =\frac1{s^2}-3+(q-2)\frac{r^2}{s^2}
 =\frac{q-1}{s^2}-N .
\end{align*}
Integrating \eqref{radialsquare} in the angles gives
\begin{align*}
 N\int c_i^2\dmu
 &\le\int\left(r^2|\partial_\beta c_i|^2+\frac{q-1}{s^2}c_i^2\right)\dmu\le T_i,\\
 \int c^2\dmu
 &\le\min\{1,\sqrt{3g_j}+g_j/2\}\le2\sqrt{g_j}.
\end{align*}
The last inequality follows by splitting at $g_j=1/4$.
Now using \eqref{gupper} conclude immediately.
\end{proof}

\begin{lemma}\label{twoblocks}
Let $u=(ae^{ik\theta},b,c\xi)$ be any unit $H^1$ field in
the equivariant space with $\D(u)\le 2kN$. Then
\begin{equation}\label{blockpair}
  \int(a^2+c^2)\dmu\ge\frac1{48k},\qquad
  \int(b^2+c^2)\dmu\ge\frac1{192}.
\end{equation}
\end{lemma}
\begin{proof}
Put $I=\int(1-b^2)\dmu$. Since $b$ has zero trace on $t=0$,
$\sgn(t)b^2$ belongs to $H^1$. Testing $-\Delta t=nt$ with
this function and using $|db|\le\sqrt{1-b^2}\,|du|$ gives
\begin{align*}
 n\int |t|b^2\dmu
   =2\int \sgn(t)b\,\langle dt,db\rangle\dmu
   \le 2\sqrt{\D(u)I}.
\end{align*}
The bound for $db$ follows by projecting the coordinate vector
onto $u^\perp$. By the Cauchy--Schwarz inequality, we have
\begin{align*}
 n\int |t|\dmu\le(n\|t\|_2+2\sqrt{2kN})\sqrt I
             \le4\sqrt{nkI}.
\end{align*}
Since $t^2$ has the beta law with parameters $1/2,n/2$, we have
$\int t^2\dmu=1/(n+1)$ and $\int t^4\dmu=3/((n+1)(n+3))$.
By H\"older's inequality, we have
\begin{align*}
 \int|t|\dmu\ge\frac{(\int t^2\dmu)^{3/2}}{(\int t^4\dmu)^{1/2}}
 =\frac{\sqrt{n+3}}{\sqrt3(n+1)}\ge\frac1{\sqrt{3n}}.
\end{align*}
Thus $I\ge1/(48k)$, as required.

The random variable $\rho^2$ has the beta law with parameters
$1,N/2$ by the polar splitting into two and $N$ coordinates.
Equivalently $v=N\rho^2/2$ has density
$(1-2v/N)^{N/2-1}$ on $(0,N/2)$. On $0<v<1$ this is at least
$(1-2v/N)^{N/2}\ge1-v$, since $N\ge2$. For $0<\tau<1$, put
$H_\tau(v)=1/\max\{\tau,v\}$. Since $a^2=1-b^2-c^2$, by
\eqref{density} we obtain
\begin{align*}
 &\frac4k\ge\frac{2\D(u)}{Nk^2}\ge\int\frac{a^2}{v}\dmu
       \ge\int H_\tau(v)\dmu-\frac1\tau\int(b^2+c^2)\dmu ,\\
 &\int H_\tau(v)\dmu
 \ge\frac1\tau\int_0^\tau(1-v)\dd v+
      \int_\tau^1\frac{1-v}{v}\dd v
  =\log(1/\tau)+\tau/2 .
\end{align*}
Taking $\tau=1/128$ and using $\log2>2/3$ by strict convexity
of $x\mapsto1/x$ on $[1,2]$, we obtain
\begin{align*}
 \int(b^2+c^2)\dmu\ge
 \tau\big(7\log2+\tau/2-4/k\big)>\tfrac23\tau=\frac1{192}.
\end{align*}
\end{proof}

The next estimate relates the index to the energy gap for a
single harmonic map. We write $L_*=L_*(k)$, and all implicit
constants depend only on $n$ and $k$.

\begin{proposition}\label{sharp}
Suppose that $u=(ae^{ik\theta},b,c\xi)$ is a smooth harmonic map
of the form \eqref{ansatz}, with $a>0$ on $\rho>0$ and $tb>0$ on
$t\ne0$. If $g=2k-\D(u)/N>0$ and $\int c^2\dmu\le2\sqrt g$, then
\begin{align*}
             \log(1/g)\le L_*\,\ieq(u)+C_{n,k}.
\end{align*}
\end{proposition}
\begin{proof}
Write $e=|du|^2$. For ambient fields $D,E$, put
\begin{align*}
 \B^u(D,E)=\int(dD\cdot dE-eD\cdot E)\dmu,\qquad
 \B^u(D)=\B^u(D,D).
\end{align*}
On tangent fields, $\B^u$ agrees with $Q_u$. We use $\lesssim$ for
inequalities up to a constant depending only on $n$ and $k$.

The equations
$(-\Delta+k^2/\rho^2-e)a=0$ and $(-\Delta-e)b=0$ have positive
solutions $a$ on $\rho>0$ and $b$ on $t>0$, respectively.
As in Lemma~\ref{ref}, by \eqref{pic} and reflection we have
$\B^u\ge0$ on $\A$. Here $e$ is
bounded for each fixed map. Taking the reference field $C$ as
test, we obtain
\begin{equation}\label{logcontrol}
 \int\left(A^2\left|d\log\frac{a}{A}\right|^2+
           B^2\left|d\log\frac{b}{B}\right|^2\right)\dmu
 \le\B^u(C)=m-\D(u)=Ng .
\end{equation}
The logarithms are taken off the corresponding axes. On $t<0$,
one uses $-b$ and $-B$. To justify the inequality, cut off each
component of $C$ near the corresponding axis as in Lemma~\ref{axes}. The left
side of \eqref{pic} converges by $H^1$ convergence and boundedness
of $e$. Fatou's lemma applies to the squares on the right, since
$a^2|d(A/a)|^2=A^2|d\log(a/A)|^2$, and likewise for $b$.
The bound $Ng$ involves no estimate of $\|e\|_\infty$.

Write $\av{\cdot}$ for the angular mean on $\Sph^2$ as before.
We claim that
\begin{equation}\label{slicecontrol}
             \av{c(r,\cdot)^2}\lesssim (g/r)^{1/(4k)}
                   \qquad (g\le r\le1/4).
\end{equation}
By the bound on $\int c^2\dmu$ and \eqref{sphere:metric}, we can choose $r'\in[1/3,1/2]$ with
$\av{c(r',\cdot)^2}\lesssim\sqrt g$. For either pair
$(\psi,\psi_0)=(a,A)$ or $(b,B)$, put $\chi=\log(\psi/\psi_0)$.
By \eqref{sphere:metric}, we obtain from the radial part of
\eqref{logcontrol} that
\begin{align*}
 b_q\int_0^{1/2}\varrho^2(1-\varrho^2)^{q/2}
    \av{\psi_0^2|\partial_\varrho \chi|^2}\dd\varrho\le Ng.
\end{align*}
Since $\psi_0$ is independent of the radius, Cauchy--Schwarz inequality gives
\begin{align*}
 \av{\psi_0^2|\chi(r,\cdot)-\chi(r',\cdot)|^2}
 &\le\int_r^{r'}\frac{\dd\varrho}{\varrho^2}
        \int_r^{r'}\varrho^2\av{\psi_0^2|\partial_\varrho\chi|^2}\dd\varrho
 \lesssim g/r .
\end{align*}
For $0<\tau\le1$, restrict first to
$\Omega_\tau=\{\min(A,|B|)\ge\tau\}$. Since
$|x^2-y^2|\le2|\log x-\log y|$ for $0<x,y\le1$, the identity
$c^2=1-a^2-b^2$ and the Cauchy--Schwarz inequality applied to $a$ and $|b|$ give
\begin{align*}
 \int_{\Omega_\tau}|c(r,\omega)^2-c(r',\omega)^2|\dmu(\omega)
                         \lesssim\tau^{-1}\sqrt{g/r}.
\end{align*}
Since $A=H_k\sin^k\alpha$ with $\min H_k>0$ and $|B|\ge|\cos\alpha|$,
\begin{align*}
 \mu(\Sph^2\setminus\Omega_\tau)
 &\le\mu\{\sin\alpha<(\tau/\min H_k)^{1/k}\}+\mu\{|\cos\alpha|<\tau\}\\
 &\lesssim\tau^{2/k}+\tau\lesssim\tau^{1/k},\\
 \av{c(r,\cdot)^2}&\lesssim\sqrt g+\tau^{-1}\sqrt{g/r}+\tau^{1/k}.
\end{align*}
Taking $\tau=(g/r)^{1/4}$ gives \eqref{slicecontrol}.

We now construct a negative direction on each of a sequence of
annuli. Suppose
\begin{align*}
 L_*\le L\le L_*+1,\qquad g\le R,\qquad R e^L\le1/4.
\end{align*}
On $R<r<R e^L$ set $\zeta=\log(r/R)$ and
\begin{align*}
 z_L(\zeta)=\sqrt{2/L}\sin(\pi\zeta/L),\qquad
 v=(R/r)^{1/2}z_L(\zeta)\Phi_k(\omega).
\end{align*}
Put $\Xi=(0,0,\xi)$, $Y_0=v\Xi$ and $X=v(\Xi-cu)$.
By zero extension and the symmetries of $\Phi_k$, both fields
are equivariant and in $H^1$, with $X\cdot u=0$. For $q=1$, use
$\xi=\sgn y$ on the two sheets. On $A_R=\{R<r<Re^L\}$,
\eqref{sphere:metric} and Proposition~\ref{grad} give
\begin{align*}
 \mu(A_R)\lesssim R^3,\qquad |v|+R|dv|+R^2e\lesssim1 .
\end{align*}
Since $v^2C\in\A$, Cauchy--Schwarz for $\B^u$ on $\A$ gives
\begin{align*}
 \left|\int(e_C-e)v^2\dmu\right|
 &=|\B^u(C,v^2 C)|
 \le (Ng)^{1/2}\B^u(v^2 C)^{1/2}\lesssim\sqrt{gR}.
\end{align*}
Indeed $v^2$ is invariant, $v^2 C\in\A$, and
$\B^u(v^2 C)\le\int(|d(v^2)|^2+v^4 e_C)\dmu\lesssim R$.
Since $|\Xi|=1$ and $|d\Xi|^2=(q-1)/(1-r^2)$,
\begin{equation}\label{conecomparison}
             \B^u(Y_0)=Q_0(v)+O(\sqrt{gR}),
\end{equation}
where $Q_0$ is defined in \eqref{radtest}.

For the projection error, use
$(-\Delta+(q-1)/(1-r^2))c=ec$ with test $v^2 c$. Absorbing
the mixed term yields
\begin{align*}
 \int v^2|dc|^2\dmu\le
         2\int e v^2c^2\dmu+4\int c^2|dv|^2\dmu .
\end{align*}
Put $\sigma=1/(8k)$ and
$\|D\|_R^2=\int(|dD|^2+R^{-2}|D|^2)\dmu$.
The product rule, the bound for $dc$ above and integration of
\eqref{slicecontrol} with the radial density yield
\begin{align*}
 \|X-Y_0\|_R^2=\|vcu\|_R^2
 \lesssim R^{-2}\int_{R<r<R e^L}c^2\dmu
 \lesssim R(g/R)^{2\sigma},\qquad
 \|Y_0\|_R^2\lesssim R .
\end{align*}
For fields supported here, $|\B^u(D,E)|\lesssim\|D\|_R\|E\|_R$.
Apply this to $\B^u(X-Y_0,X+Y_0)$ and use
$\sqrt{gR}=R(g/R)^{1/2}\le R(g/R)^\sigma$ in
\eqref{conecomparison} to get
\begin{align*}
             Q_u(X)=Q_0(v)+O\big(R(g/R)^\sigma\big).
\end{align*}

Finally, replacing $(1-r^2)^{q/2}$ and $(1-r^2)^{(q-2)/2}$ by
one in the radial and angular integrals in $Q_0(v)$ costs
$O(R^3)$, since their errors are $O(R^2)$ and the integrals
of $|dv|^2+e_Cv^2$ are $O(R)$. The term containing $q-1$ is
also $O(R^3)$. The angular eigenfunction equation and
$dr=r\,d\zeta$ give
\begin{align*}
 \frac{Q_0(v)}{b_qR}
 &=\int_0^L\left(\left|z_L'-\tfrac12 z_L\right|^2
                    -\lambda_k z_L^2\right)\dd\zeta+O(R^2)\\
 &=\frac{\pi^2}{L^2}+\frac14-\lambda_k+O(R^2).
\end{align*}
The integral of the cross term vanishes since $z_L(0)=z_L(L)=0$. Since
$\pi^2/L_*^2=\lambda_k-1/4$, the mean value theorem yields
constants $c_0=2\pi^2/(L_*+1)^3$ and $C_0>0$ such that
\begin{equation}\label{moving}
 \frac{Q_u(X)}{b_qR}
 \le -c_0(L-L_*)+C_0\big(R^2+(g/R)^\sigma\big).
\end{equation}

Fix $D>C_0/c_0$ and then choose $\kappa>1$ and $0<r_\circ<1$ so
that $D(r_\circ^2+\kappa^{-\sigma})\le1$ and
$r_\circ e^{L_*+1}<1/4$. We may assume $g<r_\circ/\kappa$, since otherwise the conclusion follows by increasing $C_{n,k}$. Thus
$R_0=\kappa g<r_\circ$. Starting at $R_0$, set
\begin{align*}
 L_i=L_*+D\big(R_i^2+(g/R_i)^\sigma\big),\qquad
 R_{i+1}=R_i e^{L_i}
\end{align*}
as long as $R_i\le r_\circ$. Let $M=\min\{i:R_i>r_\circ\}$.
For $0\le i<M$, denote by $X_i$ the field above for $(R_i,L_i)$.
Since $L_i\le L_*+1$, \eqref{moving} gives
\begin{align*}
 \frac{Q_u(X_i)}{b_qR_i}\le
 -(c_0D-C_0)\big(R_i^2+(g/R_i)^\sigma\big)<0 .
\end{align*}
Approximate the radial factors in $H^1_0$ by smooth compactly
supported functions. The tangent fields remain equivariant and
negative, with disjoint supports. Hence $M\le\ieq(u)$.

Since $R_{i+1}/R_i\ge e^{L_*}$, summing from the outer and
inner ends, respectively, gives
\begin{align*}
  \sum_{i<M}R_i^2\le\frac{r_\circ^2}{1-e^{-2L_*}},\qquad
  \sum_{i<M}(g/R_i)^\sigma\le
               \frac{\kappa^{-\sigma}}{1-e^{-\sigma L_*}} .
\end{align*}
Consequently,
\begin{align*}
 \log\frac{r_\circ}{\kappa g}<\sum_{i<M}L_i=ML_*+O_{n,k}(1).
\end{align*}
Since $M\le\ieq(u)$ and $r_\circ,\kappa$ depend only on $n,k$,
we obtain the asserted estimate.
\end{proof}

\begin{proof}[{\pdfbookmark[2]{Proof of Theorem \ref*{uniformmain}}{prf-quant}}Proof of Theorem~\ref{uniformmain}]
Let $j\ge J_*(k)$ and take a weak limit in \eqref{weakquant}.
By \eqref{threshold}, we have
\begin{align*}
 8k^{3/4}e^{-\ell_k(j-2)/2}\le \frac1{256k}.
\end{align*}
Since $\D(u)\le m_j<2kN$, Lemma~\ref{twoblocks} applies to $u$.
Combining \eqref{lastbound} with \eqref{blockpair}, we obtain
\begin{align*}
 \int c^2\dmu\le\frac1{256k},\quad
 \min\left\{\int a^2\dmu,\int b^2\dmu\right\}
           \ge\frac1{192k}-\frac1{256k}=\frac1{768k}.
\end{align*}
In Proposition~\ref{fixedprop}, $j\ge j_0$ was used only for
$\|a\|_2\|b\|_2>0$, now verified. Also $c\equiv0$ would imply
$m\le\D(u)\le m_j<m$ by Lemma~\ref{ref}. Thus the proof of
Proposition~\ref{fixedprop} gives \eqref{strong} and \eqref{index}.
By Proposition~\ref{removal} and \eqref{fullbound}, after choosing
the last sign we obtain a smooth harmonic $v_j$ with
\begin{align*}
 \deg v_j=k,\qquad \D(v_j)=m_j,\qquad \ieq(v_j)\le j-1.
\end{align*}
For $v_{j,d}=R_d v_j$, conjugacy of the target actions gives
\begin{align*}
 \deg v_{j,d}=d,\qquad \D(v_{j,d})=m_j,\qquad
 \ieq(v_{j,d})=\ieq(v_j).
\end{align*}
By Proposition~\ref{vcontrol}, the last amplitude still satisfies
\eqref{lastbound}. Thus Proposition~\ref{sharp} gives
\begin{equation}\label{idxgap}
 \log(1/g_j)\le L_*(k)\,\ieq(v_{j,d})+C_{n,k}.
\end{equation}

To estimate $g_j$ from above, put $L_*=L_*(k)$. In the logarithmic
coordinate $x_0$, \eqref{scalarform}
and $\operatorname{sech} x_0\le2e^{x_0}$ give
\begin{align*}
 P_q(x_0)\ge\tfrac14-(2q+1)e^{2x_0}, \quad x_0<0.
\end{align*}
Recall from Proposition~\ref{expbound} that $b_c\le0$ satisfies
$\operatorname{sech}b_c=\min\{1,\sqrt{5k/q}\}$. Starting at $b_0=b_c$, define
\begin{align*}
 d_i=\frac{\pi}{\sqrt{\lambda_k-1/4+(2q+1)e^{2b_i}}},
 \qquad b_{i+1}=b_i-d_i\quad (i\ge0).
\end{align*}
Since $0<d_0\le d_i\le L_*$ and $b_i\le b_0-id_0$, it follows that
\begin{align*}
 0\le L_*-d_i\le C_1e^{2b_i},\qquad
 \sum_{i\ge0}(L_*-d_i)\le\frac{C_1e^{2b_0}}{1-e^{-2d_0}}.
\end{align*}
Impose $z_0(b_i)=0$ for $0\le i\le j-2$ as in
Proposition~\ref{expbound}. On $I_i=(b_{i+1},b_i)$ for $0\le i<j-2$,
\begin{align*}
 \int_{I_i}|z_0'|^2\dd x_0\ge\frac{\pi^2}{d_i^2}\int_{I_i}z_0^2\dd x_0
 \ge\int_{I_i}(\lambda_k-P_q)z_0^2\dd x_0 .
\end{align*}
Since $P_q\ge\lambda_k$ on $(b_c,0)$, \eqref{scalarform} gives
$Q_h(v)\ge0$ for $h=\operatorname{sech}b_{j-2}$. Now
$b_{j-2}=b_0-(j-2)L_*+O_{n,k}(1)$, so \eqref{tail},
\eqref{sectionbound} and \eqref{trunclower} yield
\begin{equation}\label{sharptail}
 g_j\le\frac{4kb_q}{N}\operatorname{sech} b_{j-2}
      \le C_2 e^{-jL_*}.
\end{equation}
Combining \eqref{idxgap} and \eqref{sharptail}, we deduce
\begin{align*}
 jL_*-O_{n,k}(1)\le\log(1/g_j)
 \le L_*\,\ieq(v_{j,d})+O_{n,k}(1)\le(j-1)L_*+O_{n,k}(1).
\end{align*}
This proves the two asymptotic estimates. Finally, by
\eqref{angbounds}, we have $\lambda_1=2$ and $\lambda_k/k^2\to1$,
which imply the assertions about $L_*(k)$.
\end{proof}

\section{Loss of degree at fixed Morse index}\label{sec:pert}

For $n\ge3$ and $\eps>0$, recall that
\begin{align*}
 p=2n,\qquad \delta=\eps^{1/(p-2)},\qquad
 D_a(u)=\int_{\Sph^n}|du|^a\dmu,\qquad \Et=D_2+\eps D_p .
\end{align*}
Set $\mathcal M=W^{1,p}(\Sph^n,\Sph^n)$. For $d\in\Z$ and $v\in\mathcal M$, put
\begin{align*}
 \mathcal M_d=\{u\in\mathcal M:\deg u=d\},\qquad
 T_v\mathcal M=\{X\in W^{1,p}(\Sph^n,\R^{n+1}):X\cdot v=0\}.
\end{align*}
For fixed $\eps$, the sublevels of $\Et$ are bounded in $W^{1,p}$.
Since $W^{1,p}\Subset C^0$ and the degree is locally constant in
$C^0$, the direct method gives a minimum on each $\mathcal M_d$.

\begin{proposition}\label{p:bottom}
For $d\ne0$, one has
\begin{align*}
 \min_{u\in\mathcal M_d}\Et(u)\asymp \delta^{n-2}.
\end{align*}
For every sequence $\eps_i\downarrow0$, the corresponding minimizers
have a subsequence converging strongly in $H^1$ to a constant.
\end{proposition}
\begin{proof}
Fix $x_0,y_0\in\Sph^n$. In oriented normal coordinates, take a smooth
$\psi_d\colon\overline B_1(0)\to\Sph^n$ of degree $d$
after collapsing $\partial B_1$, equal to $y_0$ near $\partial B_1$.
One may use $|d|$ disjoint disks of degree $\sgn d$. Set
\begin{align*}
 w_\delta(x)=
 \begin{cases}
 \psi_d(\delta^{-1}\exp_{x_0}^{-1}x),&x\in B_\delta(x_0),\\
 y_0,&x\notin B_\delta(x_0).
 \end{cases}
\end{align*}
Then $\deg w_\delta=d$ and
\begin{align*}
 D_a(w_\delta)\le C_a\delta^{n-a}\quad(a=2,p),\qquad
 \Et(w_\delta)\le C(\delta^{n-2}+\eps\delta^{n-p})=2C\delta^{n-2}.
\end{align*}
For $u\in\mathcal M_d$, smooth approximation followed by radial
projection preserves the degree by uniform convergence. The determinant
bound and H\"older's inequality give
\begin{equation}\label{p:int}
 n^{n/2}|d|\le D_n(u)\le D_2(u)^{n/(2n-2)}D_p(u)^{(n-2)/(2n-2)}
 \le \eps^{-(n-2)/(2n-2)}\Et(u).
\end{equation}
For a minimizer $u_\eps$, put $\bar u_\eps=\int u_\eps\dmu$. Then
\begin{align*}
 1-|\bar u_\eps|^2=\|u_\eps-\bar u_\eps\|_2^2
 \le n^{-1}D_2(u_\eps)\le C\delta^{n-2}.
\end{align*}
Along a subsequence, we have $\bar u_\eps\to y\in\Sph^n$ and
$\|u_\eps-y\|_{H^1}\to0$.
\end{proof}

\begin{proof}[{\pdfbookmark[2]{Proof of Theorem \ref*{p:saddle}}{proof-p:saddle}}Proof of Theorem~\ref{p:saddle}]
Fix $\sigma\in\{-1,1\}$, $d\in\Z\setminus\{\sigma\}$ and
$R\in O(n+1)$ with $\det R=\sigma$. For an
ambient field $X$, put
\begin{align*}
 \mathsf B(X)=\int X\dmu,\qquad
 \mathsf M(X)=(n+1)\int X(x)x^{\mathsf T}\dmu(x).
\end{align*}
On the closed set
$\mc C=\{v\in\mathcal M_d:\mathsf B(v)=0,\ \sigma\det\mathsf M(v)\ge0\}$,
write $M=\mathsf M(v)$ and $Z_0=v-Mx$. Since
$\int xx^{\mathsf T}\dmu=I/(n+1)$ and $-\Delta x=nx$,
\begin{align*}
 \int Z_0\dmu=0,\qquad \int Z_0 x^{\mathsf T}\dmu=0,\qquad
 \int dZ_0\cdot d(Mx)\dmu=n\int Z_0\cdot Mx\dmu=0 .
\end{align*}
The next eigenvalue of $-\Delta$ is $2(n+1)$, so
$\|dZ_0\|_2^2\ge2(n+1)\|Z_0\|_2^2$ and
\begin{equation}\label{p:poin}
 D_2(v)-n=\int(|dZ_0|^2-n|Z_0|^2)\dmu\ \ge c_n\norm{Z_0}_{H^1}^2 .
\end{equation}
For $S=M^{\mathsf T}M-I$, norm equivalence on symmetric matrices gives
\begin{align*}
 |S|\le C\|x^{\mathsf T}Sx\|_2
 =C\|(Mx-v)\cdot(Mx+v)\|_2\le C_n\|Z_0\|_2 .
\end{align*}
For $D_2(v)-n$ sufficiently small, $M$ is invertible and
$\sgn\det M=\sigma$. Its polar factor satisfies
\begin{align*}
 R_v=M(M^{\mathsf T}M)^{-1/2},\qquad
 |M-R_v|=|(I+S)^{1/2}-I|\le C|S|.
\end{align*}
Together with \eqref{p:poin}, this yields
\begin{equation}\label{p:iso}
 \norm{v-R_vx}_{H^1}^2\le C(D_2(v)-n),\qquad \det R_v=\sigma .
\end{equation}

For $a\in\R^{n+1}$, $|a|<1$, use the target conformal transformations
\begin{align*}
 T_a(y)=\frac{(1-|a|^2)y+2(1+a\cdot y)a}
                    {1+2a\cdot y+|a|^2},\qquad
 l_a(y)=\frac{1-|a|^2}{1+2a\cdot y+|a|^2}.
\end{align*}
For $X\perp y$ and $b\in\R^{n+1}$,
\begin{align*}
 |d_yT_a(y)X|=l_a(y)|X|,\qquad T_a^{-1}=T_{-a},\qquad
 \left.\partial_aT_a(y)\right|_{a=0}b=2(I-yy^{\mathsf T})b .
\end{align*}
For $0<r_0<1$ to be chosen, set
\begin{align*}
 F_\eps(v,a)&=\Et(T_a\circ v)
  =\int\big(l_a(v)^2|dv|^2+\eps l_a(v)^p|dv|^p\big)\dmu,\\
 \mathcal K_\eps(v)&=\max_{|a|\le r_0} F_\eps(v,a),\qquad
 m_\eps=\inf_{v\in\mc C}\mathcal K_\eps(v).
\end{align*}
With $F_0$ given by $\eps=0$, for every $U\in O(n+1)$ we have
\begin{align*}
 l_a(y)^2&=1-4a\cdot y-4|a|^2+12(a\cdot y)^2+O(|a|^3),\\
 F_0(Ux,a)&=n\int l_a(y)^2\dmu(y)
 =n-\frac{4n(n-2)}{n+1}|a|^2+O(|a|^3).
\end{align*}
Fix $r_0$ so that $\partial_a^2F_0(Ux,a)\le-2cI$ on $|a|\le r_0$
for some $c>0$.

Fix $x_0\in\Sph^n$. In $B_\delta(x_0)$ use the disk of degree
$d-\sigma$ from Proposition~\ref{p:bottom} with $y_0=Rx_0$. On $B_{2\delta}(x_0)\setminus B_\delta(x_0)$
interpolate from $Rx_0$ to $Rx$ by a normalized linear cutoff
with derivative $O(\delta^{-1})$. The resulting map $w$ satisfies
\begin{align*}
 \deg w=d,\quad w=Rx\ \text{off }B_{2\delta}(x_0),\quad
 |dw|\le
 \begin{cases}
 C/\delta &\text{in }B_\delta(x_0),\\
 C &\text{elsewhere}.
 \end{cases}
\end{align*}
Indeed $|Rx-Rx_0|\le2\delta$ on the annulus. Hence
\begin{align*}
 |\mathsf B(w)|\le C\delta^n,\quad D_p(w)\le C\delta^{-n},\quad
 \sup_{|a|\le r_0}|F_0(w,a)-F_0(Rx,a)|\le C\delta^{n-2}.
\end{align*}
For $G(b)=\mathsf B(T_b\circ w)$, we have
\begin{align*}
 DG(0)=2\left(I-\int ww^{\mathsf T}\dmu\right)
       \longrightarrow\frac{2n}{n+1}I,
 \quad\sup_{|b|\le r_0}|D^2G(b)|\le C .
\end{align*}
Set $A(b)=b-DG(0)^{-1}G(b)$ and $\rho_0=C_1\delta^n$. For $C_1$
large and then $\delta$ small,
\begin{align*}
 |A(0)|\le C\delta^n\le\rho_0/2,\qquad
 \sup_{|b|\le\rho_0}|DA(b)|\le C\rho_0\le1/2.
\end{align*}
At the fixed point $b$ in $\overline B_{\rho_0}$, put $v_*=T_b\circ w$.
Then
\begin{align*}
 &\mathsf B(v_*)=0,\quad\deg v_*=d,\quad
 \mathsf M(v_*)=R+O(\delta^n),\quad v_*\in\mc C,\\
 &\sup_{|a|\le r_0}|F_0(v_*,a)-F_0(w,a)|
 \le C|b|D_2(w)\le C\delta^n,\qquad D_p(v_*)\le C\delta^{-n}.
\end{align*}
Since $\mathcal K_\eps\ge\Et$ and $\max_{|a|\le r_0}F_0(Rx,a)=n$,
\eqref{p:poin} gives
\begin{equation}\label{p:mupper}
 n\le m_\eps\le\mathcal K_\eps(v_*)\le n+C\delta^{n-2}.
\end{equation}
For fixed $\eps$, a minimizing sequence $v_i\in\mc C$ satisfies,
up to a subsequence,
\begin{align*}
 v_i\rightharpoonup v_\eps\ \text{in }W^{1,p},\qquad
 v_i\to v_\eps\ \text{in }C^0,\qquad v_\eps\in\mc C.
\end{align*}
By uniform convergence of $l_a(v_i)$ and convexity in $dv_i$,
\begin{align*}
 F_\eps(v_\eps,a)\le\liminf_i F_\eps(v_i,a)\le m_\eps
 \quad(|a|\le r_0),\qquad \mathcal K_\eps(v_\eps)=m_\eps .
\end{align*}

Write $v=v_\eps$ and let $R_v$ be the orthogonal polar factor of $\mathsf M(v)$. By \eqref{p:iso} and \eqref{p:mupper}, we have
\begin{align*}
 \norm{v-R_v x}_{H^1}\le C\delta^{(n-2)/2},
 \qquad \eps D_p(v)\le C\delta^{n-2}.
\end{align*}
For $j=0,1,2$, uniformly on $|a|\le r_0$, it is easy to see that
\begin{equation}\label{p:close}
 |\partial_a^j(F_\eps(v,a)-F_0(R_v x,a))|
 \le C\big(\norm{v-R_v x}_{H^1}+\eps D_p(v)\big).
\end{equation}
Indeed, for $A_j(y)=\partial_a^j(l_a(y)^2)$, the quadratic part is bounded by
\begin{align*}
 &\|A_j\|_\infty\big\||dv|^2-n\big\|_1+
       n\|A_j(v)-A_j(R_vx)\|_1\\
 &\qquad\le C(\|dv\|_2+\sqrt n)\|d(v-R_vx)\|_2+C\|v-R_vx\|_1 .
\end{align*}
The other term is at most $C\eps D_p(v)$. By \eqref{p:close}, we deduce
\begin{align*}
 \partial_a^2F_\eps(v,a)\le-cI,\qquad
 F_\eps(v,a)-F_\eps(v,0)\le C\delta^{(n-2)/2}|a|-\tfrac c2|a|^2 .
\end{align*}
Thus the unique maximizer $a_\eps$ satisfies
$|a_\eps|\le C'\delta^{(n-2)/2}<r_0$ and $\partial_aF_\eps(v,a_\eps)=0$.

Near $v$, the degree and determinant conditions are open. For
$b\in\R^{n+1}$ the tangent field $X_b=2(I-vv^{\mathsf T})b$ satisfies
\begin{align*}
 D\mathsf B(v)X_b=2\left(I-\int vv^{\mathsf T}\dmu\right)b
 =\left(\frac{2n}{n+1}I+o(1)\right)b .
\end{align*}
Thus $\mc C$ is locally a $C^2$ submanifold with
$T_v\mc C=\{X\in T_v\mathcal M:\mathsf B(X)=0\}$. For
$\Phi(v',a)=T_a\circ v'$ on this slice times $B_{r_0}$, put
\begin{align*}
 L_\eps b=(d_yT_{a_\eps}(v))^{-1}\partial_a T_{a_\eps}(v)b,\qquad
 B_\eps b=\mathsf B(L_\eps b).
\end{align*}
By \eqref{p:iso} and $a_\eps\to0$,
\begin{align*}
 (d_yT_{a_\eps}(v))^{-1}D\Phi(v,a_\eps)[X,b]=X+L_\eps b,\qquad
 B_\eps\to\tfrac{2n}{n+1}I .
\end{align*}
For $Y\in T_v\mathcal M$, the inverse of $(X,b)\mapsto X+L_\eps b$ is
\begin{align*}
 b=B_\eps^{-1}\mathsf B(Y),\qquad X=Y-L_\eps b\in T_v\mc C .
\end{align*}
Since $p>n$, composition is $C^2$ in the charts of $\mathcal M$.
The inverse function theorem gives local coordinates via $\Phi$.

Write $F=F_\eps|_{\mc C\times B_{r_0}}$. In local coordinates, use
$F_i=\partial_i F$, $F_{ij}=\partial_j F_i$ for $i,j\in\{v,a\}$,
evaluated at $(v,a_\eps)$ unless otherwise indicated.
Strict concavity and the implicit
function theorem give a $C^1$ maximizer $a(v')$ near $v$, with
\begin{align*}
 F_a(v',a(v'))=0,\qquad a(v)=a_\eps,\qquad
 Da(v)=-F_{aa}^{-1}F_{av}.
\end{align*}
Hence $F_a=0$ and $F_v=D(\mathcal K_\eps|_{\mc C})(v)=0$.
Since $F=\Et\circ\Phi$, the map $u_\eps=\Phi(v,a_\eps)$ is critical
on $\mathcal M$ and has degree $d$. For $\widetilde b=b-Da(v)X$,
\begin{align*}
 &S_\eps:=D^2(\mathcal K_\eps|_{\mc C})(v)
       =F_{vv}-F_{va}F_{aa}^{-1}F_{av}\ge0,\\
 &D^2F[(X,b),(X,b)]=S_\eps[X,X]+F_{aa}[\widetilde b,\widetilde b].
\end{align*}
Since $F_{aa}\le-cI$ and $(X,b)\mapsto(X,\widetilde b)$ is invertible,
\begin{align*}
 \ind_{\Et}(u_\eps)=\ind D^2F=\ind S_\eps+\ind F_{aa}=n+1.
\end{align*}

Write $Z=v-R_vx$. In a positively oriented orthonormal frame
$(e_1,\ldots,e_n)$, the Jacobian of $v$ is
$\det(v,dv(e_1),\ldots,dv(e_n))$. Expanding $dv=d(R_vx)+dZ$ gives
\begin{align*}
 1\le|d-\sigma|\le C\left(\|Z\|_1+\sum_{j=1}^n\|dZ\|_n^j\right).
\end{align*}
Since $\|Z\|_{H^1}\le C\delta^{(n-2)/2}$, interpolation as in
\eqref{p:int} gives
\begin{align*}
 c&\le\int|dZ|^n\dmu
 \le C\delta^{n(n-2)/(2n-2)}
       \left(\int|dZ|^p\dmu\right)^{(n-2)/(2n-2)},\\
 c_1\delta^{-n}&\le\int|dZ|^p\dmu
                \le C(1+D_p(v))\le C'\delta^{-n}.
\end{align*}
As $l_{a_\eps}\to1$ uniformly and $D_2(v)\ge n$,
\begin{align*}
 c\delta^{n-2}\le\eps D_p(v)\le m_\eps-n
 =\Et(u_\eps)-n\le C\delta^{n-2},\qquad D_p(u_\eps)\asymp D_p(v).
\end{align*}

Postcompose $u_\eps$ with $RR_v^{-1}\in SO(n+1)$, keeping the
same notation. This preserves the energy, index and pullback of
$\om_n$. Set $Z_\eps=u_\eps-Rx$. Since $\|T_a-\mathrm{Id}\|_{C^1}\le C|a|$,
\begin{align*}
 \|Z_\eps\|_{H^1}
 &\le\|v-R_vx\|_{H^1}+C|a_\eps|(1+\|dv\|_2)\le C\delta^{(n-2)/2},\\
 \int|dZ_\eps|^\ell\dmu
 &\le C_\ell(\delta^{n-2})^{(p-\ell)/(p-2)}
           (\delta^{-n})^{(\ell-2)/(p-2)}
 = C_\ell\delta^{n-\ell}\quad(2\le\ell\le p).
\end{align*}
Thus $D_n(u_\eps)\le C$ and, since $|Z_\eps|\le2$,
$Z_\eps\to0$ in $W^{1,\ell}$ for $1\le\ell<n$.

Put $2^*=2n/(n-2)$ and $A_\eps=\{|Z_\eps|\ge1\}$.
The Sobolev and Morrey inequalities give
\begin{align*}
 \int|Z_\eps|^{2^*}\dmu\le C\delta^n,\qquad
 [Z_\eps]_{C^{0,1/2}}\le C\delta^{-1/2}.
\end{align*}
Choose $c>0$ so that $|Z_\eps|\ge1/2$ on $B_{c\delta}(x)$
for $x\in A_\eps$. For a maximal disjoint family of such balls
with centers $x_{\eps,j}$, $1\le j\le N_\eps$, we have
\begin{align*}
 A_\eps\subset\bigcup_{j=1}^{N_\eps}B_{2c\delta}(x_{\eps,j}),\qquad
 c_1N_\eps\delta^n\le\int|Z_\eps|^{2^*}\dmu\le C\delta^n.
\end{align*}
After extraction, $N_\eps=N$ and the centers converge. Denote the
set of distinct limits by $S=\{x_1,\ldots,x_L\}$. For the signed measures
$\nu_\eps=u_\eps^*\om_n-\sigma\om_n$,
\begin{align*}
 \|\nu_\eps\|_{\rm TV}\le n^{-n/2}D_n(u_\eps)+1\le C,\qquad
 \nu_\eps\stackrel{*}{\rightharpoonup}\nu
\end{align*}
along a further subsequence, where $\|\cdot\|_{\rm TV}$ denotes
total variation.

For $K\Subset\Sph^n\setminus S$, we have $|Z_\eps|<1$ near $K$
for small $\eps$. For $0\le t\le1$, put
\begin{align*}
 H_\eps(x,t)=\frac{Rx+tZ_\eps(x)}{|Rx+tZ_\eps(x)|},\qquad
 |Rx+tZ_\eps|^2=1-t(1-t)|Z_\eps|^2\ge3/4.
\end{align*}
Write $H_{\eps,t}=H_\eps(\cdot,t)$ and decompose the pullback as
\begin{align*}
 H_\eps^*\om_n=H_{\eps,t}^*\om_n+dt\wedge\theta_{\eps,t},\qquad
 \beta_{\eps,t}=\int_0^t\theta_{\eps,s}\dd s,\qquad
 \beta_\eps=\beta_{\eps,1}.
\end{align*}
Since $d\om_n=0$, the homotopy formula yields
\begin{align*}
 d_x\beta_{\eps,t}&=H_{\eps,t}^*\om_n-\sigma\om_n,\qquad d\beta_\eps=\nu_\eps,\\
 |\theta_{\eps,t}|&\le C|\partial_tH_\eps|\,|d_xH_\eps|^{n-1}
             \le C|Z_\eps|(1+|du_\eps|^{n-1}).
\end{align*}
These identities pass to $W^{1,p}$ by smooth approximation and
projection, since products of $j$ derivatives converge in $L^{p/j}$
for $1\le j\le n$. Hence
\begin{align*}
 \|\beta_\eps\|_{L^1(K)}
 \le C\|Z_\eps\|_{L^n(K)}(1+\|du_\eps\|_n^{n-1})\to0 .
\end{align*}
For every smooth $\varphi$ supported in $K$,
$\int\varphi\dd\nu_\eps=-\int d\varphi\wedge\beta_\eps\to0$.
Thus $\nu=\sum_{j=1}^L\nu_j\delta_{x_j}$, where $\nu_j=\nu(\{x_j\})$.

Fix $j$ and choose $0<\rho_1<\rho_2$ so that
$\overline B_{\rho_2}(x_j)\cap S=\{x_j\}$. Write $B_i=B_{\rho_i}(x_j)$,
$A=B_2\setminus\overline B_1$ and take $0\le\chi\le1$ smooth,
equal to one near $\overline B_1$ and supported in $B_2$. Put
\begin{align*}
 W_\eps(x)=
 \begin{cases}
 u_\eps(x),&x\in\overline B_1,\\
 H_\eps(x,\chi(x)),&x\in A,\\
 Rx,&x\notin B_2.
 \end{cases}
\end{align*}
On $A$, write $\beta_{\eps,\chi}(x)=\beta_{\eps,\chi(x)}(x)$. Then
\begin{align*}
 d\beta_{\eps,\chi}=(d_x\beta_{\eps,t})|_{t=\chi}
     +d\chi\wedge\theta_{\eps,\chi}=W_\eps^*\om_n-\sigma\om_n .
\end{align*}
Since $\beta_{\eps,\chi}-\chi\beta_\eps$ vanishes near $\partial A$,
Stokes' formula gives
\begin{align*}
 \Z\ni\deg W_\eps-\sigma
 =\int_{\Sph^n}\chi\dd\nu_\eps+\int_A d\chi\wedge\beta_\eps
 \longrightarrow\nu_j .
\end{align*}
Thus $\nu_j\in\Z$ and $\sum_j\nu_j=\lim_{\eps\downarrow0}\nu_\eps(\Sph^n)=d-\sigma$.
Discard the zero masses and relabel the remaining points.
\end{proof}

\section{Minimizing joins and concentration along subspheres}\label{sec:joins}

To obtain concentration along a subsphere, we prescribe angular
maps on orthogonal summands. We retain $D_a$, $\Et$, $p=2n$ and
$\delta=\eps^{1/(p-2)}$ from Section~\ref{sec:pert}. For a finite
nonempty index set $I$ and positive integers $m_i$, write
\begin{align*}
 \R^{n+1}=\bigoplus_{i\in I}\R^{m_i},\quad x=(x_i)_{i\in I},\quad
 r_i=|x_i|,\quad \eta_i=x_i/r_i\quad(r_i>0).
\end{align*}
For an ordinary block ($m_i\ge2$), prescribe an eigenmap
$\Psi_i\colon\Sph^{m_i-1}\to\Sph^{m_i-1}$ of order $\ell_i\ge1$.
Thus
\begin{align*}
 \kappa_i=\ell_i(\ell_i+m_i-2),\qquad
 -\Delta_{\Sph^{m_i-1}}\Psi_i=\kappa_i\Psi_i,\qquad |d\Psi_i|^2=\kappa_i .
\end{align*}
Write $I_t=\mathrm{Id}_{\Sph^{t-1}}$ and
$K_k(\zeta)=\zeta^k$ on $\Sph^1$ for integers $k\ge2$.
We allow a single signed block $T=I_1$ of dimension one, with
$m_T=1$, $x_T=t$, $\ell_T=1$ and $\kappa_T=0$.
Juxtaposition denotes a list of factors and a superscript on a
factor counts copies on distinct summands.

Let $\mathbf e_i$ be the $i$th coordinate vector in $\R^I$.
For $f=(f_i)_{i\in I}\in H^1(\Sph^n,\Sph^{\#I-1})$ invariant
under rotations and reflections in each ordinary block, put
\begin{align*}
 U_i(f)=
 \begin{cases} f_i\Psi_i(\eta_i),&i\ne T,\\ f_T,&i=T,\end{cases}
 \qquad
 V_i=\begin{cases}\kappa_i/r_i^2,&i\ne T,\\0,&i=T.\end{cases}
\end{align*}
When $T$ is present, require $f_T$ odd and all other entries
even in $t$. With $U(f)=(U_i(f))_{i\in I}$, minimize
\begin{align*}
 E(f)=D_2(U(f))=\int_{\Sph^n}\sum_{i\in I}
              (|df_i|^2+V_if_i^2)\dmu .
\end{align*}
The choice $f_i=r_i$ for $i\ne T$, $f_T=t$ has finite energy.
Compactness in $L^2$ and lower semicontinuity give a minimizer.
As in Lemma~\ref{axes}, replacing $f_i$ by $|f_i|$ for $i\ne T$
and $f_T$ by $\sgn(t)|f_T|$ preserves $E$. We call these signs
nonnegative. Variations will be taken in the original class.

For $A\subseteq I$, let $x_A=(x_i)_{i\in A}$, $f_A=(f_i)_{i\in A}$
and $m_A=\sum_{i\in A}m_i$. For a minimizer $f$, define
\begin{align*}
 J=\{i:f_i\not\equiv0\},\qquad J^c=I\setminus J,\qquad D=m_{J^c}.
\end{align*}
The blocks in $J$ are called active. Here $m_j$ denotes a block
dimension throughout Sections~\ref{sec:joins} and~\ref{sec:examples}. If $J^c\ne\varnothing$,
then $m_J>2$. Indeed, $|f_T|=1$ contradicts the zero trace at
$t=0$, and for a single active block of dimension two,
$\int r_i^{-2}\dmu=\infty$. Write
\begin{align*}
 x_J=r\omega,\quad x_{J^c}=z\xi,\quad
 \omega\in\Sph^{m_J-1},\quad \xi\in\Sph^{D-1},\quad
 r=\sin\beta,\quad z=\cos\beta,\quad 0<\beta<\pi/2.
\end{align*}
Denote angular probability measures by $d\mu_\omega,d\mu_\xi$.
For $D=1$, $d\mu_\xi$ assigns mass $1/2$ to each sign. Then
\begin{align*}
 g_{\Sph^n}&=d\beta^2+r^2g_{\Sph^{m_J-1}}+z^2g_{\Sph^{D-1}},\\
 w(\beta)&=r^{m_J-1}z^{D-1},\qquad
 d\mu=\frac{w(\beta)\dd\beta}{\int_0^{\pi/2}w(t)\dd t}\,d\mu_\omega\,d\mu_\xi .
\end{align*}
In particular $\eta_j=\omega_j/|\omega_j|$ for $j\in J$ and
$\eta_i=\xi_i/|\xi_i|$ for $i\in J^c$ on ordinary blocks off their axes.
For $\theta=\omega$ or $\xi$, put $V_i^\theta=\kappa_i/|\theta_i|^2$
on the corresponding ordinary blocks and $V_T^\theta=0$.
For the angular problem on $J$, define
\begin{align*}
 e_J(G)=\sum_{j\in J}(|d_\omega G_j|^2+V_j^\omega G_j^2),\qquad
 E_J(G)=\int e_J(G)\dd\mu_\omega,\qquad \mathfrak m_J=\min_G E_J(G)
\end{align*}
over admissible amplitudes on $\Sph^{m_J-1}$. Almost every
map $\omega\mapsto f_J(\beta,\omega,\xi)$ at fixed $(\beta,\xi)$ is admissible. Hence
\begin{align*}
 E(f)&=\int\left(|\partial_\beta f|^2+z^{-2}|d_\xi f|^2+
                      r^{-2}e_J(f_J)\right)\dmu\\
 &\ge \mathfrak m_J\int r^{-2}\dmu
 =\mathfrak m_J\frac{\operatorname{Beta}((m_J-2)/2,D/2)}
             {\operatorname{Beta}(m_J/2,D/2)}
 =\mathfrak m_J\frac{m_J+D-2}{m_J-2}.
\end{align*}
The extension of an angular minimizer independent of $\beta,\xi$
attains equality, since a cutoff near $r=0$ costs
$O(\varrho^{m_J-2})$ at scale $\varrho$. Thus
\begin{align*}
 \partial_\beta f=d_\xi f=0,\qquad f_J=F(\omega),\qquad E_J(F)=\mathfrak m_J.
\end{align*}
For $D=1$, evenness in the omitted signed coordinate identifies
the two values. We write $e=e_J(F)$, also when $J=I$ and $F=f$.

\begin{lemma}\label{regular}
Let $F$ be a fully active nonnegative minimizer on $\Sph^{m_J-1}$.
Its reconstruction $Y=(Y_j)_{j\in J}$, given by $Y_j=F_j\Psi_j(\eta_j)$
on ordinary blocks and $Y_T=F_T$ if $T$ is present, is a smooth harmonic
map of degree $\prod_{j\in J}\deg\Psi_j$, with $\deg\Psi_T=1$.
\end{lemma}
\begin{proof}
For an invariant smooth scalar $b$ of the prescribed parity, supported
off $\{\omega_j=0\}$ for an ordinary block, set
$F_\tau=(F+\tau b\mathbf e_j)/|F+\tau b\mathbf e_j|$. Then
\begin{align*}
 0=\left.\tfrac12\frac{d}{d\tau}E_J(F_\tau)\right|_0
   =\int\big(dF_j\cdot db+(V_j^\omega-e)F_j b\big)\dd\mu_\omega .
\end{align*}
Here $|F+\tau b\mathbf e_j|\ge1/2$ for small $|\tau|$ and
$|\partial_\tau e_J(F_\tau)|\le C_b(1+e)$. Averaging arbitrary
tests over the ordinary blocks and projecting to the prescribed
parity gives $(-\Delta+V_j^\omega)F_j=eF_j$. For $j\ne T$, off the axis,
\begin{align*}
 dF_j\cdot d\Psi_j(\eta_j)=0,\qquad
 -\Delta\Psi_j(\eta_j)=V_j^\omega\Psi_j(\eta_j),\qquad
 -\Delta Y_j=eY_j .
\end{align*}
For $T$, the last equation holds everywhere. Let $\lambda_\varrho$ be
zero for $|\omega_j|\le\varrho^2$, one for $|\omega_j|\ge\varrho$
and affine in $\log|\omega_j|$ in between. Then
\begin{align*}
 \int|d\lambda_\varrho|^2\dd\mu_\omega
 \le\frac{C}{|\log\varrho|^2}\int_{\varrho^2}^{\varrho}t^{m_j-3}\dd t
 \le\frac{C}{|\log\varrho|}\to0 .
\end{align*}
Since $|Y_j|\le1$ and $e\in L^1$, we get $Y\in H^1$ and
$-\Delta Y=eY$ weakly, with $e=|dY|^2$.

For $j\ne T$, we have $F_j\not\equiv0$ and
$(-\Delta+V_j^\omega)F_j=eF_j\ge0$. The weak Harnack inequality
\cite[Chapter 8]{GT} gives
\begin{align*}
 \mathop{\rm ess\,inf}_{K}F_j>0\qquad(K\Subset\{|\omega_j|>0\}).
\end{align*}
The same holds for $|F_T|$ on either open hemisphere.
At each point choose a block of nonzero radius and a fixed unit
vector $v$ in the direction of its angular value there, using the
sign of $\omega_T$ for $T$. Locally $h=Y\cdot v\ge c>0$. For each
scalar component $Y_a$ and smooth compactly supported $\varphi$,
\begin{align*}
 \int h^2 d(Y_a/h)\cdot d\varphi\dd\mu_\omega
 =\int\big(dY_a\cdot d(h\varphi)-dh\cdot d(Y_a\varphi)\big)\dd\mu_\omega=0.
\end{align*}
The two bounded $H^1$ tests follow by local mollification and
dominated convergence against $e$. Interior H\"older and Schauder
estimates now give
\begin{align*}
 Y/h\in C^\alpha_{\rm loc},\quad
 h=|Y/h|^{-1}\in C^\alpha_{\rm loc},\quad
 Y/h\in C^{1,\alpha}_{\rm loc},\quad Y\in C^\infty
\end{align*}
by iteration.

For $P=\bigoplus_{j\in J}P_j$, with
$P_j(x_j)=|x_j|^{\ell_j}\Psi_j(x_j/|x_j|)$, $P_j(0)=0$ and
$P_T(t)=t$, we have $P^{-1}(0)=\{0\}$ and $Y\cdot P\ge0$.
The normalized segment from $Y$ to $P/|P|$ and the product
formula for the local degree $\deg_0$ at the origin give
\begin{align*}
 \deg Y=\deg_0 P=\prod_{j\in J}\deg_0 P_j=\prod_{j\in J}\deg\Psi_j ,
 \quad \deg_0 P_T=1.\qquad\qedhere
\end{align*}
\end{proof}

For $m>2$ and $l\ge1$, set
\begin{align*}
 s=s(m,l)=\min\{l,(m-2)/2\},\qquad L(m,l)=s(m-2-s).
\end{align*}
For a fully active angular minimizer $F$ on $\Sph^{m_J-1}$, $m_J>2$, put
\begin{align*}
 \Lambda(F)=\lambda_{\max}(\Delta_{\Sph^{m_J-1}}+e)
 =\sup_{0\ne\psi\in H^1(\Sph^{m_J-1})}
 \frac{\int(e\psi^2-|d_\omega\psi|^2)\dd\mu_\omega}
      {\int\psi^2\dd\mu_\omega}.
\end{align*}
By Lemma~\ref{regular}, $e=|dY|^2$ is smooth. The positive
$L^2$-normalized principal eigenfunction is unique, hence invariant
under the ordinary block rotations and even in any signed coordinate,
as is $e$.

\begin{lemma}\label{radial}
Let $F$ be the nonnegative angular minimizer on the active blocks.
If $i\in J^c$ has order $l=\ell_i$, then
$\Lambda(F)\le L(m_J,l)$. Every fully active angular minimum
with $m_J>2$ satisfies
\begin{equation}\label{quick}
 \Lambda(F)\ge\max\big\{\min_{j\in J}\ell_j(\ell_j+m_J-2),
                            \ \max_{j\in J}\kappa_j\big\}.
\end{equation}
The bound by $\kappa_j$ is strict for an ordinary block when
there is another active block.
\end{lemma}
\begin{proof}
For $i\in J^c$, set $l=\ell_i$, $s=s(m_J,l)$ and
$c_a=a(a+D-2)$ for real $a\ge0$. Let $\psi>0$ be the normalized
principal eigenfunction above. Put
\begin{align*}
 \chi(\xi)=
 \begin{cases}|\xi_i|^l,& i\ne T,\\ \xi_i,&i=T,\end{cases}
 \quad \phi=b(\beta)\chi(\xi)\psi(\omega),\quad
 0\ne b\in C_c^\infty(0,\pi/2).
\end{align*}
The reconstruction of $\chi$ is a spherical harmonic of order $l$.
For $D=1$, $l=1$ and $c_l=0$. Since $f_i=0$, the admissible curve
$f_\tau=\cos(\tau\phi)f+\sin(\tau\phi)\mathbf e_i$ gives
\begin{align*}
 0\le\left.\tfrac12\frac{d^2}{d\tau^2}E(f_\tau)\right|_0
 =\int\left(|d\phi|^2+
      \left(\frac{V_i^\xi}{z^2}-\frac{e}{r^2}\right)\phi^2\right)\dmu .
\end{align*}
By separation of variables,
\begin{align*}
 &\int (|d_\xi\chi|^2+V_i^\xi\chi^2)\dd\mu_\xi=c_l\int\chi^2\dd\mu_\xi,\\
 &\int (|d_\omega\psi|^2-e\psi^2)\dd\mu_\omega=-\Lambda(F),\\
 &\Lambda(F)\le\frac{\int w((b')^2+c_l b^2/z^2)\dd\beta}
                       {\int w b^2/r^2\dd\beta}.
\end{align*}
Here and below, unmarked $\beta$-integrals run from $0$ to $\pi/2$.
Since
\begin{align*}
 \frac1w\left(\frac{w}{rz}\right)'=
 \frac{m_J-2}{r^2}-\frac{D-2}{z^2},\qquad
 \frac1{r^2z^2}=\frac1{r^2}+\frac1{z^2},
\end{align*}
integration by parts gives
\begin{equation}\label{square}
 \int w\left((b')^2+\frac{c_l b^2}{z^2}-\frac{L(m_J,l)b^2}{r^2}\right)\dd\beta
 =\int w\left[\left(b'+\frac{s b}{rz}\right)^2+
               (c_l-c_s)\frac{b^2}{z^2}\right]\dd\beta .
\end{equation}
Here $c_l-c_s=(l-s)(l+s+D-2)\ge0$. For $g_s=(z/r)^s$ and
$b=\eta g_s$, write
\begin{align*}
 N(b)=\int w b^2/r^2\dd\beta,\qquad
 A(b)=\int w g_s^2\big((\eta')^2+(c_l-c_s)\eta^2/z^2\big)\dd\beta .
\end{align*}
Then $g_s'=-sg_s/(rz)$ and $\Lambda(F)\le L(m_J,l)+A(b)/N(b)$.
Let $\chi_\varrho$ be the cutoff of Lemma~\ref{axes}. For
$l<(m_J-2)/2$, choose $\eta=\chi_\varrho(r)\chi_\varrho(z)$. Then
\begin{align*}
 s=l,\quad N(b)\to\int w g_l^2/r^2\dd\beta\in(0,\infty),\quad
 A(b)\le C(\varrho^{m_J-2-2l}+\varrho^{D+2l-2})\to0.
\end{align*}
For $l\ge(m_J-2)/2$, choose $\eta=\chi_\varrho(r)(1-\chi_{1/4}(r))$.
Now $2s=m_J-2$ and
\begin{align*}
 N(b)\asymp\int_{2\varrho}^{1/4}\frac{dr}{r}\to\infty,\qquad
 A(b)\le C\left(1+\varrho^{-2}\int_\varrho^{2\varrho}r\dd r\right)\le C'.
\end{align*}
In both cases $\Lambda(F)\le L(m_J,l)$.

Each component of $Y_j$ is orthogonal to all harmonics of
order below $\ell_j$, by angular integration or oddness. Thus
\begin{align*}
 \Lambda(F)\ge\int e\dd\mu_\omega
 \ge\sum_{j\in J}\ell_j(\ell_j+m_J-2)\int F_j^2\dd\mu_\omega
 \ge\min_{j\in J}\ell_j(\ell_j+m_J-2).
\end{align*}
Testing the equation for $F_j$ against $F_j$ by the same axis
cutoffs gives
\begin{align*}
 \Lambda(F)\int F_j^2\dd\mu_\omega
 \ge\int(e F_j^2-|d_\omega F_j|^2)\dd\mu_\omega
 =\int V_j^\omega F_j^2\dd\mu_\omega\ge\kappa_j\int F_j^2\dd\mu_\omega .
\end{align*}
The last inequality is strict for an ordinary block if another
block is active, since $|\omega_j|<1$ a.e.
\end{proof}

\begin{theorem}[Order principle]\label{order}
For every fully active nonnegative minimizing join $F$ on
$\Sph^{m_J-1}$ with $m_J>2$ and the sign convention for $T$,
\begin{equation}\label{strict}
      \Lambda(F)>L(m_J,\ell_j)\qquad(j\in J).
\end{equation}
Consequently, if a minimizing join loses any blocks, then
\begin{equation}\label{prefix}
          \max_{j\in J}\ell_j<\min_{i\in I\setminus J}\ell_i .
\end{equation}
\end{theorem}
\begin{proof}
For $\ell_j=1$, \eqref{quick} gives $\Lambda(F)\ge m_J-1>L(m_J,1)$.
Suppose instead that $l=\ell_j\ge2$ and $\Lambda(F)\le L(m_J,l)$.
Adjoin a copy of block $j$. In the preceding coordinates take
$D=m_j$, $s=s(m_J,l)$ and $c_a=a(a+D-2)$. On $\Sph^{m_J+D-1}$,
the cone $C_*=(F(\omega),0)$ has integrable density $e(\omega)/r^2$.
For every competitor $G=(g,u)$, we claim that
\begin{equation}\label{rigid}
 E(G)\ge E(C_*),\qquad\text{with equality only if }u=0 .
\end{equation}

For $i\in J$, let $v\in H^1(\Sph^{m_J-1})$ have finite
$\int V_i^\omega v^2\dd\mu_\omega$ and, if $i=T$, be odd in the
signed coordinate. By \eqref{pic} with $h=|F_i|$,
\begin{equation}\label{form}
 q_i(v):=\int\big(|d_\omega v|^2+(V_i^\omega-e)v^2\big)\dd\mu_\omega
 \ge\int_{F_i\ne0}F_i^2|d_\omega(v/F_i)|^2\dd\mu_\omega\ge0 .
\end{equation}
For an ordinary block, apply the identity off the axis to the
truncations $v_M=\max\{-M,\min(v,M)\}$ with the logarithmic cutoffs
of Lemma~\ref{regular}. Then
\begin{align*}
 \|v_M d\lambda_\varrho\|_2^2\le CM^2/|\log\varrho|,\qquad
 \|v_M-v\|_{H^1}^2+\int V_i^\omega|v_M-v|^2\dd\mu_\omega\to0
 \quad(M\to\infty).
\end{align*}
Let $\varrho\downarrow0$ first and use Fatou's lemma.
For $T$, use $H^1_0$ approximation on the two hemispheres.

Since $|g|^2+u^2=1$, \eqref{form} on each angular slice and
the Rayleigh bound give
\begin{align*}
 E(G)-E(C_*)&\ge
 \int\left(|u_\beta|^2+\frac{c_l}{z^2}u^2-\frac{\Lambda(F)}{r^2}u^2\right)\dmu\\
 &\ge\int\left|u_\beta+\frac{s}{rz}u\right|^2\dmu .
\end{align*}
For the last inequality, apply \eqref{square} with endpoint cutoffs.
Their cost is at most
\begin{align*}
 C\varrho^{m_J-2}+C\int_{z<2\varrho}u^2/z^2\dmu=o(1).
\end{align*}
Equality implies $\partial_\beta((r/z)^su)=0$, so
$u=(z/r)^s a(\omega)$. Since $|u|\le1$ and $s>0$, we get $a=0$.

Let $\widetilde C_*$ be obtained from $C_*$ by interchanging the two
copies in the domain and target. Then
\begin{align*}
 E(\widetilde C_*)=E(C_*),\qquad
 \|(\widetilde C_*)_{\rm last}\|_2=\|F_j\|_{L^2(d\mu_\omega)}>0,
\end{align*}
contradicting \eqref{rigid}. This proves \eqref{strict}. For $j\in J$
and $i\in J^c$, Lemma~\ref{radial} gives
\begin{align*}
 L(m_J,\ell_j)<\Lambda(F)\le L(m_J,\ell_i).
\end{align*}
Hence $\ell_j<\ell_i$ by monotonicity of $L(m_J,\cdot)$.
\end{proof}

\begin{corollary}\label{lift}
Suppose a list $\mathcal B K_k$ has no minimizing join with a
missing block and every order in $\mathcal B$ is at most $k$.
Then $\mathcal B K_k^s$ has the same property for every integer $s\ge1$.
\end{corollary}
\begin{proof}
If $s>1$ and a minimizer loses a block, \eqref{prefix} excludes
every circle of order $k$. Let $M$ and $N=M+2(s-1)$ be the total
dimensions for $\mathcal B K_k$ and $\mathcal B K_k^s$, respectively.
For each competitor $G$ on the smaller sphere, extend by
$\widehat G(x,y)=(G(x/|x|),0)$ on $\R^M\oplus\R^{N-M}$ restricted
to the unit sphere. Since $M\ge m_J>2$,
\begin{align*}
 E(\widehat G)=E(G)\int_{\Sph^{N-1}}|x|^{-2}\dmu
 =\frac{N-2}{M-2}E(G).
\end{align*}
The angular reduction expresses the given minimizer as such an
extension. Its restriction therefore minimizes on $\mathcal B K_k$
with the circle omitted, a contradiction.
\end{proof}

A fully active nonnegative minimizer $F$ is unique among nonnegative
minimizers. Indeed, for another such minimizer $G$, \eqref{form} gives
\begin{equation}\label{u:pic}
 0=E_J(G)-E_J(F)=\sum_{i\in J}q_i(G_i)
 \ge\sum_{i\in J}\int_{F_i\ne0}F_i^2|d_\omega(G_i/F_i)|^2\dd\mu_\omega .
\end{equation}
Thus $G_i=c_iF_i$ for constants $c_i\ge0$, with the two constants
on the hemispheres identified by parity for $T$. By Lemma~\ref{regular},
$F_i^2=|Y_i|^2$ is continuous. Nonconstancy of $\Psi_i$ on ordinary
blocks and oddness on $T$ give $Y_i=0$ on $\{\omega_i=0\}$.
At any point with $|\omega_j|=1$, we therefore have
\begin{align*}
 1=\sum_i c_i^2|Y_i|^2=c_j^2|Y_j|^2=c_j^2 .
\end{align*}
Thus $c_j=1$ for every $j\in J$, and $G=F$.

We now use the notation of Theorem~\ref{p:join}. From here to the end
of this section, $J$ indexes the fixed, fully active base, all blocks
are ordinary and $*$ denotes the added block of order $k\ge\max\{2,\max_{i\in J}\ell_i\}$. Write
\begin{align*}
 I=J\cup\{*\},\quad m_*=h,\quad
 n=m_J+h-1,\quad x=(z\xi,r\omega),\quad r=\sin\beta,\quad z=\cos\beta .
\end{align*}
Here $h\ge2$, $\xi\in\Sph^{h-1}$, $\omega\in\Sph^{m_J-1}$ and
$w=r^{m_J-1}z^{h-1}$. Let $F$ be the nonnegative base minimizer
and $\Psi$ the added eigenmap. All prescribed degrees are nonzero. Put
\begin{align*}
 &Y=(F_i\Psi_i(\eta_i))_{i\in J},\quad e_Y=|dY|^2,\quad
 \Lambda=\Lambda(F),\quad C_Y(x)=(0,Y(\omega))\quad(r>0),\\
 &\Psi_*=\Psi,\qquad \ell_*=k,\quad
 s=s(m_J,k),\quad L_k=L(m_J,k),\quad c_a=a(a+h-2),\\
 &\iota(\xi)=(\xi,0),\quad\Gamma=\iota(\Sph^{h-1}),\qquad
 d_J=\prod_{i\in J}\deg\Psi_i,\quad d=d_J\deg\Psi .
\end{align*}
For $a=2,p$, let $\mathcal U_a$ be the class of $W^{1,a}$ joins
for this list, allowing signed amplitudes. Thus
\begin{align*}
 m=\min_{\mathcal U_2}D_2,\qquad
 u=(\alpha\Psi(\xi),(f_i\Psi_i(\eta_i))_{i\in J}),\quad
 f_*=\alpha,\quad \alpha^2+|f_J|^2=1 .
\end{align*}
Let $u_\eps$ denote a nonnegative minimizer of $\Et$ over $\mathcal U_p$.
The unindexed $\ell$ denotes a Sobolev exponent.

For example, take $Y$ to be the identity of $\Sph^{m_J-1}$ with
$m_J\ge7$. Then
$\Lambda=m_J-1\le2(m_J-4)\le L_k$, so the singular alternative
occurs for every $k\ge2$ for which such an eigenmap exists.
With $h=2$ this gives a circle of concentration in every
dimension $n\ge8$, including equality for $n=8$, $k=2$.
For $h=8$, take the degree-one quintic on $\Sph^7$ constructed in
Section~\ref{sec:examples}. Then
\eqref{p:line} gives a measure supported on a great $\Sph^7$
for every $n\ge16$.

\begin{proof}[{\pdfbookmark[2]{Proof of Theorem \ref*{p:join}}{proof-p:join}}Proof of Theorem~\ref{p:join}]
The normalized homogeneous extension of Lemma~\ref{regular} belongs
to $\mathcal U_p$. For fixed $\eps>0$, a minimizing sequence $(u^{(j)})$
has a subsequence with
\begin{align*}
 u^{(j)}\rightharpoonup u_\eps\ \text{in }W^{1,p},\qquad
 u^{(j)}\to u_\eps\ \text{in }C^0,\qquad
 \Et(u_\eps)\le\liminf_j\Et(u^{(j)}).
\end{align*}
Off the axes the amplitudes are recovered by scalar products with
$\Psi_i$, so $u_\eps\in\mathcal U_p$. Write
\begin{align*}
 R_i=r_i=r|\omega_i|\ (i\in J),\quad R_*=z,\quad \eta_*=\xi,\quad
 \mathbf R=(R_i)_{i\in I},\quad \eta=(\eta_i)_{i\in I}.
\end{align*}
For $u\in\mathcal U_p$, write $u_i=f_i\Psi_i$ for its $i$th block.
With $V_i=\kappa_i/R_i^2$ and $\kappa_*=c_k$, we have a.e.
\begin{align*}
 |du|^2=\sum_{i\in I}(|df_i|^2+V_if_i^2)
       =\sum_{i\in I}(\big|d(|f_i|)\big|^2+V_i|f_i|^2).
\end{align*}
Continuity and nonconstancy of $\Psi_i$ force $u_i=0$ on $R_i=0$.
For the replacement
$\widetilde u_i=|u_i|\Psi_i(\eta_i)$, the distributional cutoff error
at the axis is bounded by
$C\varrho^{-1}\mu\{R_i<2\varrho\}=O(\varrho^{m_i-1})$.
Thus $\widetilde u\in\mathcal U_p$ with the same energy. We take
$u_\eps$ nonnegative and denote its amplitudes by $f_i$.

Set $\mathfrak a_\eps=1+n\eps|du_\eps|^{p-2}$. For any invariant
$b$ with $b\Psi_i\in W^{1,p}$, let $X_i$ be $b\Psi_i$ in block $i$
and zero elsewhere. Then
\begin{align*}
 0&=\left.\tfrac12\frac{d}{dt}
 \Et\left(\frac{u_\eps+tX_i}{|u_\eps+tX_i|}\right)\right|_{t=0}\\
 &=\int\mathfrak a_\eps
   \big(df_i\cdot db+V_i f_i b-|du_\eps|^2 f_i b\big)\dmu .
\end{align*}
For a smooth ambient test $X$ in block $i$, let $d\mu_{\rm ang}$ be
the product of the angular probability measures and put
\begin{align*}
 b(\mathbf R)=\int\langle X(\mathbf R,\eta),\Psi_i(\eta_i)\rangle
                                    \dd\mu_{\rm ang}(\eta).
\end{align*}
Since $\int\Psi_i=0$, subtracting a smooth extension of $X$ evaluated
at $R_i=0$ gives $|b|\le CR_i$. Moreover,
\begin{align*}
 |b(\mathbf R)-b(\mathbf R')|\le C|\mathbf R-\mathbf R'|,\qquad
 \min(R_i,R_i')|\eta_i-\eta_i'|\le|R_i\eta_i-R_i'\eta_i'|.
\end{align*}
Thus $b\Psi_i$ is Lipschitz. With $d_{\mathbf R}$ denoting the
differential on the sphere of radii, angular integration gives
\begin{align*}
 \int\langle d_{\mathbf R}X,\Psi_i\rangle\dd\mu_{\rm ang}
 &=d_{\mathbf R}b,\qquad
 \int d_{\eta_i}X\cdot d_{\eta_i}\Psi_i\dd\mu_{\rm ang}=\kappa_i b,\\
 \int du_\eps\cdot dX\dd\mu_{\rm ang}
 &=df_i\cdot db+V_i f_i b,\qquad
 \int u_\eps\cdot X\dd\mu_{\rm ang}=f_i b .
\end{align*}
Both $\mathfrak a_\eps$ and $|du_\eps|^2$ depend only on $\mathbf R$.
Summing over $i$ and using density yields \eqref{u:EL} in the form
\begin{align*}
 \int\mathfrak a_\eps(du_\eps\cdot dX-|du_\eps|^2 u_\eps\cdot X)\dmu=0
 \qquad(X\in W^{1,p}(\Sph^n,\R^{n+1})).
\end{align*}
The normalized segment in Lemma~\ref{regular} gives
$\deg u_\eps=d_J\deg\Psi=d$.

If a nonnegative Dirichlet minimizer loses any block, then
\eqref{prefix} forces $\alpha=0$. In this case, the angular reduction
and \eqref{u:pic} give
\begin{align*}
 D_2(u)\ge E_J(F)\int r^{-2}\dmu=D_2(C_Y),
 \qquad\text{with equality only if }u=C_Y .
\end{align*}
For $\Lambda>L_k$, Lemma~\ref{radial} excludes $C_Y$.
By Lemma~\ref{regular} and \eqref{u:pic}, the nonnegative minimizer
$u_0$ is smooth and unique. Comparison gives
\begin{align*}
 0\le D_2(u_\eps)-m,\qquad
 D_2(u_\eps)-m+\eps D_p(u_\eps)\le\eps D_p(u_0).
\end{align*}
By compactness and uniqueness, $u_\eps\rightharpoonup u_0$ in $W^{1,p}$.
Since
\begin{align*}
 D_p(u_0)\le\liminf_{\eps\downarrow0}D_p(u_\eps)
 \le\limsup_{\eps\downarrow0}D_p(u_\eps)\le D_p(u_0),
\end{align*}
uniform convexity gives strong $W^{1,p}$ convergence.

Suppose $\Lambda\le L_k$ and set $\mathcal T_s v=\partial_\beta v+sv/(rz)$.
For $u\in\mathcal U_2$, define the quadratic forms
\begin{align*}
 Q_i(f)&=\int\!\left(|f_\beta|^2+r^{-2}
        (|d_\omega f|^2+(V_i^\omega-e_Y)f^2)\right)\dmu,\\
 Q(\alpha)&=\int\!\left(|\mathcal T_s\alpha|^2+
       \frac{c_k-c_s}{z^2}\alpha^2+\frac{L_k-\Lambda}{r^2}\alpha^2\right)\dmu\\
 &\quad+\int r^{-2}\big(|d_\omega \alpha|^2+(\Lambda-e_Y)\alpha^2\big)\dmu .
\end{align*}
Then
\begin{equation}\label{gen:split}
 D_2(u)-D_2(C_Y)=\sum_{i\in J}Q_i(f_i)+Q(\alpha).
\end{equation}
This follows from $\alpha^2+|f_J|^2=1$ and \eqref{square} with $D=h$,
using the endpoint bounds in the proof of Theorem~\ref{order}.
By \eqref{form} and the Rayleigh principle,
\begin{align*}
 D_2(u)-D_2(C_Y)\ge
 \int\big(|\partial_\beta f_J|^2+|\mathcal T_s\alpha|^2\big)\dmu\ge0 .
\end{align*}
If $D_2(u)=D_2(C_Y)$, then $\partial_\beta f_J=0$ and $\alpha=(z/r)^s a(\omega)$.
Boundedness gives $a=0$, and for nonnegative amplitudes
\eqref{u:pic} gives $f_J=F$. Thus $m=D_2(C_Y)$ and $C_Y$ is the
unique nonnegative minimizer. By \eqref{quick}, we have
\begin{align*}
 m_J-1\le\Lambda\le L_k\le(m_J-2)^2/4,
 \qquad (m_J-4)^2\ge8 .
\end{align*}
Since $m_J>2$ and $k\ge2$, we have $m_J\ge7$ and
$s=\min\{k,(m_J-2)/2\}\ge2$.

Take a smooth function $\gamma:[0,\infty)\to[0,\pi/2]$ equal
to zero on $[0,1]$ and $\pi/2$ on $[2,\infty)$. The comparison
\begin{align*}
 G_\delta(x)=\big(\cos(\gamma(r/\delta))\Psi(\xi),
                     \sin(\gamma(r/\delta))Y(\omega)\big)
\end{align*}
is smooth and equals $C_Y$ for $r\ge2\delta$. Since $p>m_J$,
\begin{align*}
 |dG_\delta|&\le C/\max\{r,\delta\},\qquad
 D_2(G_\delta)-m\le C\delta^{-2}\mu\{r<2\delta\}\le C'\delta^{m_J-2},\\
 D_p(G_\delta)&\le C\left(\delta^{m_J-p}
   +\int_{2\delta}^1 r^{m_J-p-1}\dd r\right)\le C'\delta^{m_J-p}.
\end{align*}
Minimality now gives
\begin{equation}\label{p:upper}
 0\le D_2(u_\eps)-m+\eps D_p(u_\eps)
 \le C_1(\delta^{m_J-2}+\eps\delta^{m_J-p})
 \le C_2\delta^{m_J-2}.
\end{equation}
By compactness, uniqueness and \eqref{p:upper},
\begin{align*}
 u_\eps\rightharpoonup C_Y\ \text{in }H^1,\qquad
 D_2(u_\eps)\to D_2(C_Y),\qquad u_\eps\to C_Y\ \text{in }H^1 .
\end{align*}
Since $\eps D_p(u_\eps)\to0$, passage to the limit in \eqref{u:EL}
gives $-\Delta C_Y=|dC_Y|^2C_Y$ weakly. The values
$C_Y(z\xi,r\omega)=(0,Y(\omega))$ depend on $\omega$ as
$r\downarrow0$, so every point of $\Gamma$ is singular.

Set $g_\eps=D_2(u_\eps)-m$. On angular slices, $\|\cdot\|_2$
and $\langle\cdot,\cdot\rangle_2$ refer to $L^2(d\mu_\omega)$.
By \eqref{gen:split} and \eqref{p:upper}, one has
\begin{align*}
 \int(|\partial_\beta f_J|^2+|\mathcal T_s\alpha|^2)\dmu\le g_\eps\le C\delta^{m_J-2},
 \qquad D_p(u_\eps)\le C\delta^{m_J-p}.
\end{align*}
Choose a slice with $1/2<\sin\beta_\eps<3/4$ where
$\norm{f_J(\beta_\eps)-F}_2=o(1)$, using strong convergence
and Fubini's theorem. The $L^2$-valued fundamental theorem of calculus on
compact radial intervals gives, for $r\le1/2$,
\begin{align*}
 \|f_J(\beta)-f_J(\beta_\eps)\|_2
 \le \left(\int_\beta^{\beta_\eps}w\|\partial_t f_J\|_2^2\dd t\right)^{1/2}
      \left(\int_\beta^{\beta_\eps} w^{-1}\dd t\right)^{1/2}.
\end{align*}
Here $w=w(t)$ is comparable to $t^{m_J-1}$ on the interval.
Consequently
\begin{equation}\label{p:trace}
 \norm{f_J(\beta)-F}_2
 \le o(1)+C g_\eps^{1/2}r^{-(m_J-2)/2}
 \le o(1)+C(\delta/r)^{(m_J-2)/2}.
\end{equation}

For $K$ sufficiently large and $K\delta\le r\le1/2$, we have
\begin{align*}
 \|f_J(\beta)\|_2\ge\|F\|_2-\|f_J(\beta)-F\|_2\ge1/2,\qquad
 |du_\eps|^2\ge\sum_{i\in J}\frac{\kappa_i f_i^2}{r^2|\omega_i|^2}
             \ge r^{-2}|f_J|^2 .
\end{align*}
For $2\le\ell\le p$, Jensen's inequality gives
\begin{align*}
 D_\ell(u_\eps)\ge c_\ell\int_{K\delta}^{1/2}r^{m_J-1-\ell}\dd r
 \asymp
 \begin{cases}
 1,&\ell<m_J,\\
 |\log\delta|,&\ell=m_J,\\
 \delta^{m_J-\ell},&\ell>m_J .
 \end{cases}
\end{align*}
In particular, $\eps D_p(u_\eps)\asymp\delta^{m_J-2}$.
For small fixed $a>0$, the $p$-power bound gives
\begin{align*}
 \frac{1}{\mu\{a\delta<r<2a\delta\}}
 \int_{a\delta<r<2a\delta}|f_J|^p\dmu
 \le C(a\delta)^{p-m_J}\delta^{m_J-p}=Ca^{p-m_J}.
\end{align*}
Choose $a$ so that $Ca^{p-m_J}\le4^{-p}$. On some slice of this
shell $\|f_J(\beta)\|_2\le1/4$. By \eqref{p:trace},
\begin{align*}
 3/4\le\|f_J(\beta)-F\|_2
 \le o(1)+C g_\eps^{1/2}(a\delta)^{-(m_J-2)/2},
\end{align*}
which proves $g_\eps\ge c\delta^{m_J-2}$ and hence \eqref{p:core}.

With $t_+=\max\{t,0\}$, we next show that some $C_0>0$ satisfies
\begin{equation}\label{p:excess}
 \int \big(|du_\eps|-C_0/r\big)_+^2\dmu\le C\delta^{m_J-2}.
\end{equation}
For $i\in J$, use the form $q_i$ of \eqref{form} with $e=e_Y$ and put
\begin{align*}
 N_i(\zeta)=\int\big(|d_\omega\zeta|^2+(1+V_i^\omega)\zeta^2\big)\dd\mu_\omega .
\end{align*}
By the equation for $F_i$ and \eqref{form},
$q_i(F_i)=0$ and $\ker q_i=\R F_i$. We claim that
\begin{align*}
 N_i(\zeta)\le Cq_i(\zeta)\quad\text{if }\langle\zeta,F_i\rangle_2=0.
\end{align*}
Otherwise take $\zeta_j\perp F_i$ with $N_i(\zeta_j)=1$ and
$q_i(\zeta_j)\to0$. After passing to a subsequence,
\begin{align*}
 \zeta_j\to\zeta\ \text{in }L^2,\qquad
 q_i(\zeta)\le\liminf_jq_i(\zeta_j)=0,\qquad
 \zeta\in\ker q_i\cap F_i^\perp=\{0\}.
\end{align*}
This contradicts
$1=q_i(\zeta_j)+\int(1+e_Y)\zeta_j^2\dd\mu_\omega\to0$.
For the $L^2$-normalized positive eigenfunction $\Phi$ of $\Delta+e_Y$
at $\Lambda$, define $q_*$ on $H^1(\Sph^{m_J-1})$ by
\begin{align*}
 q_*(\zeta)=\int\big(|d_\omega\zeta|^2+(\Lambda-e_Y)\zeta^2\big)\dd\mu_\omega .
\end{align*}
Simplicity and the same argument give $\|\zeta\|_{H^1}^2\le C q_*(\zeta)$
for $\zeta\perp\Phi$. On each slice set
\begin{align*}
 b_i=\frac{\langle f_i,F_i\rangle_2}{\|F_i\|_2^2},\quad
 \zeta_i=f_i-b_i F_i,\qquad b_*=\langle\alpha,\Phi\rangle_2,\quad
 \zeta_*=\alpha-b_*\Phi .
\end{align*}
Then $|b_i|+|b_*|\le C$ and
$q_i(f_i)=q_i(\zeta_i)$, $q_*(\alpha)=q_*(\zeta_*)$.
Writing $Y_i=F_i\Psi_i(\eta_i)$,  from \eqref{gen:split} we get
\begin{align*}
 &B_\omega=\big(b_*d_\omega\Phi\,\Psi(\xi),(b_i d_\omega Y_i)_{i\in J}\big),
 \qquad |B_\omega|\le C,\\
 &\int r^{-2}|d_\omega u_\eps-B_\omega|^2\dmu
 \le C\int r^{-2}\left(q_*(\zeta_*)+\sum_{i\in J}q_i(\zeta_i)\right)\dmu
 \le Cg_\eps.
\end{align*}

For $r\le1/2$,
\begin{align*}
 z^{-1}|d_\xi u_\eps|=\sqrt{c_k}|\alpha|/z\le C,\qquad
 |\partial_\beta\alpha|\le|\mathcal T_s\alpha|+C/r .
\end{align*}
For $r\ge1/2$, set $\beta_0=\arcsin(1/2)$, $g=(z/r)^s$ and
\begin{align*}
 v(\beta,\omega)=\alpha(\beta,\omega)
                   -\frac{g(\beta)}{g(\beta_0)}\alpha(\beta_0,\omega).
\end{align*}
Since $s\ge2$, $|g'|+g/z\le C$ on this interval.
For $\beta_0<b<\pi/2$, put
$A_b=\int_{\beta_0}^b z^{h-3}\|v\|_2^2\dd\beta$.
Using $\mathcal T_s v=\mathcal T_s\alpha$ and $v(\beta_0)=0$ gives
\begin{align*}
 \int_{\beta_0}^b z^{h-2}\langle\mathcal T_s\alpha,v\rangle_2\dd\beta
 &=\tfrac12 z(b)^{h-2}\|v(b)\|_2^2\\
 &\quad+\int_{\beta_0}^b\left(\frac{s}{r}+\frac{h-2}{2}r\right)
                         z^{h-3}\|v\|_2^2\dd\beta\ge s A_b .
\end{align*}
Thus, also for $h=2$,
\begin{align*}
 s A_b\le A_b^{1/2}
 \left(\int_{\beta_0}^b z^{h-1}\|\mathcal T_s\alpha\|_2^2\dd\beta\right)^{1/2}
 \le C A_b^{1/2} g_\eps^{1/2}.
\end{align*}
Letting $b\uparrow\pi/2$ and using
$v_\beta=\mathcal T_s\alpha-sv/(rz)$ yields
\begin{align*}
 \int_{r\ge1/2}(|v_\beta|^2+z^{-2}v^2)\dmu\le Cg_\eps .
\end{align*}
Combining the estimates in the orthogonal $\beta,\omega,\xi$
directions with $\int|\partial_\beta f_J|^2\dmu\le g_\eps$, we obtain
\begin{align*}
 du_\eps=B+E,\qquad |B|\le C_0/r,\qquad
 \int(|du_\eps|-C_0/r)_+^2\dmu\le\int|E|^2\dmu\le Cg_\eps .
\end{align*}
This proves \eqref{p:excess}.

Let $H=(|du_\eps|-C_0/r)_+$. Since $H\le |du_\eps|$,
interpolation between \eqref{p:excess} and $D_p$ yields
\begin{align*}
 \int H^\ell\dmu
 \le C(\delta^{m_J-2})^{(p-\ell)/(p-2)}
       (\delta^{m_J-p})^{(\ell-2)/(p-2)}
 = C\delta^{m_J-\ell},\qquad 2\le \ell\le p .
\end{align*}
By H\"older's inequality and \eqref{p:upper},
\begin{align*}
 \int_{r<\delta}|du_\eps|^\ell\dmu
 &\le\mu\{r<\delta\}^{1-\ell/p}D_p(u_\eps)^{\ell/p}\le C\delta^{m_J-\ell},\\
 \int_{r\ge\delta}|du_\eps|^\ell\dmu
 &\le C\left(\delta^{m_J-\ell}+\int_\delta^1r^{m_J-1-\ell}\dd r\right).
\end{align*}
This proves \eqref{p:rates}. For $2<\ell<a<m_J$, interpolation gives
\begin{align*}
 \|du_\eps-dC_Y\|_\ell\le
 \|du_\eps-dC_Y\|_2^\theta\|du_\eps-dC_Y\|_a^{1-\theta}\to0,
 \qquad \frac1\ell=\frac\theta2+\frac{1-\theta}{a}.
\end{align*}
Together with strong $H^1$ convergence and boundedness of the maps,
this gives the asserted $W^{1,\ell}$ convergence.

For $\delta\le r\le1/2$, integrate $(\alpha/g)'=(\mathcal T_s\alpha)/g$ from
$\beta_\delta=\arcsin\delta$. Since $\norm{\alpha(\beta_\delta)}_2\le1$,
\begin{align}
 \norm{\alpha(\beta)}_2
 &\le C(\delta/r)^s
   + C r^{-s}\delta^{(m_J-2)/2}
              \left(\int_\delta^r t^{2s-m_J+1}\,dt\right)^{1/2}\notag\\
 &\le C(\delta/r)^s\big(1+\sqrt{\log(r/\delta)}\big).
 \label{p:circle}
\end{align}
In fact the integral in \eqref{p:circle} is at most
$\delta^{2s-m_J+2}/(m_J-2-2s)$ for $2s<m_J-2$, and equals
$\log(r/\delta)$ for $2s=m_J-2$.

To prove \eqref{p:line}, define the signed Jacobian $\mathcal J_\eps$ by
$u_\eps^*\omega_n=\mathcal J_\eps\omega_n$.
On $r\le1/2$ each of the $h-1$ unit directions
in the $\xi$ sphere has derivative bounded by $C|\alpha|/z$.
Expanding the determinant along these directions gives
\begin{align*}
 |\mathcal J_\eps|\le C |\alpha|^{h-1}|du_\eps|^{m_J}.
\end{align*}
Since $|\alpha|\le1$, the estimate
$\int_{r<\delta}|du_\eps|^{m_J}\dmu\le C$ bounds the integral of
$|\mathcal J_\eps|$ on $r<\delta$. For $\delta\le r\le1/2$, we use
$|\alpha|^{h-1}\le |\alpha|$, $|du_\eps|\le C_0/r+H$ and \eqref{p:circle}
to obtain
\begin{align*}
 \int_{\delta\le r\le1/2}|\mathcal J_\eps|\dmu
 \le C\int H^{m_J}\dmu+
 C\int_1^\infty t^{-s}(1+\sqrt{\log t})\frac{dt}{t}<C'.
\end{align*}

Assume $m_i>h$ for all $i\in J$. For $r\ge b>0$, some $i\in J$
satisfies $R_i\ge b/\sqrt{\#J}$. Since $m_i-1\ge h$, expansion in
$h$ of its angular directions gives
\begin{align*}
 |\mathcal J_\eps|\le C_b|du_\eps|^{n-h}
 =C_b|du_\eps|^{m_J-1}\qquad(r\ge b).
\end{align*}
Strong $W^{1,m_J-1}$ convergence gives uniform integrability there,
and $\operatorname{rank}dC_Y\le m_J-1<n$ gives
$\mathcal J_\eps\to0$ in measure. By Vitali's theorem,
\begin{align*}
 \sup_\eps\int|\mathcal J_\eps|\dmu<\infty,\qquad
 \int_{r\ge b}|\mathcal J_\eps|\dmu\to0\quad(b>0).
\end{align*}

For $z>0$, put $\pi_\xi(z\xi,r\omega)=\xi$. Write
$U=(f_i\Psi_i(\eta_i))_{i\in J}$, so $u_\eps=(\alpha\Psi,U)$.
In local angular coordinates $(\xi^a)$, the columns of the oriented
volume determinant are
\begin{align*}
 \partial_{\xi^a}u_\eps=(\alpha\,\partial_{\xi^a}\Psi,0),\qquad
 \partial_\lambda u_\eps=((\partial_\lambda\alpha)\Psi,\partial_\lambda U)
 \quad(\lambda=\beta\ \text{or an }\omega\text{-coordinate}).
\end{align*}
Multilinearity therefore gives, a.e. in the product coordinates,
\begin{align*}
 u_\eps^*\omega_n
 =\pi_\xi^*(\Psi^*\omega_{h-1})\wedge\Theta_\eps(\beta,\omega),
\end{align*}
where $\Theta_\eps$ is an $m_J$-form independent of $\xi$, with
the orientation sign and normalization included. As $\deg\Psi\ne0$,
\begin{align*}
 (\pi_\xi)_*(u_\eps^*\omega_n)=c_\eps\Psi^*\omega_{h-1},\qquad
 c_\eps=\frac{\deg u_\eps}{\deg\Psi}=d_J .
\end{align*}
For $\varphi\in C(\Sph^n)$, let $\omega_\varphi$ be its modulus
of continuity in the Euclidean distance. Since
$|x-\iota(\xi)|\le2r$, for $0<b<1/2$,
\begin{align*}
 \left|\int\varphi\,u_\eps^*\omega_n
   -d_J\int(\varphi\circ\iota)\,\Psi^*\omega_{h-1}\right|
 &\le C\omega_\varphi(2b)
   +2\|\varphi\|_\infty\int_{r\ge b}|\mathcal J_\eps|\dmu .
\end{align*}
Let $\eps\downarrow0$ and then $b\downarrow0$ to obtain \eqref{p:line}.
\end{proof}

An energy quotient of the type considered by Uhlenbeck
\cite{Uhlenbeck} also distinguishes the alternatives in
Theorem~\ref{p:join}. For $\tau>0$, put
\begin{align*}
 \mathcal R(\tau)=
 \inf_{\substack{u\in\mathcal U_p\\D_2(u)<m+\tau}}
              \frac{D_p(u)}{m+\tau-D_2(u)} .
\end{align*}

\begin{corollary}\label{quotient}
Under the hypotheses of Theorem~\ref{p:join}, the infimum is
attained. If $\Lambda>L_k$ and $u_0$ is the nonnegative Dirichlet
minimizer, then
\begin{align*}
               \lim_{\tau\downarrow0}\tau\mathcal R(\tau)=D_p(u_0).
\end{align*}
If $\Lambda\le L_k$, then
\begin{align*}
              \mathcal R(\tau)\asymp
                        \tau^{-(2n-2)/(m_J-2)} .
\end{align*}
\end{corollary}
\begin{proof}
Put $a(\eps)=\min_{u\in\mathcal U_p}\Et(u)-m$. As an infimum of
affine functions, $a$ is concave and continuous on $(0,\infty)$.
Since $D_2(u)\ge\int\sum_i\kappa_i f_i^2\dmu\ge1$,
\begin{align*}
 D_p(u)\ge D_2(u)^n\ge m^n,\qquad
 a(\eps')-a(\eps)\ge(\eps'-\eps)m^n\quad(\eps'>\eps>0).
\end{align*}
Comparison with $u_0$ or \eqref{p:upper} gives $a(0+)=0$.
For the unique $\eps>0$ with $a(\eps)=\tau$,
\begin{align*}
 \frac{D_p(u)}{m+\tau-D_2(u)}\ge\frac1\eps
 =\frac{D_p(u_\eps)}{m+\tau-D_2(u_\eps)}
 \quad(D_2(u)<m+\tau).
\end{align*}
In particular $\mathcal R(\tau)=1/\eps$. If $\Lambda>L_k$, then
\begin{align*}
 D_p(u_\eps)\le\tau\mathcal R(\tau)=a(\eps)/\eps\le D_p(u_0),
 \qquad D_p(u_\eps)\to D_p(u_0).
\end{align*}
If $\Lambda\le L_k$, \eqref{p:core} gives
\begin{align*}
 \tau=a(\eps)\asymp\eps^{(m_J-2)/(2n-2)},\qquad
 \mathcal R(\tau)=\frac1\eps\asymp\tau^{-(2n-2)/(m_J-2)}.
\end{align*}
\qedhere
\end{proof}

\section{Spectral estimates for prescribed joins}\label{sec:examples}

For a list $\mathcal B$ of angular factors, let $m_{\mathcal B}$ be
the sum of their block dimensions. When the base minimizer $F$ is
fully active and nonnegative, write $\Lambda=\Lambda(F)$ as in
Section~\ref{sec:joins}.
For a factor $\Psi$ on $\Sph^{m-1}$ of order $l$, its eigenvalue is
$\kappa=l(l+m-2)$. We construct three factors below. For the degrees
of gradient maps of isoparametric polynomials, see interesting works of Peng--Tang
\cite{PT96} and Ge--Xie \cite{GX}. Unless a sphere is indicated, polynomial gradients and
Laplacians are Euclidean.

For $w\in\C^3$, define
\begin{align*}
 S(w)=\sum_{j=1}^3 w_j^2,\qquad
 P_3\colon\Sph^5\to\Sph^5,\qquad P_3(w)=|w|^2w-2S(w)\bar w .
\end{align*}
Since $\Delta(|w|^2w)=16w$ and $\Delta(S(w)\bar w)=8w$, the cubic
is harmonic. For $|w|=1$ and $c_\tau=1-e^{i\pi\tau}$, $0\le\tau\le1$,
\begin{align*}
 |w-c_\tau S(w)\bar w|^2
 =1+(|c_\tau|^2-2\operatorname{Re}c_\tau)|S(w)|^2=1 .
\end{align*}
This homotopy gives $\deg P_3=1$ and the order gives $\kappa=3(3+4)=21$.

Identify $\R^5$ with $\operatorname{Sym}_0(3,\R)$, the traceless
symmetric matrices with inner product $\av{X,Y}=\operatorname{tr}(XY)$.
Put $P_{\rm C}(X)=\sqrt6\operatorname{tr}(X^3)$.
The invariant linear functional $\Delta P_{\rm C}$ vanishes. As
$\operatorname{tr}(X^4)=|X|^4/2$,
\begin{align*}
 \nabla P_{\rm C}=3\sqrt6\left(X^2-\tfrac13|X|^2\mathrm{Id}\right),\qquad
 |\nabla P_{\rm C}|^2=54\left(\tfrac12-\tfrac13\right)|X|^4=9|X|^4.
\end{align*}
For $x=(u,v)\in\mathbb H^2$ and $y=(y_0,y_1)\in\R\oplus\mathbb H=\R^5$,
where $\mathbb H$ denotes the quaternions and the bar denotes
quaternionic conjugation, put
\begin{align*}
 \pi(x)=(|u|^2-|v|^2,2u\bar v),\qquad
 \mathsf H_y x=(y_0u+y_1v,\bar y_1u-y_0v).
\end{align*}
Then $\mathsf H_y^*=\mathsf H_y$, $\mathsf H_y^2=|y|^2\mathrm{Id}$,
$\operatorname{tr}\mathsf H_y=0$ and
\begin{align*}
 &\av{y,\pi(x)}=\av{\mathsf H_y x,x},\quad
 d\pi_x^*y=2\mathsf H_yx,\quad d\pi_x d\pi_x^*=4|x|^2\mathrm{Id},\\
 &\Delta\pi=0,\quad |\pi(x)|=|x|^2,\quad
 \Delta(P_{\rm C}\circ\pi)=4|x|^2(\Delta P_{\rm C})\circ\pi=0,\\
 &|\nabla(P_{\rm C}\circ\pi)|^2=4|x|^2|\nabla P_{\rm C}(\pi(x))|^2=36|x|^{10}.
\end{align*}
Define
\begin{align*}
 g=\tfrac13\nabla P_{\rm C}\big|_{\Sph^4},\qquad
 Q(x)=\tfrac16\nabla(P_{\rm C}\circ\pi)(x)=\mathsf H_{g(\pi(x))}x
 \quad(x\in\Sph^7).
\end{align*}
For the antipodal map $A$ of $\Sph^4$, $g\circ A=g$ and
$\deg A=-1$, whence $\deg g=0$. A contraction of $g$ to $(1,0)$
gives $Q\simeq((u,v)\mapsto(u,-v))$. Thus
$\deg Q=(-1)^4=1$ and $\kappa=5(5+6)=55$.

Let $\mathfrak g$ be the $14$-dimensional compact simple Lie algebra of
type $G_2$, with invariant Euclidean metric and Cartan subalgebra
$\mathfrak t$. Write $\mathcal R_{\mathfrak g}$ for the real roots,
so the nonzero eigenvalues of $\operatorname{ad}X=[X,\cdot]$ at
regular $X\in\mathfrak t$ are $i\alpha(X)$,
$\alpha\in\mathcal R_{\mathfrak g}$. We use the root decomposition
and conjugacy into $\mathfrak t$ as in \cite{Knapp}. Identify
$\mathfrak t$ with $\R^2$ and choose polar coordinates $(r,\theta)$
with the first axis along a short root of length $\lambda$. The two root hexagons have relative angle
$\pi/6$ and radii $\lambda,\sqrt3\lambda$. Since
\begin{align*}
 \sum_{j=0}^5\cos^6(\theta-j\pi/3)=\tfrac3{16}(10+\cos6\theta),
\end{align*}
the invariant polynomial $A_6(X)=-\operatorname{tr}((\operatorname{ad}X)^6)$
satisfies, on $\mathfrak t$,
\begin{align*}
 A_6(X)=\sum_{\alpha\in\mathcal R_{\mathfrak g}}\alpha(X)^6
 =\tfrac3{16}\lambda^6 r^6(280-26\cos6\theta)
 =:r^6(c_0+c_1\cos6\theta).
\end{align*}
Put $P_6=(A_6-c_0|X|^6)/c_1$. For $X\in\mathfrak t$, torus
invariance gives $\nabla P_6(X)\in\mathfrak t$, so
\begin{align*}
 P_6|_{\mathfrak t}=r^6\cos6\theta,\qquad
 |\nabla P_6|^2=36r^{10}(\cos^26\theta+\sin^26\theta)=36r^{10}.
\end{align*}
The latter identity holds on $\mathfrak g$ by conjugacy.
Each real root plane contributes $|\alpha(X)|^2$ to the volume
density in conjugation coordinates. For a choice of positive roots,
the density and Laplacian at regular points of $\mathfrak t$ are
\begin{align*}
 w_{\rm W}(X)&=\prod_{\alpha>0}\alpha(X)^2=C r^{12}\sin^2(6\theta),\\
 \Delta P_6&=\Delta_{\mathfrak t}P_6+
             \nabla_{\mathfrak t}\log w_{\rm W}\cdot\nabla_{\mathfrak t}P_6\\
 &=0+72r^4\cos6\theta-72r^4\cot(6\theta)\sin6\theta=0 .
\end{align*}
By density, $P_6$ is harmonic. Put $G_5=\tfrac16\nabla P_6|_{\Sph^{13}}$.
On the toral circle, $G_5(e^{i\theta})=e^{-5i\theta}$.

Choose a unit $Y\in\mathfrak t$ with $\alpha(Y)\ne0$ for every root.
For $G_5(X)=Y$, equivariance gives
\begin{align*}
 dG_5(X)\big([Z,X]\big)=[Z,Y]\qquad(Z\in\mathfrak g).
\end{align*}
Taking $Z=X$ yields $[X,Y]=0$, so $X\in\ker(\operatorname{ad}Y)=\mathfrak t$.
All five preimages are regular toral points, since each reflection
axis maps into itself. For a positive root $\alpha$, write
$\mathfrak g_\alpha$ for the corresponding real root plane. Then
\begin{align*}
 dG_5(X)|_{\mathfrak g_\alpha}
 =\frac{\alpha(Y)}{\alpha(X)}\mathrm{Id},\quad
 \sgn\det dG_5(X)=\sgn\left(-5\prod_{\alpha>0}
                  \frac{\alpha(Y)^2}{\alpha(X)^2}\right)=-1 .
\end{align*}
For a target reflection $R$, define $J_5=R\circ G_5$. Then
$\deg G_5=-5$, $\deg J_5=5$ and $\kappa=5(5+12)=85$.
For $a,b\in\Z_{\ge0}$, $Q^aJ_5^b$ denotes $a$ copies of $Q$ and
$b$ copies of $J_5$ on distinct summands.

\begin{corollary}\label{fullbase}
Let $\mathcal B=\mathcal B_0 Q^a J_5^b$ with $a,b\ge0$, $a+b\ge1$,
where $\mathcal B_0$ is $I_t$ for $1\le t\le5$ or $T P_3$.
Thus $m_{\mathcal B}=m_{\mathcal B_0}+8a+14b$.
All factors of $\mathcal B$ remain active in every Dirichlet
minimizer. The same is true of $\mathcal B K_k^s$ for any integer $s\ge1$ if
\begin{align*}
 k=5\quad\text{or}\quad
 k>5\quad\text{and}\quad L(m_{\mathcal B},k)\le
 \begin{cases}55 & b=0,\\ 85 & b>0.\end{cases}
\end{align*}
The nonnegative reconstruction in the latter list is a smooth
harmonic self-map of $\Sph^{m_{\mathcal B}+2s-1}$ of degree $5^b k^s$.
\end{corollary}
\begin{proof}
If a quintic is omitted, \eqref{prefix} excludes all orders
$\ge5$. Since $m_J>2$, the only possibilities are
\begin{align*}
 I_t\ (3\le t\le5)&:\quad \Lambda\ge t-1>(t-2)^2/4,\\
 T P_3&:\quad \Lambda\ge21>25/4 .
\end{align*}
Both contradict $\Lambda\le L(m_J,5)\le(m_J-2)^2/4$
by Lemma~\ref{radial}. This proves the base case and the case $k=5$.

For $k>5$, Corollary~\ref{lift} reduces the proof to $s=1$.
Any omission would leave precisely $\mathcal B$. By the strict
bound in Lemma~\ref{radial},
\begin{align*}
 \begin{cases}55,&b=0,\\85,&b>0\end{cases}
 <\Lambda\le L(m_{\mathcal B},k),
\end{align*}
contrary to the hypothesis. Lemma~\ref{regular} gives smoothness and
\begin{align*}
 \deg Y=(\deg Q)^a(\deg J_5)^b(\deg K_k)^s=5^bk^s .\qedhere
\end{align*}
\end{proof}

For instance, $I_t Q$ with $1\le t\le5$ and $T P_3 Q$ have
$m_{\mathcal B}\le15$, so $(m_{\mathcal B}-2)^2/4<55$ and every $k\ge5$ is allowed.
For $I_t J_5$, one has $m_{\mathcal B}\le19$ and $(m_{\mathcal B}-2)^2/4<85$, with
the same conclusion.

When the identity factor is $T$, powers of the radii in the
Rayleigh quotient yield a stronger estimate.

\begin{proposition}\label{power}
For the base $T Q^a J_5^b$ with $a+b\ge3$, put $n_0=8a+14b$.
Then
\begin{equation}\label{powerest}
 \Lambda>
 \frac{38}{5}+\frac{819}{20}a+66b
    -\frac{49}{100}a^2-\frac65 ab-\frac12b^2 .
\end{equation}
Consequently every minimizing join retains all factors after
adjoining $K_k^s$ with any integer $s\ge1$, for $5\le k\le9$ on $T Q^3$,
and for $5\le k\le6$ on $T Q^4$, $T Q^5$, $T Q J_5^2$ and
$T Q^3 J_5$.
\end{proposition}
\begin{proof}
Let $J$ index the base and put $J_{\rm q}=J\setminus\{T\}$ for the
quintic blocks. Denote by $F$ the nonnegative minimizer in
Corollary~\ref{fullbase} and put $e=e_J(F)$. On $\Sph^{n_0}$ write
\begin{align*}
 t=x_T,\quad v=\Big(\sum_{i\in J_{\rm q}}r_i^2\Big)^{1/2}=\sqrt{1-t^2},\quad
 u_i=r_i/v\quad(i\in J_{\rm q},\ v>0),\quad D_0=n_0-2 .
\end{align*}
For $i\in J_{\rm q}$, set $A_i(x)=x(x+m_i-2)$ and
\begin{align*}
 (\alpha_i,\beta_i)=
 \begin{cases}
 (15/8,21/20),&m_i=8,\\
 (21/8,143/100),&m_i=14 .
 \end{cases}
\end{align*}
For a nonnegative exponent vector $\gamma=(\gamma_i)_{i\in J_{\rm q}}$, put
\begin{align*}
 |\gamma|_1=\sum_{i\in J_{\rm q}}\gamma_i,\qquad
 Y_\gamma=\prod_{i\in J_{\rm q}}u_i^{\gamma_i},\qquad
 S_\gamma=\sum_{i\in J_{\rm q}}\frac{A_i(\gamma_i)}{u_i^2}.
\end{align*}
For $\alpha=(\alpha_i)_{i\in J_{\rm q}}$ and $\beta=(\beta_i)_{i\in J_{\rm q}}$,
write $\alpha_*=|\alpha|_1$, $\beta_*=|\beta|_1$. Define the exponents
$P,\gamma_*$ and the comparison functions by
\begin{align*}
 2P+D_0+1&=4(4+D_0+2\alpha_*),\qquad \gamma_*=13a+21b+59/20,\\
 h_T&=|t|v^P Y_\alpha,\qquad h_i=v^{P+1}Y_\alpha u_i^4\quad(i\in J_{\rm q}),
 \qquad \phi=v^{\gamma_*}Y_\beta .
\end{align*}
For $G=|\gamma|_1$, the homogeneous extension
$v^G Y_\gamma=\prod_{i\in J_{\rm q}}r_i^{\gamma_i}$ on $\R^{n_0}$ gives
\begin{align*}
 -\frac{\Delta_{\Sph^{n_0-1}}Y_\gamma}{Y_\gamma}=G(G+D_0)-S_\gamma .
\end{align*}
For $j\in\{0,1\}$ and $l\in\R$, the homogeneous extension to
$\R^{n_0+1}$ gives, off the axes on $\Sph^{n_0}$,
\begin{align*}
 -\frac{\Delta(|t|^jv^lY_\gamma)}{|t|^jv^lY_\gamma}
 =(j+l)(j+l+D_0+1)-\frac{l(l+D_0)-G(G+D_0)+S_\gamma}{v^2}.
\end{align*}
For $i\in J_{\rm q}$, the identities
\begin{align*}
 A_i(\alpha_i+4)-A_i(\alpha_i)&=4(4+m_i-2+2\alpha_i)=\kappa_i,\\
 (P+1)(P+1+D_0)-P(P+D_0)&=(\alpha_*+4)(\alpha_*+4+D_0)
                                   -\alpha_*(\alpha_*+D_0)
\end{align*}
cancel $V_i=\kappa_i/(v^2u_i^2)$ and the change in total order.
Thus, for every $i\in J$, including $T$,
\begin{align*}
 \frac{(-\Delta+V_i)h_i}{h_i}
 =(P+1)(P+n_0)-\frac{P(P+D_0)-\alpha_*(\alpha_*+D_0)+S_\alpha}{v^2}
 =:H .
\end{align*}

Apply \eqref{pic} to $h_i$ with test $\phi F_i$, separately on
the two hemispheres for $i=T$. The cutoff errors satisfy
\begin{align*}
 \varrho^{-2}\int_{r_i<2\varrho}|\phi F_i|^2\dmu
 \le C\varrho^{m_i-2}\quad(i\in J_{\rm q}),\qquad
 \varrho^{-2}\int_{|t|<2\varrho}|\phi F_T|^2\dmu\le C\varrho ,
\end{align*}
since $F_T=O(t)$ by smoothness and oddness. Also
$|d\phi|^2+|\phi\Delta\phi|+|H|\phi^2\le
 C(1+\sum_{i\in J_{\rm q}}r_i^{-2})\in L^1$ as $m_i\ge8$.
With $\sum_{i\in J}F_i^2=1$ and $\sum_{i\in J}F_i\,dF_i=0$,
\begin{align*}
& 0\le\sum_{i\in J}\int\big(|d(\phi F_i)|^2+(V_i-H)\phi^2F_i^2\big)\dmu=\int\big(|d\phi|^2+(e-H)\phi^2\big)\dmu,\\
 &\Lambda\int\phi^2\dmu
 \ge\int(e\phi^2-|d\phi|^2)\dmu
 \ge\int(H\phi^2-2|d\phi|^2)\dmu
 =\int(H+2\Delta\phi/\phi)\phi^2\dmu .
\end{align*}

Put $K_*=\tfrac12(P(P+D_0)-\alpha_*(\alpha_*+D_0))+\beta_*(\beta_*+D_0)$.
Since $2A_i(\beta_i)\ge A_i(\alpha_i)$ for both dimensions,
\begin{align*}
 H+2\Delta\phi/\phi
 &=(P+1)(P+n_0)-2\gamma_*(\gamma_*+D_0+1)\\
 &\quad+\frac{2(\gamma_*(\gamma_*+D_0)-K_*)}{v^2}
       +\frac{2S_\beta-S_\alpha}{v^2},\qquad 2S_\beta-S_\alpha\ge0 .
\end{align*}
Substituting $\alpha_*=(15a+21b)/8$, $\beta_*=(105a+143b)/100$ and
$P=(39a+63b+9)/2$, we obtain, for $z=a+2b\ge3$,
\begin{align*}
 \gamma_*(\gamma_*+D_0)-K_*>\tfrac92 z^2-12z-3>0.
\end{align*}
Indeed the difference in the first inequality equals
\begin{align*}
 \frac{417a^2}{3200}+\frac{5231ab}{8000}
 +\frac{10433b^2}{80000}+\frac{11a}{40}
 +\frac{1137b}{200}+\frac{71}{400}.
\end{align*}
Since $v^{-2}\ge1$, we obtain
\begin{align*}
 \Lambda&\ge (P+1)(P+n_0)-2K_*-2\gamma_*\\
 &=\frac{38}{5}+\frac{819a}{20}+\frac{6697b}{100}
   -\frac{783a^2}{1600}-\frac{4769ab}{4000}
   -\frac{19567b^2}{40000},
\end{align*}
which implies \eqref{powerest}. Write $B(a,b)$ for the right side of
\eqref{powerest} and $\Delta_k(a,b)=B(a,b)-L(n_0+1,k)$. Then
\begin{align*}
 &\Delta_9(3,0)=126+\tfrac1{25}-L(25,9)=\tfrac1{25},\\
 &\big(\Delta_6(4,0),\Delta_6(5,0),\Delta_6(1,2),\Delta_6(3,1)\big)
 =\left(\tfrac{339}{25},\tfrac{21}{10},\tfrac{83}{50},\tfrac{97}{50}\right).
\end{align*}
By monotonicity of $L(n_0+1,\cdot)$, all the stated orders satisfy
$\Lambda>B(a,b)>L(n_0+1,k)$. By \eqref{prefix} and
Corollary~\ref{fullbase}, an omission would leave precisely the base,
contradicting Lemma~\ref{radial}.
\end{proof}

For $\mathcal B=I_3Q^3$ and the added factor $K_{11}$, we have
\begin{align*}
 m_{\mathcal B}=27,\quad h=2,\quad n=28,\quad
 L(27,11)=154,\quad \frac{2n-2}{m_{\mathcal B}-2}=\frac{54}{25}.
\end{align*}
By Corollary~\ref{quotient}, $\Lambda>154$ if and only if
\begin{align*}
 \liminf_{\tau\downarrow0}\tau^{54/25}\mathcal R(\tau)=0 .
\end{align*}
For $\iota(\xi)=(\xi,0)$ and $\Gamma=\iota(\Sph^1)$, let
$\mathcal H^1|_\Gamma$ denote arclength measure.
If $\Lambda\le154$, then $\min_{i\in J}m_i=3>h$, so
\eqref{p:line} gives
\begin{align*}
 u_\eps^*\omega_{28}\stackrel{*}{\rightharpoonup}
 \iota_*(K_{11}^*\omega_1)=\frac{11}{2\pi}\mathcal H^1|_\Gamma .
\end{align*}
Proposition~\ref{power} applies to bases containing $T$ and leaves
the alternative for $I_3Q^3K_{11}$ open. For the same dimension
and degree, Theorem~\ref{main} gives
infinitely many smooth harmonic maps with energies tending to
$2\cdot11\cdot27=594$. By Corollary~\ref{jac}, we obtain concentration of the Jacobians
on a great $\Sph^{25}$.

\medskip
\noindent\textbf{Acknowledgements.}
The  authors wish to thank Professor Zizhou Tang for  valuable
comments and relating  our Theorem  \ref{alldeg}  to  Yau's Problem~112. The first author was  supported by NSFC (No.12571051) and the third author was supported by NSFC (No.12471219) and Natural Science Foundation of Liaoning Province (No.2026-MS-001).

\medskip
\noindent\textbf{Disclosure of AI assistance.}\enspace
The authors used ChatGPT (OpenAI) to assist in developing and
checking mathematical arguments and in preparing the manuscript.
The authors take full responsibility for the content of this paper.

\end{document}